\documentclass[11pt]{amsart}
\usepackage{amsthm,amssymb,amsmath,amsfonts,mathrsfs,amscd}
\usepackage{bbm}
\usepackage{bm}
\usepackage[dvipsnames,table,x11names]{xcolor}
\usepackage{tikz-cd}
\usepackage{hyperref}

\usepackage[english]{babel}
\usepackage{mathtools,braket}
\usepackage[all]{xy}
\usepackage{booktabs}
\usepackage{stmaryrd}
\usepackage{comment}
\usepackage[new]{old-arrows}

\usepackage{array}
\usepackage{makecell}
\usepackage{caption}

\usepackage{tabularx}
\usepackage{color, colortbl}
\usepackage{multicol,multirow}

\usepackage[shortlabels]{enumitem}
\setlist{leftmargin=2em}

\newcommand\define{\newcommand}

\makeatletter
\def\amsbb{\use@mathgroup \M@U \symAMSb}
\makeatother

\hypersetup{linktocpage,bookmarksopen = true, bookmarksopenlevel = 1, colorlinks=true, linkcolor = Bittersweet, citecolor = RoyalBlue , urlcolor = gray,
pdfauthor={Catherine Hsu, Alice Pozzi, and Carl Wang-Erickson},
 pdftitle={Universal modularity conjectures for elliptic modular forms: obstructions}
} 

\theoremstyle{plain}
\newtheorem{theorem}{Theorem}[subsection]
\newtheorem{lemma}[theorem]{Lemma}
\newtheorem{prop}[theorem]{Proposition}
\newtheorem{cor}[theorem]{Corollary}
\newtheorem{conj}[theorem]{Conjecture}

\theoremstyle{definition}
\newtheorem{defn}[theorem]{Definition}
\newtheorem{conv}[theorem]{Convention}

\newtheorem{ex}[theorem]{Example}

\theoremstyle{remark}
\newtheorem{rem}[theorem]{Remark}

\makeatletter
\let\c@equation\c@theorem
\makeatother

\numberwithin{equation}{subsection}

\define\isoto{\xrightarrow{\sim}}

\DeclareMathOperator{\Spec}{Spec}
\DeclareMathOperator{\MaxSpec}{MaxSpec}

\define\cC{\mathcal{C}}

\define\cN{\mathcal{N}}

\newcommand{\dia}[1]{{\langle #1 \rangle}}

\newcommand{\ttmat}[4]{\left( \begin{array}{cc}
#1 & #2 \\
#3 & #4
\end{array}
\right)}

\newcommand{\sm}[4]{\ensuremath{\big(\begin{smallmatrix}#1 & #2 \\ #3 & #4\end{smallmatrix}\big)}}

\newcommand{\ol}{\overline}
\newcommand{\Z}{\mathbb{Z}}
\newcommand{\Q}{\mathbb{Q}}
\newcommand{\C}{\mathbb{C}}

\newcommand{\F}{\mathbb{F}}

\newcommand{\fa}{\mathfrak{a}}

\newcommand{\m}{\mathfrak{m}}

\newcommand{\cP}{\mathcal{P}}
\newcommand{\cX}{\mathcal{X}}

\newcommand{\cF}{\mathcal{F}}

\newcommand{\varep}{\varepsilon}

\newcommand{\cL}{\mathcal{L}}

\newcommand{\lb}{{[\![}}
\newcommand{\rb}{{]\!]}}

\DeclareMathOperator{\pr}{\mathrm{pr}}

\newcommand{\tSigma}{\tilde{\Sigma}}

\define\cT{\mathcal{T}}

\define\ord{{\mathrm{ord}}}

\define\GL{{\mathrm{GL}}}

\define{\Fitt}{\mathrm{Fitt}}
\define{\Ann}{\mathrm{Ann}}

\newcommand{\ur}{\mathrm{ur}}

\newcommand{\olambda}{\bar \lambda}
\newcommand{\all} {\mathrm{all}}

\newcommand{\ra}{\rightarrow}

\newcommand{\lra}{\longrightarrow}
\newcommand{\lrisom}{\buildrel\sim\over\lra}
\newcommand{\risom}{\buildrel\sim\over\ra}
\newcommand{\rinj}{\hookrightarrow}

\newcommand{\rsurj}{\twoheadrightarrow}

\newcommand{\PsR}{{\mathrm{PsR}}}
\newcommand{\bF}{\mathbb{F}}

\newcommand{\bT}{\mathbb{T}}
\newcommand{\cE}{\mathcal{E}}
\newcommand{\cO}{\mathcal{O}}
\newcommand{\Db}{{\bar D}}

\newcommand{\Rep}{{\mathrm{Rep}}}

\newcommand{\bG}{{\mathbb{G}}}

\newcommand{\oQ}{\overline{\Q}}
\newcommand{\oF}{\overline{\F}}
\newcommand{\oZ}{\overline{\Z}}

\newcommand{\bw}{\mathbf{w}}

\newcommand{\ep}{\epsilon}
\newcommand{\lr}[1]{{\langle #1 \rangle}}
\renewcommand{\1}{\mathbbm 1}

\DeclareMathOperator{\ab}{ab}

\DeclareMathOperator{\End}{End}
\DeclareMathOperator{\Aut}{Aut}
\DeclareMathOperator{\et}{\acute{e}t}
\DeclareMathOperator{\Ext}{Ext}
\DeclareMathOperator{\Tor}{Tor}

\DeclareMathOperator{\Fr}{Fr}

\DeclareMathOperator{\Gal}{Gal}

\DeclareMathOperator{\Hom}{Hom}

\DeclareMathOperator{\rank}{rk}

\DeclareMathOperator{\SL}{SL}
\DeclareMathOperator{\Spf}{Spf}

\DeclareMathOperator{\Tr}{Tr}

\newcommand{\Eis}{\mathrm{Eis}}

\newcommand{\bep}{\boldsymbol{\epsilon}}
\newcommand{\GGG}{{G_{\Q,Np}}}

\newcommand{\nlTwt}[3]{\tilde{\mathbb{T}}_{#1,#2,#3}}
\newcommand{\cS}{\mathcal{S}}

\newcommand{\nlRwt}[3]{\tilde{R}_{#1,#2,#3}}

\usepackage[margin=1.25in]{geometry}

\begin{document}

\title[Universal modularity conjectures]{Universal modularity conjectures for elliptic modular forms: obstructions}

\author{Catherine Hsu, Alice Pozzi, and Carl Wang-Erickson}


\address{Catherine Hsu: Department of Mathematics and Statistics, Swarthmore College, Swarthmore, PA 19081, USA}
\email{chsu2@swarthmore.edu}

\address{Alice Pozzi: Department of Mathematics, University of Bristol, Bristol BS8 1UG UK}
\email{alice.pozzi@bristol.ac.uk}

\address{Carl Wang-Erickson: Department of Mathematics, University of Pittsburgh, Pittsburgh, PA 15260, USA}
\email{carl.wang-erickson@pitt.edu}

\begin{abstract}
We formulate a modularity conjecture for Hecke algebras $\bT$ over $\Z_p$ of elliptic modular forms of weight $k\geq 2$ and levels as deep as $\Gamma_1(N)$, where $N$ is a squarefree positive integer relatively prime to $p$. The conjecture proposes that a surjective map from $R$ to $\bT$ is an isomorphism, up to specified obstructions, where $R$ is a moduli ring for Galois representations. The conjecture is said to be ``universal'' in the sense that there are no excluded congruence classes of Galois representations or Hecke eigensystems. The obstructions are related to the absence of the Hecke eigensystem of the fundamental class of the modular curve among eigensystems realized by modular forms. The key technical development is the formulation of $\ell$-local deformation theories for two choices of a ramified Hecke operator at each prime $\ell \mid N$. A byproduct of this development is the construction of a moduli stack of Galois representations corresponding to weight $k$ and level $\Gamma_1(N)$ modular forms.
\end{abstract}

\maketitle

\setcounter{tocdepth}{1}

\tableofcontents

\section{Introduction}
\label{sec: intro}

Automorphy theorems establish that some class of $p$-adic Galois representations of the absolute Galois group $G_F$ of a number field $F$ matches the system of eigenvalues of an action of Hecke operators on some class of automorphic forms. This paper is concerned with the setting of $\GL_2/\Q$, where automorphy results for Galois representations $\rho : G_\Q \to \GL_2(\oQ_p)$ have been established. Let $p \geq 5$ and  let $N$ be a squarefree positive integer such that $p \nmid N$. Our goals are to refine these results by formulating $p$-integral moduli spaces of \emph{all} global Galois representations up to level $\Gamma_1(N)$ that may be expected to arise from elliptic modular forms, and to make a precise conjecture regarding the resulting $R$-to-$\bT$ homomorphism. The emphasis on ``all'' is what we mean by a \emph{universal} modularity conjecture: classically and currently, most $R$-to-$\bT$ comparisons are formulated locally on the moduli space of $\rho$, often with substantial restrictions on which residual Hecke eigensystems $\bar\rho: G_\Q \to \GL_2(\oF_p)$ are permitted for localization. We exclude no residual eigensystem, working globally and uniformly on the moduli space. 

The most classical such $R$-to-$\bT$ comparisons were those by which initial general modularity results were proved: Mazur \cite{mazur1989} formulated Galois deformation rings, made sense of some $\ell$-local conditions that can be imposed, and compared these rings with Hecke algebras; Wiles \cite{wil95} expanded upon these techniques to prove ``$R = \bT$'' isomorphisms. In those  works and ensuing developments, various genericity conditions were imposed to make moduli-theoretic sense of the $\ell$-local representation-theoretic conditions at various primes $\ell \neq p$. For instance, if one wants to impose a condition that $\rho\vert_{G_{\Q_\ell}}$ admits a non-trivial unramified quotient space, corresponding to modular forms of $\ell$-local level $\Gamma_1(\ell)$, it is most straightforward to formulate and calculate with this condition when the residual (mod $p$) semi-simplification $\bar\rho\vert_{G_{\Q_\ell}}^\mathrm{ss} : G_{\Q_\ell} \to \GL_2(\oF_p)$ (which is well defined up to isomorphism) has no multiplicity among its summands. 

Likewise, globally, it is classical that one can formulate a universal deformation ring $R$ of Galois representations, and can reasonably conjecture that $R \cong \bT$, provided that $\bar\rho^\mathrm{ss} : G_\Q \to \GL_2(\oF_p)$ is irreducible. This paper aims to improve our understanding of the case where $\bar\rho^\mathrm{ss}$ is reducible. In this residually reducible case, we use Galois pseudorepresentations and their deformation theory to formulate a \textit{pseudodeformation ring} that can be directly compared with $\bT$. A $2$-dimensional \textit{pseudorepresentation} $D : G \to A$ of a group $G$ valued in a commutative ring $A$ consists of a pair of central functions on $G$ satisfying properties as if they arose from the trace and determinant functions arising from a rank $2$ representation of $G$ over $A$; it is well known that $\Tr \rho (\Fr_q)$ should equal an eigenvalue of the standard Hecke operator $T_q$ for all but finitely many primes $q$, where $\Fr_q \in G_\Q$ denotes an arithmetic Frobenius element. The idea to compare pseudodeformation rings with Hecke algebras is well known, but it is not immediately clear how to impose an $\ell$-local level $\Gamma_1(\ell)$ condition on a pseudorepresentation of $G_\Q$. 

The main point of this paper is to formulate such local conditions uniformly over all residual representations $\bar\rho$, allowing us to produce a pseudodeformation ring that we may reasonably conjecture is isomorphic to a Hecke algebra except for some defects. We attribute the defects to the fundamental class of the modular curve and propose, in \S\ref{sssec: global outcomes}, that they are consonant with the recent categorical global arithmetic Langlands conjecture of Emerton and Zhu \cite[\S9]{EGH2025}. 

\subsection{Main constructions}

Let $\Gamma$ denote a level subgroup, $\Gamma_0(N) \supset \Gamma \supset \Gamma_1(N)$. Let $\tilde \bT_{\Gamma,k}$ denote the Hecke algebra of weight $k \geq 1$ and level $\Gamma$ over $\Z_p$ generated by the standard Hecke operators: $T_q$ for primes $q \nmid N$, diamond operators $\dia{d}$ for $d \in (\Z/N\Z)^\times$, and $U_\ell$ for $\ell \mid N$. What we produce in this paper is a pseudodeformation ring $\tilde R_{\Gamma,k}$ and a natural homomorphism $\tilde R_{\Gamma,k} \to \tilde \bT_{\Gamma,k}$. We continue imposing $p \nmid N$ and that $N$ is squarefree throughout the paper. Let $\GGG$ denote the quotient of $G_\Q$ corresponding to the maximal extension of $\Q$ that is unramified outside the places dividing $Np\infty$. 

\begin{theorem}[{Theorem \ref{thm: main surjection}}]
    \label{thm: intro main construction of R}
    Let $k \in \Z_{\geq 1}$. There exists a Galois pseudodeformation ring $\tilde R_{\Gamma, k}$ that is universal over the data $(D : \GGG \to A, a_p, (u_\ell)_{\ell \mid N})$ of weight $k$ and level $\Gamma$, where $A$ is a topologically finite type $\Z_p$-algebra, $D$ is a 2-dimensional $A$-valued pseudorepresentation of $\GGG$, $a_p \in A$, and $u_\ell \in A^\times$ for all $\ell \mid N$. 

    For $k \geq 2$, there exists a surjective homomorphism $\phi : \tilde R_{\Gamma, k} \rsurj \tilde\bT_{\Gamma,k}$ characterized by 
    \begin{equation}
        \label{eq: phi image}
        \phi(\Tr \Fr_q) = T_q, \quad \phi(\det \Fr_q) = \dia{q}q^{k-1}, \quad \phi(a_p) = T_p, \quad \phi(u_\ell) = U_\ell
    \end{equation}
    for primes $q \nmid Np$ and $\ell \mid N$. 
\end{theorem}

The attachment of Galois representations to holomorphic modular Hecke eigenforms yields the construction of $\phi$ as far as it regards the unramified Hecke operators $T_q, \dia{q}$. The purpose of the scalars $(u_\ell)_{\ell \mid N} \in \tilde R_{\Gamma,k}$ is to match the data of a $U_\ell$-eigenvalue of a modular form. We also work with an alternative to $U_\ell$-operators: for any selected subset of prime divisors $\ell$ of $N$ such that the $\ell$-local part of $\Gamma$ is large enough that the diamond action of $\F_\ell^\times$ must be trivial on level $\Gamma$ forms, we construct an alternate version of $\tilde R_{\Gamma,k}$ where the $\ell$-local conditions and accompanying scalar $\upsilon_\ell$ are designed to match the Atkin--Lehner operator $\mathbf{w}_\ell$. Our construction in full generality appears as Corollary \ref{cor: concrete univ Galois objects}, and its map to the corresponding Hecke algebra is established in Theorem \ref{thm: main surjection}. 

\begin{rem}
    We believe that it is also possible to draw $\phi$ for $k=1$ by combining our arguments for Theorem \ref{thm: main surjection} with the approach of \cite{CS2019}. 
\end{rem}

The main novelty in the theorem is concentrated in the meaning of the term ``weight $k$ and level $\Gamma$,'' which we develop in \S\S\ref{sec: local pseudo theory}--\ref{sec: global R side tame level}. We want to emphasize that our contributions to the theory of Galois pseudorepresentations are $\ell$-local for $\ell \mid N$ and thus $\ell \neq p$, making sense of what it means for the data in the theorem to have ``level $\Gamma_1(N)$.'' Our contribution at $p$ is to observe that we may assemble existing results, especially from \cite{AHTW2026}, to apply the $p$-local weight $k$ condition with $a_p$ being a crystalline Frobenius trace. 

We also want to emphasize that the rings of Theorem \ref{thm: intro main construction of R} are not \textit{a priori} semi-local: $\tilde R_{\Gamma,k}$ is defined to represent a moduli functor of pseudorepresentations of $G_\Q$ satisfying certain properties that are formulated without any reference to a residual representation. Conjecture \ref{conj: intro main} implies that $\phi : \tilde R_{\Gamma,k} \rsurj \tilde \bT_{\Gamma,k}$ induces a bijection of maximal ideals (up to a specified defect when $k=2$), which should amount to Serre's conjecture as proved by Khare--Wintenberger \cite{KW-SerreConj-1}, making $\tilde R_{\Gamma,k}$ semi-local. 

\subsection{A universal ``$R=\bT$'' conjecture with an obstruction coming from the fundamental class}

We conjecture for $k \geq 2$ that the surjection $\phi : \tilde R_{\Gamma,k} \rsurj \tilde \bT_{\Gamma,k}$ is an isomorphism up to an obstruction that we specify. The conjecture is best stated with a little bit more notation regarding the level $\Gamma$. For a subgroup $\Delta \subset (\Z/N\Z)^{\times}$, we consider the congruence subgroup
\[
\Gamma_{\Delta}=\left \{
\left. \left(\begin{matrix}
a & b\\
c &d 
\end{matrix}\right ) \right| \ c=0 \pmod N, \  d \pmod N \in \Delta
\right \}.
\]
For $\Gamma = \Gamma_\Delta$, we rewrite $\phi$ as $\phi : \tilde R_{\Delta,k} \rsurj \tilde \bT_{\Delta,k}$. 

\begin{conj} 
    \label{conj: intro main} 
    Let $k \in \Z_{\geq 2}$. The kernel of $\phi : \tilde R_{\Delta,k} \to \tilde \bT_{\Delta,k}$ admits the following description. 
\begin{enumerate} 
         \item If $k=2$, then $\ker \phi \simeq \Z_p$. 
        \item If $(p-1) \mid k$, then $\ker\phi \simeq \Delta \otimes \Z/p^t\Z$, where $t = 1 + v_p(k)$. 
        \item If $k \neq 2$ and $(p-1) \nmid k$, $\phi$ is an isomorphism.
        \end{enumerate}
\end{conj}

A more detailed version is given in Conjecture \ref{conj: main R=T}. 

\begin{rem}
The running assumption $p \geq 5$ implies cases (1)--(3) are disjoint. For an introduction to obstruction (2), notice that this obstruction is always trivial when $\Delta = 1$; this level is $\Gamma_\Delta = \Gamma_1(N)$. In contrast, this obstruction is non-trivial when $N$ has some prime factor $\ell$ such that $\ell \equiv 1 \pmod{p}$ and $\Delta = (\Z/N\Z)^\times$; this level is $\Gamma_\Delta = \Gamma_0(N)$. 
\end{rem}

Obstructions (1) and (2) arise from the following phenomena, respectively. 
\begin{enumerate}
    \item The absence of a weight $2$ holomorphic Eisenstein series of level $1$, which manifests itself at level $N$ as the absence of a weight $2$ holomorphic Eisenstein series upon which $U_\ell$ acts by $\ell$ for every $\ell \mid N$. We discuss this in \S\ref{subsec: intro case k=2}. 
    \item The Hasse invariant and canonical lifts of its powers, which are modular forms valued in $\Z_p/p^t\Z_p$ of weights $k$ divisible by $(p-1)p^{t-1}$. We discuss this in \S\ref{subsec: intro torsion defect}. 
\end{enumerate}
In turn, both of (1) and (2) may be viewed as a manifestation of the fundamental class of the closed modular curve $X_\Delta := X_{\Gamma_\Delta}/\Z_p$ (or its Serre dual). This suggests a link between our conjecture and recent conjectures of Emerton and Zhu that propose a categorification of the global arithmetic Langlands correspondence for $\GL_2/\Q$ and beyond \cite[\S9]{EGH2025}; in particular, their conjecture accounts for the cohomological degree of the fundamental class of $X_\Delta$. While we focus on the pseudodeformation ring $\tilde R_{\Delta,k}$ without emphasizing the accompanying moduli stack of Galois representations that plays a large role in Emerton and Zhu's conjecture, our techniques to construct $\tilde R_{\Delta,k}$ also suffice to produce the moduli stack, as we point out in Remark \ref{rem: moduli stack}. We will say more about the moduli stack and the link with Emerton and Zhu's conjecture in \S\ref{sssec: global outcomes}. 

\subsection{Case $k=2$: fundamental class, degree eigensystem, and missing Eisenstein series}
\label{subsec: intro case k=2}

We shall now explain that the failure of $\phi$ to be an isomorphism in weight $k=2$ is attributable to the \emph{degree eigensystem}. Consider the top de Rham cohomology of $X_\Delta$, which can be identified with 
\[
H^1(X_\Delta, \Omega_{X_\Delta/\Z_p}) \cong \Z_p. 
\]
Its canonical generator is the fundamental class; Hecke operators act on it by their degree (as a self-correspondence over $X_\Delta$). The corresponding ring homomorphism from the abstract Hecke algebra on prime-indexed Hecke operators
\begin{equation}
\label{eq: degree level 1}
    \lambda^{\deg} \colon \Z_p[T_q, \dia{d}, U_\ell] \lra \Z_p, \qquad \left\{\begin{array}{ll}
    \lambda^{\deg} (T_q) = q+1 & \text{if } q \nmid N \\
    \lambda^{\deg} (\dia{d}) = 1 & \text{for } d \in (\Z/N\Z)^\times \\
    \lambda^{\deg} (U_\ell) = \ell & \text{if } \ell \mid N
    \end{array}\right.
\end{equation}
is called the \emph{degree eigensystem}. For $(n,N) = 1$, the above eigensystem on $T_n$ agrees with that of Eisenstein series of weight $2$ and level $\Gamma_0(N)$. But $\lambda^{\deg}$ does not factor through the endomorphisms of the module of modular forms of weight $2$ and level $\Gamma_\Delta$, $M_{2,\Z_p}(N,\Delta)$, for any $\Delta \subset (\Z/N\Z)^{\times}$. Rather, this eigensystem formally behaves as if it arose from a certain stabilization of 
\begin{equation}
 \label{eq: Ek def}
 E_{2}(z)= \frac{\zeta(-1)}{2}+\sum_{n>0}\sigma(n)q^n \qquad \text{ where } q=e^{2\pi iz} \text{ and } z \in \mathcal H,
 \end{equation}
despite $E_2$ failing to be $\SL_2(\Z)$-modular.

While the degree eigensystem does not appear in $M_{2,\Z_p}(N,\Delta)$, it appears in related coherent cohomology, as we now explain. Let $C_{\Delta} \subset X_{\Delta}$ be its cuspidal divisor (see \S \ref{subsec: modular curves} for details). Let $\omega$ be the usual automorphic line bundle on $X_\Delta$, so that $\omega^k$ is the sheaf of weight $k$ modular forms and $\omega^k(-C_\Delta)$ is the sheaf of weight $k$ cusp forms. The modification short exact sequence of coherent sheaves of weight $k \in \Z_{\geq 2}$ 
\[
    0 \to \omega^k(-C_{\Delta}) \to \omega^k \to \omega^k\vert_{C_{\Delta}} \to 0
\]
gives rise to an exact sequence in coherent cohomology
  \begin{equation}
  \label{es: degree}
     0 \to S_{k, \Z_p}(N,\Delta) \to M_{k, \Z_p}(N,\Delta) \to C_{k, \Z_p}(N,\Delta) \to H^1(X_{\Delta},\omega^k(-C_\Delta))\to 0
   \end{equation}
where the first two terms are $\Z_p$-modules of cusp forms and modular forms respectively, and the third is $H^0(X_\Delta, \omega^k\vert_{C_\Delta})$. The sequence is short exact if $k>2$, because 
\[H^1(X_{\Delta},\omega^k(-C_{\Delta})) = 0
\] for $k > 2$. On the other hand, if $k=2$, the Kodaira--Spencer isomorphism identifies $\Omega_{X_{\Delta}/\Z_p} \cong \omega^2(-C_{\Delta})$. Therefore, the rightmost non-zero term of the exact sequence \eqref{es: degree}, when $k=2$, is precisely the top cohomology of $X_{\Delta}$, on which the abstract Hecke algebra acts via $\lambda^{\deg}$. 

Correspondingly, for $k > 2$ the map $M_{k, \Z_p}(N,\Delta) \to C_{k, \Z_p}(N,\Delta)$ is surjective and restricts to an isomorphism $\cE_{k, \Q_p}(N,\Delta) \isoto C_{k, \Q_p}(N,\Delta)$, where the source is the submodule of $M_{k,\Q_p}(N,\Delta)$ generated by Eisenstein series. In contrast, from \eqref{es: degree} the injection $\cE_{2, \Q_p}(N,\Delta) \rinj C_{2, \Q_p}(N,\Delta)$ has cokernel of $\Q_p$-dimension $1$, reflecting the ``missing stabilization'' of $E_2$. 
 
The degree eigensystem can be viewed as an obstruction to $R=\bT$ as follows. Thanks to known generators of the universal pseudodeformation ring $\tilde R_{\Delta,k}$, the map $\phi$ can be canonically viewed as a morphism of $\Z_p[T_q, \dia{d}, U_\ell]$-algebras (see \S\ref{subsec: R to T theorem} for details). In case (1) of Conjecture \ref{conj: intro main}, we expect the action of the abstract Hecke algebra on $\ker \phi$ to be given by the degree eigensystem. In fact, a more precise version of the conjecture proposes a canonical isomorphism 
$\phi^{\all} \colon\tilde R_{\Delta,2}\lrisom \tilde \bT_{\Delta,2}^\all$, where for $k \geq 2$ we denote by $\tilde \bT_{\Delta,k}^\all$ the image of the abstract Hecke algebra in the endomorphisms of 
\[
H^0(X_\Delta,\omega^k) \oplus H^1(X_\Delta, \omega^k(-C_\Delta)).
\]

\begin{ex}
    Consider the case $p=5$, weight $k=2$, $N = 11$, and $\Delta=(\Z/N\Z)^\times$, so that $\Gamma_\Delta = \Gamma_0(11)$. In this case, $\rank_{\Z_p} \tilde \bT_{\Gamma_0(11),2} = 2$, corresponding to the $\Z_p$-valued eigenforms 
    \[
    E_{2,11}(q) = \frac{5}{12} + \sum_{n \geq 1}q^n\sum_{1 \leq d \mid n, 11 \nmid d}d, \qquad\text{and}\qquad f(q) = q\prod_{n \geq 1}(1-q^n)^2(1-q^{11 \cdot n})^2.
    \]
    We have $U_{11} = 1 \in \tilde \bT_{\Gamma_0(11),2}$, but $u_{11} \in \tilde R_{\Gamma_0(11),2}$ is not constant: letting $\kappa : \GGG \to \Z_p^\times$ denote the $p$-adic cyclotomic character, both of the pairs 
    \[
    (D,u_{11}) = (\psi(\kappa \oplus 1), 1) \qquad \text{and}\qquad 
    (D,u_{11}) = (\psi(\kappa \oplus 1), 11)
    \]
    each consist of a pseudorepresentation of $\GGG$ together with a $\Fr_{11}$-eigenvalue $u_{11}$ of $\kappa \oplus 1$. These pairs match $E_{2,11}(q)$ and the degree eigensystem $\lambda^{\deg}$, respectively. 

    Conjecture \ref{conj: intro main} amounts to the claim that the map $\lambda^{\deg} : \tilde R_{\Gamma_0(11),2} \to \Z_p$ corresponding to $(D,u_{11}) = (\psi(\kappa \oplus 1), 11)$ accounts for the entire kernel of $\phi : \tilde R_{\Gamma_0(11),2} \to \tilde \bT_{\Gamma_0(11),2}$ in the sense that $\phi \times \lambda^{\deg} : \tilde R_{\Gamma_0(11),2} \to \tilde \bT_{\Gamma_0(11),2} \times \Z_p$ is injective.
\end{ex}

We expect to deduce this claim about $\phi : \tilde R_{\Gamma_0(11),2} \to \tilde \bT_{\Gamma_0(11),2}$ (for $p=5$) as a special case of a much more general theorem that bootstraps some cases of Conjecture \ref{conj: intro main} from more basic cases. In \cite{WWE3}, Preston Wake and the third-named author produced a pseudodeformation ring of prime level $\Gamma_0(N)$ based on the ramified Hecke operator being $\mathbf{w}_{N}$ and established an $R$-to-$T$ isomorphism. In the notation introduced in \S\ref{subsec: HeckeOps}, this is an isomorphism $(\nlRwt{\Delta}{\emptyset}{2})_\m \cong (\nlTwt{\Delta}{\emptyset}{2})_\m$, where $\Gamma_\Delta = \Gamma_0(N)$, ``$\emptyset$'' indicates that the ramified Hecke operator is $\mathbf{w}_{N}$, and the localization occurs at the Eisenstein maximal ideal $\m$ containing $(\mathbf{w}_{N}+1)$. This is the base case from which we expect to prove the conjecture regarding $\phi : \tilde R_{\Gamma_0(11),2} \to \tilde \bT_{\Gamma_0(11),2}$ when $N=11$; we also expect to prove the analogous statement at the Eisenstein localization of $\phi$ for general primes $N$ and $p \geq 5$. 

When $N=11$ and the ramified Hecke operator is $\mathbf{w}_{11}$, Conjecture \ref{conj: intro main} predicts that
\[
\nlRwt{\Delta}{\emptyset}{2} \rsurj \nlTwt{\Delta}{\emptyset}{2}
\] 
has a kernel of $\Z_p$-rank $1$. This kernel is the other local factor ring of $\nlRwt{\Delta}{\emptyset}{2}$, which is its localization $(\nlRwt{\Delta}{\emptyset}{2})_{\m'} \cong \Z_p$ at the Eisenstein maximal ideal $\m'$ containing $(\mathbf{w}_{11}-1)$. Thus, because $\m$ and $\m'$ are all the maximal ideals of $\nlRwt{\Delta}{\emptyset}{2}$, the main result of \cite{WWE3} implies Conjecture \ref{conj: intro main} regarding $\nlRwt{\Delta}{\emptyset}{2} \rsurj \nlTwt{\Delta}{\emptyset}{2}$ for $\Gamma_\Delta = \Gamma_0(11)$. 

\subsection{Case $(p-1) \mid k$: twisted-degree eigensystem and the Hasse invariant}
\label{subsec: intro torsion defect}

We now shift our attention to the other obstruction appearing in Conjecture \ref{conj: intro main}, which occurs in weights $k$ such that $(p-1) \mid k$, $k \geq 2$. Like in weight $2$, the obstruction comes from the fundamental class, in the following manner. The degree eigensystem $\lambda^{\deg}$ is also the Hecke eigensystem of the Serre (and Poincar\'{e}) dual of the top cohomology of $X_\Delta$, the constant functions $H^0(X_\Delta, \cO) \cong \Z_p$. 
Let $t=v_p(k)+1.$ The Hasse invariant $A$ and the canonical lifts (mod $p^t$) of $A^{p^{t-1}}$ define maps 
\[
\alpha^k: H^0(X, \cO/p^t) \lra H^0(X, \omega^k/p^t).
\]
The map is Hecke equivariant up to a Tate twist, corresponding to the rescaling $\alpha^k(T_n \cdot c) = n \cdot T_n \cdot (\alpha^k(c))$ (for $p\nmid n$; see e.g.\ \cite[\S1.2    ]{ohta2007}). We refer to the resulting mod $p^t$-eigensystem  acting on the image of $H^0(X, \cO/p^t)$ as the \emph{twisted degree eigensystem}. It coincides (mod $p^t$) with the eigensystem of the normalized Eisenstein series of level $1$ and weight $k$ (see Proposition \ref{prop: constant is eigen}), $E_k = \zeta(1-k)/2 + \sum_{n \geq 1} \sigma_{k-1}(n)q^n$. 

Because $(p-1)\mid k$, the constant term $a_0(E_k)$ of $E_k$ has a negative $p$-valuation $-t$ (again, $t = 1 + v_p(k)$), where $a_n(f)$ denotes the $n$th coefficient of the standard $q$-series expansion of a modular form $f$. Let $G_k$ denote the scalar multiple of $E_k$ such that $a_0(G_k) = 1$. Because $p>3$, the renormalized Eisenstein series $G_k$ can be viewed as a lift of $A^{k/(p-1)}$ to characteristic $0$. As a result, the standard pairing
\begin{equation}
    \label{eq: intro standard pairing}
    \tilde \bT_{\Delta,k} \times M_{k, \Z_p}(N, \Delta) \lra \Z_p, \qquad \lr{T,f} = a_1(T \cdot f)
\end{equation}
fails to be perfect. Indeed, $G_k$ is a $p$-saturated element of $M_{k, \Z_p}(N, \Delta)$, but its pairing with every $T \in \tilde \bT_{\Delta,k}$ is divisible by $p^t$ since $\lr{T_n,f} = a_1(T_n \cdot f) = a_n(f)$. 

This consideration makes it impossible for the na\"ive equality ``$R = \bT$'' to hold in general. We can explain this when $N$ is a prime and $p \mid (N-1)$. The deformation ring $\tilde R_{\Delta,k}$ and the Hecke algebra $\tilde \bT_{\Delta,k}$ are endowed with module structures over
\[
\tilde \Lambda_{\Delta}:=\Z_{p}[(\Z/N\Z)^\times/\Delta]
\]
by the determinant of the universal pseudorepresentation and the action of diamond operators, respectively. For $\Delta' \subset \Delta$, we denote 
\[
\mathfrak a_{\Delta', \Delta}:=\ker( \tilde 
\Lambda_{\Delta'} \rsurj \tilde \Lambda_{\Delta})
\]
the relative augmentation ideal. A reasonably uniform Galois deformation theory will satisfy 
\[
\tilde R_{\Delta',k} / \mathfrak{a}_{\Delta', \Delta} \tilde R_{\Delta',k} \cong \tilde R_{\Delta,k},
\] 
as ours does (Lemma \ref{lem: change of Delta}). However, a simple argument based on the $\tilde \Lambda_{\Delta'}$-flatness of $M_{k,\Z_p}(N,\Delta')$ and the failure of \eqref{eq: intro standard pairing} to be $\Z_p$-perfect when $(p-1)\mid k$, which we will elaborate on in \S\ref{subsec: intro Hecke algebra structure}, shows that the kernel of
\[
\tilde \bT_{\Delta',k} / \mathfrak{a}_{\Delta', \Delta} \tilde \bT_{\Delta',k} \rsurj \tilde \bT_{\Delta,k}
\] 
contains non-trivial $\Z_p$-torsion if and only if $p \mid [\Delta : \Delta']$. Therefore, because there exists a surjection $\phi : \tilde R_{\Delta',k} \rsurj\tilde \bT_{\Delta',k}$, the surjection $\phi : \tilde R_{\Delta,k} \rsurj \tilde \bT_{\Delta,k}$ cannot be an isomorphism when $(p-1) \mid k$ and $p \mid [\Delta : \Delta']$. 

Accordingly, we will prove that Conjecture \ref{conj: intro main}(2) is a direct consequence of its restriction to level $\Gamma_1(N) = \Gamma_{\{1\}}$, where it predicts an isomorphism $\tilde R_{\{1\},k} \isoto \tilde\bT_{\{1\},k}$. Much like the case of $k=2$, we predict that the action of the abstract Hecke algebra on the kernel of $\phi$ is related to the fundamental class, in the sense that it is given by the twisted degree eigensystem, or, in other words, the system of Hecke eigenvalues of $G_k$.

\begin{ex}
Let $k=p-1$. Choose a prime $N$ so that $p \mid\mid (N-1)$, which implies that $p \mid\mid (N^{k-1}-1)$. There are two Eisenstein series of weight $k$ and level $\Gamma_0(N)$, and their Hecke eigensystems are congruent (mod $p$) because they differ only in that $U_N = 1$ on one and $U_N = N^{k-1}$ on the other. Let $\bT_{\Gamma_1(N),k}$ denote the localization of $\tilde \bT_{\Gamma_1(N),k}$ at this residual eigensystem, which is an algebra over the local $\Z_p$-algebra $\Lambda_{\{1\}} = \Lambda := \Z_p[(\F_N^\times)^{(p)}]$, where $(\F_N^\times)^{(p)}$ is the $p$-typical summand of $\F_N^\times$. Letting a generator $g \in (\F_N^\times)^{(p)}$ be the image under $\F_N^\times \rsurj (\F_N^\times)^{(p)}$ of the congruence class (mod $N$) of a prime number $q$ such that $q \nmid Np$, $q \not\equiv 1 \pmod{p}$, and such that $q$ is not a $p$th power (mod $N$), we may present $\Lambda$ as 
\[
\frac{\Z_p[z]}{((1+z)^p-1)} \isoto \Lambda, \qquad z \mapsto g-1.
\]

It is possible to prove that there is no cusp form parameterized by $\bT_{\Gamma_1(N),k}$; therefore, it parameterizes the Hecke eigensystems of a module of Eisenstein series of $\Z_p$-rank $2p$. We can draw an isomorphism of $\Lambda$-algebras
\begin{align*}
    \bT_{\Gamma_1(N),k} \isoto \frac{\Lambda[x, y]}{I} \isoto \Lambda \times_{\F_p} \Lambda \\
    T_q - (1+q^{k-1}(1+z)) \mapsto y\alpha \mapsto (0,(1-q^{k-1})z)\\
    U_N - 1 \mapsto x\beta \mapsto (0,N^{k-1}-1)
\end{align*}
where $I$ is the ideal $I = ((y+1)^p-1, px-x^2, yz-y^2, xz-xy, py-xz)$ and where $\alpha = (1-q^{k-1})$, $\beta = (N^{k-1}-1)/p \in \Z_p^\times$. The way to think about this product is that the left factor of the product ring corresponds to the family of Eisenstein series $E_{p-1}(1,\chi)$ for the universal character $(\F_N^\times)^{(p)} \to \Lambda^\times$, while the right factor corresponds to the Eisenstein series $E_{p-1}(\chi,1)$. Accordingly, $x = (0,p)$ and $y = (0,z)$ in $\Lambda \times_{\F_p} \Lambda$. 

\vspace{.25cm}
\begin{center}
\renewcommand{\arraystretch}{1.25}
\begin{tabular}{|c|c|c|} \hline
    & $E_{p-1}(1,\chi)$ & $E_{p-1}(\chi,1)$ \\ \hline
    $T_q$-eigenvalue & $1 + \chi(q)q^{p-2}$ & $\chi(q) + q^{p-2}$ \\ \hline
    $U_N$-eigenvalue & $1$ & $N^{p-2}$ \\ \hline
\end{tabular}    
\end{center}

\vspace{.3cm}
It follows that $\bT_{\Gamma_1(N),p-1}$ is not $\Lambda$-flat, which may be illustrated by reduction modulo $z$, the generator of the augmentation ideal of $\Lambda$. Setting $z=0$ amounts to trivializing the nebentypus, so there is a surjection $\bT_{\Gamma_1(N),p-1}/z\bT_{\Gamma_1(N),p-1} \rsurj \bT_{\Gamma_0(N),p-1}$. Now $\bT_{\Gamma_0(N),p-1}$ is $\Z_p$-free of rank $2$, but $\bT_{\Gamma_1(N),p-1}/z\bT_{\Gamma_1(N),p-1}$ has $\Z_p$-torsion: we calculate its reduction (mod $z$) as 
\[
\bT_{\Gamma_1(N),p-1}\otimes_\Lambda \Z_p \cong \frac{\bT_{\Gamma_1(N),p-1}}{z\cdot \bT_{\Gamma_1(N),p-1}} \cong \frac{\Z_p[x,y]}{(px-x^2, y^2, xy, py)}
\]
which is isomorphic to $\Z_p \cdot 1 \oplus \Z_p \cdot x \oplus \F_p \cdot y$ as a $\Z_p$-module. 

Our Conjecture \ref{conj: intro main}(2) proposes that this submodule $\F_p \cdot y$ contributes the kernel of $\phi: R_{\Gamma_0(N),p-1} \rsurj \bT_{\Gamma_0(N),p-1}$, due to its conjectured isomorphism $R_{\Gamma_1(N),p-1} \isoto \bT_{\Gamma_1(N),p-1}$, where these rings $R_{\Gamma_i(N),p-1}$ are the appropriate localizations of $\tilde R_{\Gamma_i(N),p-1}$.  
\end{ex}

\subsection{Novel pseudodeformation theory for level $\Gamma_1(N)$, $p \nmid N$}
\label{subsec: intro pseudodef}

The construction of the moduli ring of pseudorepresentations claimed in Theorem \ref{thm: intro main construction of R} involves the development of foundational notions regarding pseudorepresentations, specifically, the definition of a suitable $\ell$-local $\Gamma_1(\ell)$-condition, which we apply to primes $\ell$ dividing the level $N$. This is the main technical development of this paper. 

\subsubsection{Local developments at $\ell \mid N$} 
Let $G_\ell := G_{\Q_\ell}$. The usual $\Gamma_1(\ell)$-condition on a pair consisting of an $\ell$-local representation and a scalar 
\[
(\rho_\ell : G_\ell \to \GL_2(A), u_\ell \in A^\times), 
\]
states that $\rho_{\ell}$ admits an unramified $A$-rank $1$ quotient on which $\Fr_{\ell}$ acts via $u_{\ell}$.  

The challenge we address in \S\ref{sec: local pseudo theory} is to sensibly impose this condition on a pair $(D_\ell : G_\ell \to A, u_\ell)$ where $D_\ell$ is a $2$-dimensional pseudorepresentation, that is, the data of trace and determinant functions from $G_\ell$ to $A$. The motivation is that a system of Hecke eigenvalues of level $N$ comprises more data than a Galois representation. 
\begin{itemize}
\item The unramified (or ``anemic'') part of a Hecke eigensystem, i.e.\ the eigenvalues of Hecke operators $T_n$ for $(N,n) = 1$, already determines a global Galois pseudorepresentation $D : \GGG \to A$ via a matching between prime-indexed Hecke eigenvalues and the trace of a Frobenius element at that prime.
\item The ramified part of a Hecke eigensystem, which consists of an extra scalar datum associated to each prime dividing $N$, satisfies a compatibility condition with respect to $D$ and has more information than $D$.
\end{itemize}

To do this, we follow the strategy of previous works by Preston Wake and the third-named author \cite{WWE1, WWE4, WWE5}, although we expand on this pattern by including the additional scalar datum. The main idea of this strategy is to compensate for the fact that not every pseudorepresentation arises from a representation by using the fact that every pseudorepresentation does arise from a Cayley--Hamilton representation. These previous works formulated conditions similar to ``admits an unramified rank $1$ quotient'' for Cayley--Hamilton representations, and our contribution is to generalize them, in particular by adding the scalar datum. There is also some similar work on $\ell$-local conditions on pseudorepresentations by Calegari--Specter \cite{CS2019} (particularly in an earlier preprint version of \textit{loc.\ cit.})\ and Deo \cite{deo2024}. 

Once the $\ell$-local level $\Gamma_1(\ell)$ conditions are formulated, it is possible to combine these to impose a level $\Gamma_1(N)$ condition on pairs consisting of a pseudorepresentation of $\GGG$ and a tuple of scalars $(u_\ell)_{\ell \mid N}$ as in Theorem \ref{thm: intro main construction of R}. As is usual following the previous works above, it is not correct to say that $(D : \GGG \to A, (u_\ell)_{\ell \mid N})$ satisfies the $\Gamma_1(N)$ condition if every restriction $(D\vert_{G_\ell} : G_\ell \to A, u_\ell)$ satisfies the $\Gamma_1(\ell)$ condition. Rather, as discussed in \S\ref{subsec:global pseudodeformation}, the right notion is to say that $D$ has tame level $\Gamma_\Delta$ if there exists some Cayley--Hamilton representation $\rho$ of $\GGG$ whose induced pseudorepresentation is $D$ such that ${\det}_D\vert_\Delta = 1$ and such that, for all $\ell \mid N$,  $(\rho\vert_{G_\ell}, u_\ell)$ satisfies the $\ell$-local level $\Gamma_\Delta$ condition. 

\subsubsection{The weight condition at $p$}

The condition that we want to impose on $p$-local deformation rings is ``crystalline of Hodge type $(0,k-1)$'' for $k \in \Z_{\geq 1}$. Over complete local Noetherian $\Z_p$-algebra coefficient rings, this condition was shown to be Zariski-closed by Kisin \cite{kisin-pssdr}. As the main Theorem \ref{thm: intro main construction of R} suggests, it is important not just to cut out this condition in the moduli of pseudorepresentations, but to supplement it with the data of a crystalline Frobenius trace, denoted by $a_p$. These two steps appear in \S\ref{subsec: pseudo conditions at p}. 

As for the first step, the third-named author's results \cite{WE1} generalized Kisin's result to general (topologically finite type over $\Z_p$) coefficient rings and deduced similar results for pseudorepresentations, cutting out the condition that Hodge--Tate weights lie in a finite range as a Zariski-closed locus within the moduli of pseudorepresentations. However, in \cite{WE1}, the result regarding the locus of pseudorepresentations with a specified Hodge type was conditioned on a supplementary hypothesis. This defect was resolved in \cite[\S3]{AHTW2026}; we apply their result to get a Zariski-closed locus of pseudorepresentations with Hodge type $(0,k-1)$. 

Secondly, any particular Galois representation $\rho_f : \GGG \to \GL_2(\oQ_p)$ associated to a weight $k$ Hecke eigenform $f$ (with trivial level at $p$) determines $a_p = a_p(f)$. But in $p$-adic families for $k > p-1$, the function interpolating the $a_p(f)$ may not lie in the ring of functions generated by Hecke eigenvalues away from $p$; instead, it lies in the normalization. This result, from \cite[Cor.\ 2.11]{CEGGPS2018} and summarized conveniently for our setting in \cite[Lem.\ 2.3.15]{bao2026}, may be combined with standard techniques in the theory of pseudorepresentations to define a universal instance of a $p$-local pseudodeformation that is crystalline with Hodge type $(0,k-1)$ and an accompanying crystalline Frobenius trace. 

\subsubsection{Global outcomes}
\label{sssec: global outcomes}
The outcome of this process is that there is a universal Cayley--Hamilton representation $\rho_{\Delta,k} : \GGG \to \tilde E_{\Delta,k}^\times$ of level $\Gamma_\Delta$ and weight $k$ whose scalar ring (in which the induced pseudorepresentation takes values) is the universal pseudodeformation ring $\tilde R_{\Delta,k}$, and that the universal pseudorepresentation $D_{\Delta,k} : \GGG \to \tilde R_{\Delta,k}$ is the pseudorepresentation induced by $\rho_{\Delta,k}$. While we will not make use of the moduli functor of matrix-valued Cayley--Hamilton representations of $\tilde E_{\Delta,k}$ in this paper, this affine scheme gives rise to the moduli stack $\Rep_{\Delta,k}$ of Galois representations of weight $k$ and level $\Gamma_\Delta$ by the argument of \cite[Thm.\ 3.8]{WE1}. 

Recently, Emerton and Zhu made some conjectures expressing a global arithmetic Langlands correspondence in terms of sheaves on a derived enhancement of a moduli stack like $\Rep_{\Delta,k}$ \cite[\S9]{EGH2025}. More accurately, on the unrestricted stack $\Rep_\GGG$ of representations of $\GGG$, their conjecture proposes that a $p$-adic geometric cohomology group of a Shimura variety of a certain level $\Gamma$ with coefficients of a weight $k$ matches the coherent cohomology over $\Rep_\GGG$ of a certain sheaf; this sheaf is the tensor product of its universal representation with a sheaf arising from the exceptional pullback, from local moduli stacks $\prod_{q \mid Np\infty} \Rep_{G_q}$, of sheaves on the derived stacks $\Rep_{G_q}$ corresponding to the level $\Gamma$ and weight $k$ data by categorical local Langlands correspondences. Our expectation is that our construction of $\Rep_{\Delta,k}$ is a classical version of the locus in $\Rep_\GGG$ that is the support of these sheaves. 

In the context of modular curves, one of the most remarkable aspects of Emerton and Zhu's  conjecture is that it accounts for the top cohomology $H^2_{\et}(X_\Delta, \Q_p)$ of the modular curve, along with its Poincar\'e dual $H^0_{\et}(X_\Delta, \Q_p)$, in terms of coherent cohomology over $\Rep_\GGG$. In particular, their conjecture relates degree zero cohomology $H^0(\Rep_\GGG, -)$ to middle degree geometric cohomology $H^1_{\et}(X_\Delta, -)$, and it relates $H^1(\Rep_\GGG,-)$ to $H^2_{\et}(X_\Delta,\Q_p)$. 

We suspect that our Conjecture \ref{conj: intro main} is a classical manifestation of the exceptional role of the fundamental class in Emerton and Zhu's conjecture: the degree eigensystem is the only Hecke eigensystem that appears in $H^0_{\et}$ and $H^2_{\et}$ of the modular curve, and the associated Galois representation is $\Q_p \oplus \Q_p(1) \simeq (H^0_{\et} \oplus H^2_{\et})^*$ (we take the $\Q_p$-linear contragredient because we use arithmetic conventions in this paper, not geometric). Correspondingly, all of the obstructions to the injectivity of $\tilde R_{\Delta,k} \to \tilde \bT_{\Delta,k}$ that we have been able to identify in Conjecture \ref{conj: intro main} are related to the degree eigensystem, as discussed in \S\S\ref{subsec: intro case k=2}--\ref{subsec: intro torsion defect}. 

\subsection{The structure of Hecke algebras}
\label{subsec: intro Hecke algebra structure}

To set up Conjecture \ref{conj: intro main}, and in particular the $\Z_p$-torsion defect present in its part (2), we needed access to some results regarding Hecke algebras. These results regard their duality pairing with modular forms and their variation in tame families---which is non-trivial at squarefree level $\Gamma_1(N)$ when $N$ has a prime divisor $\ell$ such that $\ell\equiv 1 \pmod{p}$---that are certainly expected by experts. However, lacking a sufficiently detailed reference in the literature, we wrote up proofs of these results in \S\ref{subsec: duality} and \S\ref{sec: tame structure}. The results we summarize here are in Corollary \ref{cor: HA Gamma1 to Gamma0}. 

The interesting weights for these structure results match the weights featuring an obstruction to $R = \bT$ in Conjecture \ref{conj: intro main}: in weight $k=2$ and weights divisible by $(p-1)$. 

\begin{itemize}
    \item In weights $k > 2$ that are not divisible by $(p-1)$, we prove that the Hecke algebra $\tilde \bT_{\Delta,k}$ and its cuspidal quotient $\tilde \bT_{\Delta,k}^\circ$ are flat over the tame Iwasawa algebra $\tilde \Lambda_\Delta$ defined in \S\ref{subsec: intro torsion defect}. 
    \item In weight $2$, $\tilde \bT_{\Delta,2}$ is $\tilde \Lambda_\Delta$-flat, while $\tilde \bT_{\Delta,2}^\circ$ is $\tilde \Lambda_\Delta$-flat if and only if $p \nmid \# (\Z/N\Z)^\times/\Delta$; we show that its failure to be flat may be attributed to the ``missing Eisenstein series,'' and subsequently to the fundamental class, discussed in \S\ref{subsec: intro case k=2}. 
    \item In weights $k$ such that $(p-1) \mid k$, $\tilde \bT_{\Delta,k}$ is $\tilde \Lambda_\Delta$-flat if and only if $p \nmid \#(\Z/N\Z)^\times/\Delta$. This failure of flatness may be attributed to the Hasse invariant, which arises from the Serre dual of the fundamental class, as discussed in \S\ref{subsec: intro torsion defect}. 
\end{itemize}

In weights $k$ where $(p-1) \mid k$, the defect to flatness is $\Z_p$-torsion, unlike in the case $k=2$. This failure of flatness is best illustrated through the following defect in the change of levels $\Gamma_{\Delta'} \rightsquigarrow \Gamma_\Delta$, which is also the source of the defect to $R = \bT$ in Conjecture \ref{conj: intro main}(2) that was further discussed in \S\ref{subsec: intro torsion defect}. Now we make the obstruction precise using notation $\Delta' \subset \Delta \subset (\Z/N\Z)^\times$, $\tilde \Lambda_{\Delta'} \rsurj \tilde \Lambda_{\Delta}$, and $\fa_{\Delta',\Delta}$ as in \S\ref{subsec: intro torsion defect}. 

\begin{theorem}[Corollary \ref{cor: HA Gamma1 to Gamma0}(1c)]
    \label{thm: intro Hecke level change kernel}
    Assume that $k \in \Z_{\geq 2}$ and $(p-1) \mid k$. Let $t = 1 + v_p(k)$. Then the kernel of the natural surjection \[\tilde \bT_{\Delta',k} \otimes_{\tilde \Lambda_{\Delta'}} \tilde \Lambda_{\Delta} \rsurj \tilde 
    \bT_{\Delta,k}\] is isomorphic as a $\tilde \Lambda_{\Delta}$-module to $\Delta/\Delta' \otimes_\Z \Z/p^t\Z$. 
\end{theorem}

This expression of the kernel, specialized to the case $\Delta'=\{1\}$, is precisely the conjectured kernel of $\phi_\Delta : \tilde R_{\Delta,k} \rsurj \tilde \bT_{\Delta,k}$ in Conjecture \ref{conj: intro main}(2). In other words, we conjecture an isomorphism $\phi_{\{1\}} : \tilde R_{\Gamma_1(N),k} \isoto \tilde \bT_{\Gamma_1(N),k}$, from which it follows that the defect to $\phi_\Delta$ being an isomorphism when $p \mid \#\Delta$ is due to the failure of $\bT_{\Gamma_1(N),k}$ to be $\tilde \Lambda_{\{1\}}=\Z_p[(\Z/N\Z)^\times]$-flat.

\subsection{Related papers}
\label{subsec: intro series}

This work has two companion papers. In one \cite{tame-class}, together with Preston Wake, we apply the tame families of cusp forms of weight $2$ that we prove to exist in \S\ref{subsec: tame structure Hecke algebras} to suggest an explanation for arithmetic properties of a metabelian number field, gaining insight into an arithmetic question that arose in \cite{HWWE1, HWWE2}. We also show in \cite[\S5]{tame-class} that Conjecture \ref{conj: intro main}(1), which predicts that $\phi : \tilde R_{\Delta,2} \rsurj \tilde \bT_{\Delta,2}$ has kernel isomorphic to $\Z_p$, upgrades this explanation into a proof, modulo two minor supplemental assumptions. We view this as an application of this paper's main Conjecture \ref{conj: intro main} to arithmetic, in the vein of Ribet's converse to Herbrand's theorem. 

In the other companion paper \cite{APAW}, in preparation, we aim to establish ``bootstrapping results'' that deduce one version of Conjecture \ref{conj: intro main} from another, including obstructed cases. The passage in this bootstrapping process is by either changing the choice of ramified Hecke operators (Atkin--Lehner operators or the more commonly used $U$-operators) or by changing the level subgroup while keeping the integer level $N$ fixed (from level $\Gamma_0(N)$ to level $\Gamma_1(N)$, for instance). For instance, we expect to set up our bootstrapping theorem so that the residually Eisenstein weight-two and level-$\Gamma_0(N)$ $R = \bT$ theorems of \cite{WWE5}, in which all ramified Hecke operators are Atkin--Lehner involutions, imply a weight-two and level-$\Gamma_0(N)$ $R = \bT$ theorem now with $U$-operators, which then implies a weight-two and level-$\Gamma_1(N)$ $R = \bT$ theorem with $U$-operators. We expect that this will establish Conjecture \ref{conj: intro main}(1) in all of the cases assumed in \cite{tame-class}, completing the proof of the arithmetic conclusion discussed therein. 

\subsection{Structure of the paper} 
The paper is organized as follows. Section \ref{sec: modular background} contains a brief review of background material on modular curves, modular forms, and Hecke operators, including a detailed study of duality between modular forms and Hecke algebras. Section \ref{sec: tame structure} is dedicated to the tame structure of Hecke algebras and the modular forms they act on. By ``tame structure'' we mean the action of Iwasawa algebras $\Z_p[(\Z/N\Z)^\times]$ via diamond operators. Sections \ref{sec: local pseudo theory} and \ref{sec: global R side tame level} develop the Galois pseudodeformation theory for squarefree level $\Gamma_1(N)$, with Section  \ref{sec: local pseudo theory} presenting the local theory and Section \ref{sec: global R side tame level} its global counterpart. Finally, in Section \ref{sec: R to T surjection}, we formulate a general modularity conjecture for Hecke algebras of weights $\geq 2$ and levels as deep as $\Gamma_1(N)$ for squarefree $N$.

\subsection{Acknowledgments}

The authors express deep gratitude for the collaboration with their partners in a research group---Amie Bray, \'{O}scar Rivero, and Nike Vatsal---initiated during a collaborative workshop, \textit{A Pair of Automorphic Workshops} (APAW), held in Eugene, Oregon, USA in August 2022. The conversations among the group resulted in the goals pursued in this paper and a follow-up paper in preparation. This paper serves as background for the follow-up paper, which the entire group will co-author. 

The authors thank Preston Wake for helpful comments and for his works that this paper relies on. The authors also thank Bence Hevesi for his comments drawing their attention to his joint work in \cite{AHTW2026}. 

We thank the organizers, especially Ellen Eischen, for having created such a nice atmosphere at APAW. The authors recognize support for APAW from the University of Oregon, NSA MSP grant H98230-21-1-0029, and NSF grant DMS-1751281. This project was also generously supported by CH's AMS-Simons Research Enhancement Grant for Primarily Undergraduate Institution Faculty. CWE was supported by Simons Foundation grant MPS-TSM-846912 and NSF grant DMS-2401384.

\subsection{Notation and conventions}
\label{subsec: conventions}

Our convention on the prime $p$ is that $p \geq 5$, except that we loosen the restriction on $p$ to $p \geq 3$ in the formulation of pseudodeformation theory in \S\S\ref{sec: local pseudo theory}--\ref{sec: global R side tame level}. 

Throughout the paper, ``ring'' refers to a commutative unital ring unless otherwise remarked. 
We fix algebraic closures $\oQ$ of $\Q$ and $\oQ_\ell$ of $\Q_\ell$ for each prime number $\ell$. We fix embeddings $\oQ \rinj \oQ_\ell$ and $\oQ \rinj \C$. Writing $G_\Q := \Gal(\oQ/\Q)$ and $G_\ell := \Gal(\oQ_\ell/\Q_\ell)$, this designates decomposition subgroups $G_\ell \subset G_\Q$ and a choice of complex conjugation in $G_{\Q}$. When $N$ is squarefree, we write $\GGG$ for the quotient of $G_\Q$ corresponding to the maximal subextension of $\oQ/\Q$ that is ramified only at places supporting $Np\infty$. Whenever $G$ is a Galois group admitting a $p$-adic cyclotomic character, we use $\kappa$ to denote this character. The modulo $p$ cyclotomic character is denoted by $\omega$. We use arithmetic normalizations for Frobenius elements $\Fr_q \in G_\Q$ and Hodge--Tate weights. For instance, $\kappa(\Fr_q) = q$ and its Hodge--Tate weight is $1$. In discussions of representations of profinite groups and Galois cohomology, we implicitly require continuity with respect to the topology of the coefficient ring. 

\subsection{AI statement} The authors used an AI tool (Claude Opus 5.5) to generate reports on late drafts of this manuscript, and implemented corrections and clarifications accordingly. The manuscript was written exclusively by the authors.  

\section{Background on modular forms and Hecke operators}
\label{sec: modular background}

Let $N\geq 1$ such that $p \nmid N$. In this section and only in this section, we do not impose that $N$ is squarefree. In this section, we collect background on modular curves, modular forms, and Hecke operators corresponding to certain congruence subgroups $\Gamma$ of $\SL_2(\Z)$ such that $\Gamma_1(N) \subset \Gamma \subset  \Gamma_0(N)$. On spaces of modular forms of level $\Gamma$,  we will consider the commutative Hecke algebras generated by all unramified Hecke operators along with choices of a ramified Hecke operator (either $U_{\ell}$ or $\mathbf{w}_{\ell}$) at each prime $\ell \mid N$. As Atkin--Lehner operators do not commute with diamond operators in general, we preserve commutativity by restricting the choice of level $\Gamma$ when $\mathbf{w}_{\ell}$ is included. 
While most of these results are commonly known, some care is required in establishing duality between modular forms and Hecke algebras in this generality for weights $k$ such that $(p-1) \nmid k$ (see  \S\ref{subsec: duality}). On the other hand, the failure of such duality for weights such that $(p-1) \mid k$ is related to the obstruction in Conjecture \ref{conj: intro main}.

\subsection{Background on modular curves}
\label{subsec: modular curves}

We briefly overview the theory of modular curves; for more details, we refer to \cite{DeligneRapoport, GrossTameness, KatzMazur}. 

\smallskip
 Let $S$ be a $\Z[1/N]$-scheme and let $E$ be a generalized elliptic curve over $S$. We recall the following definitions: 
 \begin{itemize}
 \item a level $\Gamma(N)$-structure is an isomorphism of group schemes over $S$ 
 \[
 \phi \colon (\Z/N\Z)^2 \simeq E^\mathrm{sm}[N]
 \]
whose image meets each irreducible component on each geometric fiber; 
 \item a (multiplicative) $\Gamma_1(N)$-structure is an embedding of group schemes
 \[
 \iota_N \colon \mu_N \rinj E^\mathrm{sm}[N]
 \]
whose image meets each irreducible component on each geometric fiber;
 \item a $\Gamma_0(N)$-structure is a cyclic subgroup scheme $C_N \subset E^\mathrm{sm}[N]$ of order $N$ that meets each irreducible component on each geometric fiber. 
 \end{itemize}
For $N\in \Z_{\geq 1}$, let $\mathcal X(N)$ denote the algebraic stack over $\Z[1/N]$ classifying pairs $(E/S, \phi)$, where $E$ is a generalized elliptic curve over a $\Z[1/N]$-scheme $S$ and $\phi$ is a level $\Gamma(N)$-structure over $E$. The left action of $\gamma \in \GL_2(\Z/N\Z)$ on $(\Z/N\Z)^2$ given by 
\[
(a, b) \mapsto (a, b)\gamma^{t},
\] 
 induces an automorphism of $\cX(N)$ given by 
$(E, \phi)\mapsto (E, \phi \circ \gamma^t).$ 

For a subgroup $\Delta \subset (\Z/N\Z)^{\times}$, let $H_{\Delta}$ denote the group of matrices of the form \[
\left \{
\left.\begin{pmatrix}
a& b\\
0 & d
\end{pmatrix} 
\in \GL_2(\Z/N\Z) \,\right|\, d \pmod {N} \in \Delta \right \}.
\]
Following the terminology of \cite[\S IV.3]{DeligneRapoport}, 
we consider the moduli stack of generalized elliptic curves with $H_\Delta$-level structure, which will be denoted as
 $\cX_{N, 
 \Delta}$, or simply as $\cX_{\Delta}$ when the integer $N$ is fixed. 

\subsubsection{Diamond automorphisms} 
\label{sssec: diamond}
In the case $\Delta=\{1\} \subset (\Z/N\Z)^{\times}$, the moduli problem corresponding to the level $H_{\{1\}}$ admits an alternative description as pairs \[
(E/S, \iota_N)\] where $E/S$ is a generalized elliptic curve and $\iota_N$ is a multiplicative $\Gamma_1(N)$-structure on $E$. 

More generally, if $\Delta \subset (\Z/N\Z)^{\times}$ is an arbitrary subgroup, we can identify $\cX_\Delta$ with a quotient of $\cX_{\{1\}}$ as follows. For $d \in (\Z/N\Z)^{\times}$, define a map $\phi_d\colon \mu_{N} \to \mu_{N}$ by $\phi_d(x)=x^d$. The assignment
\begin{equation}
\label{eq: diamond def} (E/S, \iota_{N})
\mapsto (E/S, \iota_{N} \circ \phi_d ) 
\end{equation}
induces an automorphism of $\cX_{\{1\}}$, which will be denoted by $\dia{d}$. The quotient of $\cX_{\{1\}}$ by the resulting action of $\Delta$ via $d \mapsto \dia{d}$ can be identified with $\cX_{\Delta}$. This inherits an action of $(\Z/N\Z)^{\times}/ \Delta$, which will also be denoted by $d \mapsto \dia{d}$.

Let $e\in \Z_{>0}$ be a divisor of $N$ such that $(e, N/e)=1$. We view 
\[
(\Z/e\Z)^{\times} \hookrightarrow (\Z/N\Z)^{\times}
\]
by sending the class of $d \mod e$ to the unique class $\tilde d$ such that 
\[
\tilde{d}\equiv d \mod e , \qquad \tilde d \equiv 1 \mod N/e.
\]
We similarly identify $(\Z/(N/e)\Z)^{\times}$ as a subgroup of $(\Z/N\Z)^{\times}$. For the choice $\Delta=(\Z/e\Z)^{\times}$,  the moduli stack $\cX_\Delta$ can be identified with the moduli stack of triples:
 \[
(E/S, C_{e}, \iota_{N/e}),
\]
where $E/S$ is a generalized elliptic curve, $C_{e}$ is a $\Gamma_0(e)$-level structure and $\iota_{N/e}$ is a multiplicative $\Gamma_1(N/e)$-structure. On such triples, the automorphism $\dia{d}$  for $d \in (\Z/N\Z)^{\times}$ can be described as 
\[
\dia{d}(E/S, C_{e}, \iota_{N/e})=(E/S, C_{e}, \iota_{N/e} \circ \phi_d).
\]
In particular, this automorphism is independent of the class of $d$ modulo $e$.  It will be convenient to view this as an action of $(\Z/(N/e)\Z)^{\times}$, which will be denoted as
\[
d \mapsto \dia{d}_{N/e}
\]
for an integer $d$ coprime with $N/e$.

\subsubsection{Atkin--Lehner automorphisms}
We now recall the construction of the Atkin--Lehner automorphisms  $w_{e}$ of $\cX_{\Delta}$ for a divisor $e$ of $N$, under a suitable compatibility condition on $\Delta \subset (\Z/N\Z)^{\times}$, which is captured by the following definition.

\begin{defn}
    Let $\Delta \subseteq (\Z/N\Z)^{\times}$ be a subgroup. We say that $e \in \Z_{>0}$ is \textit{Atkin--Lehner admissible}, or \textit{AL-admissible}, for $(N, \Delta)$ if:
    \begin{enumerate}[label = (\roman*), itemsep=.1cm]
        \item $e \mid N$, and $(e, N/e)=1$, 
        \item $(\Z/e\Z)^{\times} \subset \Delta$.
    \end{enumerate}
\end{defn}

Let $\Delta=(\Z/e\Z)^{\times}$, for a positive divisor $e$ of $N$ such that $(e, N/e)=1$.  Then, we let $w_{e}$ be the automorphism defined by  
\[
w_e \colon \cX_{(\Z/e\Z)^{\times}}\to \cX_{(\Z/e\Z)^{\times}}
\]
as follows. Let $\left(E/S, C_{e}, \iota_{N/e}\right)$ be a triple in $\cX_{(\Z/e\Z)^{\times}}(S)$. Denote $E'=E/C_e$ and let  $\xi \colon E \to E'$ be the quotient map. 
Then 
\begin{equation}
\label{eq: A-L def}
w_e: \left(E/S, C_{e}, \iota_{N/e}\right) \mapsto \left(E'/S, C'_{e}, \iota'_{N/e} \right),
\end{equation}
where 
\[
C'_{e}=\xi (E[e]) \quad \text{ and } \quad \iota'_{N/e}=\xi \circ \iota_{N/e}.
\]
One  can easily check the following properties: 
\begin{itemize}
    \item  The automorphism $w_e$ commutes with the action of $(\Z/N\Z)^{\times}$ on $\cX_{(\Z/e\Z)^{\times}}$.
    In particular, for any subgroup $\Delta\subset \left(\Z/N\Z\right)^\times$ such that $e$ is AL-admissible for $(N, \Delta)$,  
    this defines an automorphism of its quotient $\cX_\Delta$, which will also be denoted by 
\[
w_{e} \colon \cX_{\Delta} \to \cX_{\Delta}
\]
    
    \item The automorphism $w_{e}$ need not be an involution in general, as it satisfies
\begin{equation}\label{eq: AL square}
w_e^2=\dia{e}_{N/e}. 
\end{equation}

    \item Given $e,e'$ two coprime positive integers which are admissible for $(N, \Delta)$, we have 
    \[
w_{e}w_{e'}=w_{e'}w_{e}=w_{ee'}.
    \]
\end{itemize}

\subsubsection{Varying the level} 
\label{subsubsec: vary level} 
Let $N, M\in \Z_{>0}$ such that $N \mid M$. For all the positive divisors $e$ of $M/N$, we define the following map on moduli stacks
\begin{equation}\label{eq: B_d}
B_{e} \colon \cX_{M,\{1\}} \to \cX_{N,\{1\}}
\end{equation}
  characterized by 
  \[
  (E/S, \iota_{M}:\mu_{M} \hookrightarrow E) \mapsto (E'/S, \iota'_N\colon \mu_N \hookrightarrow E')
  \]
  where $E'=E/\iota_{M}(\mu_e)$, and the embedding $\iota'_N$ is defined as follows. The $\Gamma_1(M)$-structure on $E$ induces an injective morphism
\[
\bar \iota_{N}: \mu_{M}/\mu_{e} \hookrightarrow E'.\]
The source can be identified with $\mu_{M/e}$ via the inverse of $\alpha \colon \mu_{M}/\mu_e \xrightarrow {\sim} \mu_{M/e}$. This gives rise to a $\Gamma_1(M/e)$-structure on $E'$. Its restriction to $\mu_N \subset \mu_{M/e}$ is the $\Gamma_1(N)$-level structure $\iota'_N$ on $E'$.
With this definition, for an integer $d$ with $(d,M)=1$, we have
\[
B_{e}\circ \dia{d}_{M}=\dia{d}_{N} \circ B_{e}. 
\]
So, for any $\Delta_M \subset (\Z/M\Z)^{\times}$, $B_{e}$ defines a morphism from $\cX_{M,\Delta_M} \to \cX_{N, \Delta_{N}}$ with $\Delta_{N}$ the image of $\Delta_M$ in $(\Z/N\Z)^{\times}$. If $e$ is AL-admissible for $(M, \Delta_M)$, then 
\[
B_e=B_{1} \circ (\dia{e}^{-1}_{M/e} \circ w_{e}).
\]

\subsubsection{Modular curves}
We shall denote by $X_{N, \Delta}$, or $X_\Delta$ if the level is fixed, the scheme over $\Z[1/N]$ that coarsely represents $\cX_\Delta := \cX_{N, \Delta}$. We note that since $\det (H_\Delta)=(\Z/N\Z)^{\times}$, $\cX_\Delta$ and $X_\Delta$ are each geometrically connected. Also, $\cX_\Delta$ and $X_\Delta$ are smooth and proper. It is known that $\cX_\Delta \cong X_\Delta$---that is, $\cX_\Delta$ is representable---provided that $N$ is squarefree and 
 \[
\Gamma_\Delta:=\left \{
\left.\begin{pmatrix}
a& b\\
c & d
\end{pmatrix} 
\in \Gamma_0(N) \,\right|\, d \pmod {N} \in \Delta \right \}
\]
is torsion-free (see e.g.\ \cite[Prop.\ 2.1]{GrossTameness}).

\begin{lemma}
\label{lem: modular curve Delta cover} 
Let $N$ be squarefree. The morphism 
\[
\tilde \pi_\Delta : \cX_{\{1\}} \longrightarrow \cX_\Delta 
\]
is an \'etale cover with Galois group $\Delta$. If $\Gamma_\Delta$ is torsion-free, then 
\[
\pi_{\Delta} \colon X_{\{1\}} \longrightarrow X_\Delta 
\]
is an \'etale cover with Galois group $\Delta$. 
\end{lemma}

\begin{proof}
The first statement may be deduced from \cite[\S IV.3]{DeligneRapoport}: $\cX_\bullet$ restricts to the elliptic moduli problem on the elliptic locus (\cite[IV.3.2]{DeligneRapoport}), from which it follows $\tilde \pi_\Delta$ restricted to the elliptic locus is finite \'etale and Galois with automorphism group $\Delta$. This property extends to $\tilde \pi_\Delta$ due to the construction of $\cX_\bullet$ as a normalization over the moduli stack of generalized elliptic curves \cite[IV.3.3]{DeligneRapoport} and due to a brief calculation (using that $N$ is squarefree) showing that $H_{\{1\}} \rinj H_\Delta$ restricts to an isomorphism on stabilizers of cusps of $\cX(N)$ up to $\{\pm 1\}$. The difference between such stabilizers accounts for the inertia of $\tilde \pi_\Delta$ at the cusps. The second statement follows from the representability by coarse moduli spaces. 
\end{proof}

Because we will be working over $\Z_p$ where $p \geq 5$ and $p \nmid N$, we may treat $\cX_\Delta$ as a tame Deligne--Mumford stack. In particular, we have access to the following standard consequence of tameness. 

\begin{lemma}
\label{lem: tame stack}
Let $R$ be a $\Z[1/6N]$-algebra. Let $\cF$ be a quasi-coherent sheaf on the tame Deligne--Mumford stack $\cX_R$. The natural map $\sigma_R : \cX_R \to X_R$ induces isomorphisms
\[
\sigma_* : H^i(\cX_R, \cF) \isoto H^i(X_R, \sigma_* \cF).
\]
\end{lemma}
\begin{proof}
This follows from the fact that all stabilizers have order invertible in $\Z[1/6N]$: non-cusp (resp.\ cusps) points have stabilizer order dividing $6$ (resp.\ $2N$). Thus $\sigma_*$ is exact and the formation of coarse moduli spaces commutes with base change; see e.g.\ \cite{AOV2008}. 
\end{proof}
Henceforth, we let $\cX_\Delta$ and $X_\Delta$ refer to the base change to $\Z[1/6N]$ (from $\Z[1/N]$).

\subsection{Modular forms as coherent cohomology}
\label{subsec:mod forms} 

Next, we describe generalities about coherent cohomology, including Eisenstein series and the fundamental class. We continue with the same notation as in the previous section, namely, let $N\geq 1$ be an integer with $p\nmid N$ and $\Delta\subset\left(\Z/N\Z\right)^\times$ a subgroup. Since the level structure will remain fixed in this discussion, we suppress the $\Delta$ subscript from $\cX_\Delta$ and $X_\Delta$ throughout this subsection. The standard automorphic line bundle $\omega$ is the pushforward of the relative dualizing sheaf of the universal generalized elliptic curve $\cE/\cX$, that is
\[
\omega := \pi_* \Omega_{\cE/\cX}
\]
where $\pi : \cE \to\cX$ is the structure map. This is an invertible sheaf on $\cX$. We denote its tensor powers by $\omega^k$ where $k \in \Z$, the sheaf of weight $k$ modular forms. And we consider its twist by the inverse cusp divisor $-C$, $\omega^k(-C)$, the sheaf of cusp forms of weight $k$. 

\begin{rem} 
Later in the paper, we will use $\omega^k$ to denote the locally free sheaf on $X$ that is more accurately $\sigma_* \omega^k$. In general, $\sigma_* \omega^k$ is either a line bundle or zero. For example, for odd $k$ and levels $\Gamma_\Delta = \Gamma_0(N)$, we have $\sigma_* \omega^k = 0$, reflecting that there are no odd weight modular forms of this level. 
\end{rem}

We will take \emph{$R$-valued modular forms} (resp.\ \emph{cusp forms}) to be the \'etale global sections of $\omega^k$ (resp.\ $\omega^k(-C)$) over $\cX_R$, where $R$ is some $\Z[1/6N]$-algebra. We denote these by 
\begin{align*}
& M_{k,R} := M_{k,R}(N, \Delta) := H^0(\cX_R, \omega^k), \\ 
& S_{k,R} := S_{k,R}(N, \Delta) := H^0(\cX_R, \omega^k(-C)),
\end{align*}
dropping the level when it is understood from context. For $R=\Z_p$, we will simply denote $M_k := M_{k,\Z_p}$, and $S_k := S_{k,\Z_p}$.

\begin{prop}
\label{prop: coherent MFs}
Let $R$ be a $\Z[1/6N]$-algebra and let $k \in \Z$. 
\begin{enumerate}
    \item For any $i \geq 0$, there is a natural isomorphism
    \[
    H^i(\cX, \omega^k) \isoto H^i(X, \sigma_*\omega^k). 
    \]
    \item Let $i \geq 0$. If $k \neq 1$, then the natural map
    \[
    \alpha_{i,R} : H^i(\cX, \omega^k) \otimes_{\Z[1/6N]} R \to H^i(\cX_R, \omega^k)
    \]
    is an isomorphism and, in particular, $H^i(\cX, \omega^k)$ is a finitely generated and flat $\Z[1/6N]$-module. 
    \item The standard $q$-expansion map (see e.g.\ \cite[\S VII.3]{DeligneRapoport})
    \[
    H^0(\cX_R, \omega^k) \to R\lb q\rb,
    \]
    is injective. If $k \neq 1$, the isomorphism onto the image is functorial in $R$, i.e.\ the image commutes with base change. 
\end{enumerate}
The statements above are also true when $\omega^k(-C)$ replaces $\omega^k$. 
\begin{enumerate}[start=4]
    \item For $k \geq 2$, $H^i(\cX_R, \omega^k) = 0$ for every $i > 0$.
    \item For $k \geq 3$, $H^i(\cX_R, \omega^k(-C)) = 0$ for every $i > 0$. 
For $k=2$, there is a canonical isomorphism $H^1(\cX_R,\omega^2(-C)) \cong R$. 
\end{enumerate}
\end{prop}

One instance of the functoriality of the isomorphism onto the image is that if $R' \subset R$ is a $\Z[1/6N]$-subalgebra, the modular forms over $R'$ correspond to exactly those modular forms over $R$ whose $q$-series is valued in $R'$ (cf.\ \cite[Prop.\ 2.7]{GrossTameness}). 

\begin{proof}
Claim (1) follows from the tameness of $\cX_{\Z[1/6N]}$, Lemma \ref{lem: tame stack}. 

To establish claim (2), we use the Kodaira--Spencer isomorphism $\omega^2(-C) \cong \Omega_{X}$, (see \cite[\S A1.3.17]{katz1973p}) and the well-known facts that \[H^0(X, \omega^k) = 0, \text{ if }k < 0, \qquad  H^0(X, \omega^k(-C)) = 0, \text{ if } k \leq 0.\]
Hence by Serre duality, $H^1(X, \omega^k) = 0$ for $k \geq 2$ and $H^1(X, \omega^k(-C)) = 0$ for $k > 2$. This background includes claims (4)--(5). 

On the other hand, each of $H^0(X, \omega^0)$ and $H^1(X, \omega^2(-C))$ is $\Z[1/6N]$-free of rank $1$. Also, because $\omega^k$ (resp.\ $\omega^k(-C)$) is a line bundle and $\cX/\Z[1/6N]$ is a tame flat stack, we only need to concern ourselves with cohomological degrees $i=0,1$. Putting the above facts together, we also obtain that $H^i(X, \omega^k)$ and $H^i(X, \omega^k(-C))$ are $\Z[1/6N]$-flat for $k \neq 1$ (any defect to flatness would appear in the Serre dual). 

First we prove (2) when $R$ is a quotient ring of $\Z[1/6N]$, hence of the form $R = \Z[1/6N]/(x)$ for some $0 \neq x \in \Z[1/6N]$. Considering the short exact sequence of sheaves $\omega^k \buildrel{x \cdot}\over\lra \omega^k \to \omega^k/x\omega^k$, its cohomology long exact sequence shows that $\alpha_{1,R}$ is an isomorphism and that the obstruction to $\alpha_{0,R}$ being an isomorphism is the $x$-torsion submodule of $H^1(X, \omega^k)$, which vanishes according to the $\Z[1/6N]$-flatness claims above. Thus claim (2) for any $R$ follows, since $R\Gamma(\cX,\omega^k)$ is perfect and has flat cohomology. 

Claim (3) and the functoriality with respect to injective algebra maps is present in \cite[\S VII.3, Thm.\ 3.9]{DeligneRapoport}. Then, for $k \neq 1$, the extension to arbitrary $\Z[1/6N]$-algebra maps follows from claim (2). 
\end{proof}

\subsubsection{Eisenstein series}
\label{sssec: Eisenstein series}
For a congruence subgroup $\Gamma_\Delta$, the space of cusp forms $S_{k,\oQ}(N, \Delta)$ admits a Hecke stable complement in $M_{k,\oQ}(N, \Delta)$, denoted by $\mathcal{E}_{k,\oQ}(N, \Delta)$. While this subspace can be defined by orthogonality with respect to the Petersson scalar product, a $\oQ$-rational basis will be given explicitly below under the assumption that $N$ is squarefree. 

Let $N\geq 1$ be a squarefree integer, and consider a pair of primitive Dirichlet characters $(\psi, \varphi)$ of conductors  $(N_{\psi}, N_{\varphi})$  and signs $(\epsilon_{\psi},\epsilon_{\varphi})$, such that: 
\begin{itemize}
\item $N_{\psi}N_{\varphi} \mid N$;
\item $\epsilon_{\psi} \epsilon_{\varphi} = (-1)^k$;
\item the character $(\psi \varphi) \colon (\Z/N \Z)^{\times} \to \ol \Q^{\times}$ is trivial on $\Delta$.
\end{itemize}
For a weight $k\geq 2$ and a pair $(\psi, \varphi)$ as above, we define normalized Eisenstein series 
 \[ 
 E_k(\psi,\varphi)(q) = \frac{\delta(\psi) L(1-k,\varphi)}{2} +\sum_{n \geq 1} q^n \sum_{m \mid n}   \psi \Big( \frac{n}{m} \Big)\varphi(m)m^{k-1}, 
 \]
 where $\delta(\psi) = 1$ if $N_{\psi} = 1$ and 0 otherwise. The normalization is $a_1(E_k(\psi,\varphi)) = 1$. 
 
 For $(k,\psi, \varphi) \neq (2, \mathbbm 1, \mathbbm 1)$, $E_k(\psi,\varphi)(q)$ is the $q$-expansion of a modular form of weight $k$ and character $\psi \varphi$. A basis of $\mathcal{E}_{k,\oQ}(N,\Delta)$ can be chosen as follows. Consider the triples $(\psi,\varphi,t)$ where $\psi$ and $\varphi$ are Dirichlet characters as above and $t$ is a positive integer such that $tN_{\psi}N_{\varphi} \mid N$; if $k=2$, we further impose that $(\psi,\varphi,t)\neq (\mathbbm 1, \mathbbm 1, 1)$. The $q$-series
\begin{equation}
\label{eq:Eisensteinseries}
E_k(\psi, \varphi,t)(q) = 
\begin{cases} 
E_k(\psi,\varphi)( q^t) & \text{ if } (k,\psi, \varphi)\neq (2,\mathbbm 1, \mathbbm 1)  \\ 
E_2(q)-tE_2(q^t) & \text{ if } k=2\text{ and }\psi=\varphi=\mathbbm 1
\end{cases}
\end{equation}
are the $q$-expansions of a basis of the Eisenstein subspace of modular forms of weight $k$ and level $\Gamma_\Delta$ (see \cite[\S4.5-4.6]{DS2005} for the case $\Delta=\{ 1\}$; the general case easily follows). When $t=1$, we omit $t$ from the Eisenstein series notation and call the Eisenstein series $E_k(\psi,\varphi)$ \emph{primitive}. In the case of $k=2$ and $\psi=\varphi=\mathbbm{1}$, we obtain $E_2(q)$ as in \eqref{eq: Ek def}; we consider $E_2(q)$ to be primitive. 

\subsubsection{Fundamental class} 

For any level $\Gamma_\Delta$, according to Proposition \ref{prop: coherent MFs}, there is a fundamental class providing a canonical isomorphism $H^1(\cX, \omega^2(-C)) \cong \Z_p$. This is compatible via Serre duality with the usual canonical isomorphism $H^0(\cX, \cO) \cong \Z_p$ interpreting $\Z_p$ as constant functions on $\cX$. 

As is well known, a self-correspondence over a curve acts on the fundamental class and on constant functions by multiplication by its degree.

\subsection{Hecke and Atkin--Lehner operators}
\label{subsec: HeckeOps} 
We will fix some conventions regarding Hecke operators acting on spaces of modular forms of level $(N, \Delta)$ for a subgroup $\Delta \subset (\Z/N\Z)^{\times}$.  
We will then restrict to the case of a squarefree integer $N$, and consider the Hecke algebras generated by all unramified Hecke operators and a choice of ``standard'' or Atkin--Lehner operators at primes dividing $N$.

Let $N\geq 1$ be an integer, let $\Delta\subset\left(\Z/N\Z\right)^\times$ be a subgroup, and let $R$ be a $\Z[1/6N]$-algebra. On the space of modular forms of level $M_{k,R}(N, \Delta)$, we define the actions of certain Hecke operators. 

\begin{itemize}
    \item 
For a prime number $\ell$, the self-correspondences on $\cX_{\Delta}$ labeled by 
\[
T_{\ell}, \text { for  } \ell \nmid N, \quad U_{\ell} \text { for  } \ell \mid N,
\]
define an action on cohomology over $\cX_\Delta$. Thanks to the tameness of $\cX_\Delta$, this descends compatibly to self-correspondences over $X_\Delta$, which induces endomorphisms of $M_{k,R}(N, \Delta)$, cf.\ \cite[\S3]{GrossTameness}; we abuse notation by using the same symbols for this action.

\item For a divisor $e \mid N$ that is AL-admissible for $(N, \Delta)$, the Atkin--Lehner operator $\bw_e$ is the automorphism of $M_{k, R}(N, \Delta)$ defined as follows. For a modular form $f \in M_{k, R}(N, \Delta)$, we let 
    \[
(\mathbf w_{e}f)(E, C_{e}, \iota_{N/e})=\xi^{*}(f(w_{e}(E,C_{e}, \iota_{N/e}))), 
    \]
    where $\xi: E \to E/C_{e}$ is the quotient map and $w_{e}$ is defined as in \eqref{eq: A-L def}. 
    
\item For $(d,N)=1$, the diamond operators $\dia{d}$ is obtained from pullback by the automorphism of \eqref{eq: diamond def}. Note that by our conventions on the level $\Gamma_\Delta$, the diamond action factors through $(\Z/N\Z)^\times \rsurj (\Z/N\Z)^\times/\Delta$.
\end{itemize}

As usual, the Hecke operators $T_\ell$ and $U_\ell$ act on $q$-expansions: let $f$ and  $\dia{\ell}f\in M_{k,R}(N, \Delta)$ have $q$-expansions
\[
f(q)=\sum_{n=0}^\infty a_nq^n, \qquad 
(\dia{\ell}f)(q)=\sum_{n=0}^\infty b_nq^n.
\]
Then, we have
\begin{equation}
\begin{cases}
(T_\ell f)(q)= \sum_{n=0}^\infty a_{n\ell}q^n+\ell^{k-1}\sum_{n=0}^\infty b_n q^{n\ell},\\
(U_\ell f)(q)=\sum_{n=0}^\infty a_{n\ell}q^n.
\end{cases}
\end{equation}

Lastly, it is well known that the operators 
\[
T_{\ell}, \text { for  } \ell \nmid N, \quad U_{\ell} \text { for  } \ell \mid N, \quad \dia{d} \text{ for } (d, N)=1
\]
all commute with each other. When $e$ is AL-admissible for $(N, \Delta)$, the Atkin--Lehner operator $\mathbf{w}_e$ commutes with $T_{\ell}$ for $\ell \nmid N$, $U_\ell$ for $\ell \mid N/e$, and with diamond operators.

\begin{rem}
    \label{rem: ramified Hecke op facts}
For a prime $\ell$ that is AL-admissible for $(N,\Delta)$, the comparison between the actions of the ramified Hecke operators $U_\ell$ and $\mathbf{w}_\ell$ is well known. It will be convenient for later use to record their relation:
    \begin{enumerate}[label=(\roman*)]
    \item (Proposition \ref{prop:U-AL relation}) On the $\ell$-newspace $U_\ell$ and $\mathbf{w}_\ell$ commute, and satisfy the relation 
    \[
    U_\ell = -\ell^{-1}\mathbf{w}_\ell=-\ell^{k-1}\lr{\ell}_{N/\ell}\mathbf{w}_\ell^{-1}. 
    \]
    \item on the whole space, $\mathbf{w}_\ell^2 = \ell^k \lr{\ell}_{N/\ell}$
    \item on the $\ell$-old subspace, $U_\ell$ satisfies $U_\ell^2-T_\ell U_\ell + \ell^{k-1}\lr{\ell}_{N/\ell} = 0$. 
    \end{enumerate}
    More details on (ii) and (iii) are discussed in the proof of Proposition \ref{prop: stabilizations}. While it is conjectured that $U_\ell$ acts semi-simply (known for $k=2$ \cite[Thm.\ 2.1]{ColemanEdixhoven}), its semi-simplicity is not required for the $R$-to-$\bT$ comparisons we carry out in \S\ref{sec: R to T surjection}. 
\end{rem}

\begin{rem}
For a prime $\ell \mid\mid N$, a notion of Atkin--Lehner operator of level $N$ can be defined for any pair $(N, \Delta)$---see, for example, \cite[\S1.2]{ohta1}. This definition depends on the choice of a primitive $\ell$-th root of unity $\zeta$. The resulting operator $w_{\zeta}$ coincides with $\mathbf{w}_{\ell}$ when $\ell$ is AL-admissible for $(N, \Delta)$. However, this operator does not commute with diamond operators in general, which motivates the restriction to pairs $(N, \Delta)$ for which $\ell$ is AL-admissible.
\end{rem}

We now restrict our attention to the case in which $N$ is squarefree, which will be the running assumption for the rest of the paper. Let $\cN$ be the set of prime divisors of $N$, and let $\Delta$ be a subgroup of $(\Z/N\Z)^{\times}$. Also, fix a choice of set $\cS \subset \cN$ such that each prime $\ell\in \cN\smallsetminus\cS$ is AL-admissible for $(N,\Delta)$.

\begin{defn}
\label{defn: Hecke algebras} For $N$, $\Delta$, and $\cS\subset\cN$ as above, we define the Hecke algebras $\nlTwt{\Delta}{\cS}{k}$ and $\nlTwt{\Delta}{\cS}{k}^\circ$ to be the $\Z_p$-subalgebras of 
\[
\End_{\mathbb Z_p}(M_{k,\Z_p}(N,\Delta)) \;\;\text{and}\;\; \End_{\mathbb Z_p}(S_{k,\Z_p}(N,\Delta)),
\]
respectively, generated by the Hecke operators 
\begin{itemize}
\item $T_q$ for primes $q \notin\cN$, 
\item $U_\ell$ for primes $\ell\in\cS\subset\cN$, 
\item $\mathbf{w}_\ell$ for primes $\ell \in \cN\smallsetminus\cS$, and 
\item $\dia{d}_N=\dia{d}$ for $(d, N)=1$.
\end{itemize}
At times, it will also be useful to consider two subalgebras of $\nlTwt{\Delta}{\cS}{k}$:
\begin{itemize}
\item $\tilde{\mathbb{T}}_{\Delta,k}^\mathrm{ur}$ denotes the subalgebra generated by the operators $T_q$ for $q\notin\cN$ and $\dia{d}$ for $d\in(\Z/N\Z)^\times$. We call $\tilde \bT_{\Delta,k}^{\mathrm{ur}}$ the unramified Hecke algebra for $\Gamma_\Delta$. 
\item $\nlTwt{\Delta}{\cS}{k}^{(\ell)}$ denotes the subalgebra generated by the same operators as in $\nlTwt{\Delta}{\cS}{k}$ except that the ramified operator at $\ell$ (either $U_\ell$ or $\mathbf{w}_\ell$) is omitted.
\end{itemize}
\end{defn}

\begin{rem}
\label{rem: A-L scaling comparison}
For comparison with previous works and alternative choices of normalizations of Atkin--Lehner operators, we remark that $\mathbf{w}_\ell$ agrees with the notation in \cite[Def. 1.2.12]{ohta2}. A different normalization, denoted as $``|_kw_\ell"$ in \cite[Def. 1.3.6]{ohta2}, satisfies  
\[
\mathbf{w}_\ell = \ell^{k/2}(|_kw_\ell). 
\]
For weight $k=2$, $|_2 w_\ell$ matches pullback of differentials under the Kodaira--Spencer isomorphism. The choice $\mathbf{w}_\ell$ is more natural when including odd weights in the definition, as $|_kw_{\ell}$ would introduce a choice of sign of a square root of $\ell^k$ that is not necessary for comparison with Galois representations. The local deformation theory for modular forms of level $\Gamma_0(N)$ for a squarefree $N$,  formulated in \cite{WWE5} and recalled in \S \ref{subsec: local def compare U and W}, is adapted to the choice of $|_2 w_{\ell}$. 
\end{rem}

We conclude this subsection by defining a space of modular forms and a corresponding Hecke algebra that includes, in some sense, the ``missing Eisenstein series'' of weight $2$ with $(\psi, \varphi) = (\mathbbm 1, \mathbbm 1)$ discussed in \S\ref{sssec: Eisenstein series}. 

\begin{defn}
\label{defn: M and T all}
For $k \in \Z_{\geq 2}$, denote
\begin{equation}
\label{M_kall}
M_{k,R}^\all(N, \Delta):=
M_{k,R}(N, \Delta)\oplus  H^1(\cX_{\Delta,R},\omega^k(-C)). 
\end{equation} 
According to Proposition \ref{prop: coherent MFs}, we have $M_{k,R}^\all(N, \Delta) = M_{k,R}(N, \Delta)$ for $k > 2$ and, when $k=2$, 
\[
M_{2,R}^\all(N,\Delta)\cong 
M_{2,R}(N,\Delta)\oplus  R. 
\]
Let $\nlTwt{\Delta}{\cS}{k}^{\all}$ be the $\Z_p$-subalgebra of $\End_{\Z_p}(M_{k,\Z_p}^\all(N,\Delta))$ generated by the Hecke operators listed in Definition \ref{defn: Hecke algebras}. Note that each summand of $\eqref{M_kall}$ is Hecke stable and that $\nlTwt{\Delta}{\cS}{k}^{\all} \cong \nlTwt{\Delta}{\cS}{k}$ for $k > 2$. 
\end{defn}

\begin{lemma}
\label{lem: Tall deg}
Given any $\cS\subset\cN$ as above, the Hecke operators of Definition \ref{defn: Hecke algebras} act on $H^1(X_\Delta, \omega^2(-C))$ via $\nlTwt{\Delta}{\cS}{2}^{\all}$, realizing the eigensystem 
\begin{equation}
\label{eq: deg eigensystem}
\lambda^{\deg}_\cS  \colon {\nlTwt{\Delta}{\cS}{2}}^{\all} \to \Z_p
\end{equation}
characterized by 
\begin{itemize}
        \item $\dia{d} \mapsto 1$ for $d \in (\Z/N\Z)^\times$, 
        \item $T_q \mapsto q+1$ for primes $q \nmid N$,
        \item $U_\ell \mapsto \ell$ for $\ell \in \cS$,
        \item $\mathbf{w}_\ell \mapsto \ell$ for $\ell \in \cN \smallsetminus \cS$. 
    \end{itemize}
We refer to $\lambda^{\deg}_\cS$ as the degree Hecke eigensystem for the set $\cS$. 
\end{lemma}

\begin{proof}
All of these claims rely on the Kodaira--Spencer isomorphism (see Proposition \ref{prop: coherent MFs}). The first three then follow from the fact that a self-correspondence of a proper smooth algebraic curve acts on the fundamental class by scaling by its degree. For the final claim, because $w_\ell$ is an automorphism of $X_\Delta$, its degree is $1$. The extra scalar $\ell$ arises from the fact that the Kodaira--Spencer isomorphism $\omega^2(-C) \isoto \Omega_{X_\Delta}$ sends $\xi^*$ on $\omega^2(-C)$, in the notation of \eqref{eq: A-L def}, to $\ell$ times the pullback of differentials. 
\end{proof}

\subsection{Duality}
\label{subsec: duality} 

The aim of this section is to prove duality statements relating the Hecke algebra $\nlTwt{\Delta}{\cS}{k}$ and its space of modular forms $M_k$ of level $\Gamma_\Delta$ over $\Z_p$. While many statements of this flavor are available in the literature, our goal is to obtain looser restrictions on the level, greater flexibility of choices of ramified Hecke operators, and precise characterizations of the failure of $\Z_p$-perfect duality. 

When the normalized Eisenstein series $E_k(\psi,\varphi)$ has a non-zero constant term (of its $q$-series), we write $G_k(\psi,\varphi)$ to denote an alternate normalization: the scalar multiple of $E_k(\psi,\varphi)$ such that its constant term is equal to $1$. There exist $(k, \psi,\varphi)$ such that $E_k(\psi,\varphi)$ is not $p$-integral in the sense that $E_k(\psi,\varphi) \not\in M_{k,\oZ_p}$; likewise, there exist non-$p$-integral $G_k(\psi,\varphi)$. 

The main result of this section is the following duality statement. 

\begin{prop} 
\label{prop:duality}
Let $k \in \Z_{\geq 2}$ and adopt the setup of \S\ref{subsec: HeckeOps} for Hecke algebras and modular forms over $\Z_p$. The map $(T,f) \mapsto a_1(Tf)$ induces non-degenerate pairings
\[
\lr{-,-} : \nlTwt{\Delta}{\cS}{k} \times M_{k,\Z_p}(N, \Delta) \to \Z_p \ \text{ and } \  \lr{-,-}^\circ : \nlTwt{\Delta}{\cS}{k}^\circ \times S_{k,\Z_p}(N, \Delta) \to \Z_p.
\]
\begin{enumerate}
    \item The pairing $\lr{-,-}^\circ$ is perfect. 
    \item The pairing $\lr{-,-}$ is perfect if and only if $(p-1)\nmid k$.
    \item If $(p-1) \mid k$, then the cokernel of each of the injections
    \begin{equation}
    \label{eq: bad duals}
    \nlTwt{\Delta}{\cS}{k} \rinj \Hom_{\Z_p}(M_{k,\Z_p}(N, \Delta),\Z_p), \quad M_{k,\Z_p}(N, \Delta) \rinj \Hom_{\Z_p}(\nlTwt{\Delta}{\cS}{k},\Z_p)
    \end{equation}
    is isomorphic as an abelian group to $\Z/p^t\Z$, where $t = 1 + v_p(k)$. Moreover, the cokernel of each inclusion is concentrated at the residual Hecke eigensystem of $G_k(\mathbbm 1,\mathbbm 1) \pmod{p}$. In particular, if $\m \subset \nlTwt{\Delta}{\cS}{k}$ does not annihilate $G_k(\mathbbm 1,\mathbbm 1) \pmod{p}$, then the localization of $\lr{-,-}$ at $\m$ is perfect. 
\end{enumerate}
\end{prop}

\begin{rem}
\label{rem: Ek mod Gk}
Let $(p-1) \mid k$. The Hecke eigenvalues of $G_k(\mathbbm 1, \mathbbm 1) \in M_{k,\Z_p/p^t\Z_p}(N, \Delta)$ are recorded in Proposition \ref{prop: constant is eigen}. Of note, although $G_k(\mathbbm 1, \mathbbm 1)$ is not eigen for ramified Hecke operators, it becomes eigen modulo $p^t$. 
\end{rem}

Here is an even more explicit description of the cokernels of the injections \eqref{eq: bad duals}. Let $T_0 \in \nlTwt{\Delta}{\cS}{k}[1/p] = \nlTwt{\Delta}{\cS}{k} \otimes_{\Z_p} \Q_p$ denote the element, determined by the non-degeneracy of $\lr{-,-}$, that sends $f \in M_{k,\Z_p}(N, \Delta)$ to its constant term $a_0(f) \in \Z_p$, i.e.\ such that $\lr{T_0,f} = a_0(f)$. 

\begin{cor}
\label{cor: explicit bad dual coker}
Adopt the setting of Proposition \ref{prop:duality} and assume that $(p-1)\mid k$. The cokernel of each of the injections of Proposition \ref{prop:duality} is isomorphic to $\Z_p/p^t\Z_p$. 
\begin{enumerate}
\item The cokernel of $\nlTwt{\Delta}{\cS}{k} \rinj \Hom_{\Z_p}(M_{k,\Z_p}(N, \Delta),\Z_p)$ is generated by any 
\[\alpha : M_{k,\Z_p}(N, \Delta) \to \Z_p\] that sends $G_k(\mathbbm 1,\mathbbm 1)$ to $1$, such as $\lr{T_0,-}$. 
\item The cokernel of $M_{k,\Z_p}(N, \Delta) \rinj \Hom_{\Z_p}(\nlTwt{\Delta}{\cS}{k}, \Z_p)$ is generated by the $\Z_p$-linear homomorphism $\lr{-,E_k(\mathbbm 1,\mathbbm 1)}: \nlTwt{\Delta}{\cS}{k} \to \Z_p$. 
\end{enumerate}
The $\nlTwt{\Delta}{\cS}{k}$-action on these cokernels is given by the scalar action on 
\[
\ol G_k(\mathbbm 1, \mathbbm 1) \in M_{k, \Z_p/p^t\Z_p}(N,\Delta).
\]
\end{cor}

Proposition \ref{prop: constant is eigen} states the scalar Hecke action on $\ol G_k(\mathbbm 1, \mathbbm 1)$. 

To prove Proposition \ref{prop:duality}, we adapt an approach due to Ohta \cite[\S\S1--2]{ohta2}. While Ohta's argument is written for level $\Gamma_0(N)$, it readily generalizes to our level $\Gamma_\Delta$ setting because we only include Atkin--Lehner operators at primes $\ell$ for which $\left(\Z/\ell\Z\right)^\times\subset\Delta$. Of note, Ohta's notation ``$M_k^A(..)$'' refers to Katz modular forms, which matches our notion $M_{k,R} = H^0(\cX_{\Delta,R}, \omega^k)$ of \S\ref{subsec:mod forms}.

We first recall the definition of the level-raising operators from modular forms of level $N$ to modular forms of level $M$ with $N \mid M$. In the notation of \S{\ref{subsubsec: vary level}}, consider a positive divisor $e$ of $M/N$. For any $R=\Z[1/6M]$-algebra, given a modular form $f \in M_{k,R}(N, \Delta)$, the definition 
\[(B_{e}f)(E, \iota_{M}):=e^{-k}(\xi^{*}f)(B_{e}(E, \iota_{M}))\]
where $\xi: E\to E/\iota_{M}(\mu_e)$ is the quotient map, defines a map 
\[
B_{e}\colon M_{k, R}(N, \Delta) \to M_{k,R}(M, \Delta_M), 
\]
where $\Delta_M$ is the preimage of $\Delta$ under the projection \[
(\Z/M\Z)^{\times}\to (\Z/N\Z)^{\times}.\] The level-raising operators $B_{e}$ commute with diamond operators, and with Hecke operators $T_n$ for every $n$ coprime with $M/N$. If $d$ is AL-admissible for $(N, \Delta)$ and $(d, M/N)=1$, then $d$ is also AL-admissible for $(M, \Delta_M)$ and the action of the respective Atkin--Lehner operators $\mathbf{w}_d$ commutes with $B_{e}$. For a modular form $f$, the effect on $q$-expansions is 
\[
(B_e f)(q)=f(q^e).
\]

Now, let $N\in \Z_{>0}$ and $\Delta \subset (\Z/N\Z)^{\times}$. Given a form $f \in M_{k,R}(N, \Delta)$, where $R$ is a $\Z[1/6N]$-algebra, we denote 
\[
f^{[\ell]}:=(1-B_{\ell} U_{\ell}) \cdot f \in M_{k,R}(N\ell,\Delta_{N\ell})
\] 
for a prime $\ell \mid N$. If $f(q)=\sum_{n=0}^\infty a_nq^n$, one immediately checks that 
\[
f^{[\ell]}(q)=\sum_{\substack{n=0\\\ell\nmid n}}^\infty a_nq^n.
\]
In addition, if $\ell$ and $\ell'$ are distinct prime divisors of $N$, the operators $(1-B_{\ell}U_{\ell})$ and $(1-B_{\ell'}U_{\ell'})$ commute. So, for a squarefree divisor $m\in \Z_{>0}$ of $N$, the notation
\[
f^{[m]}:=\prod_{\ell \mid m}(1-B_{\ell}U_{\ell}) f\in M_{k, R}(Nm, \Delta_{Nm}),
\]
where the product runs over the prime divisors of $m$, is well-defined and gives 
\[
f^{[m]}(q)=\sum_{\substack{n=0\\(n,m)=1}}^\infty a_nq^{n}.
\]
In addition, if $e\mid N$ is AL-admissible for $(N, \Delta)$, and $m$ is a squarefree divisor of $N$ such that $(e, m)=1$, then $e$ is AL-admissible for $(Nm, \Delta_{Nm})$ and   
\begin{equation}
\label{eq: w deplete commute}
\dia{d}\mathbf{w}_{e}(f^{[m]})=\left(\dia{d}\mathbf{w}_{e}f\right)^{[m]}
\end{equation}
for every $(d,Nm)=1.$

\begin{lemma}
\label{lem: ohta} 
Let $N\in \Z_{>1}$, let $\Delta$ be a subgroup of $(\Z/N\Z)^{\times}$, let $\ell \mid N$ be a prime that is AL-admissible for $(N, \Delta)$. For a $\Z[1/6N]$-algebra $R$, let $f\in M_{k,R}(N, \Delta)$ be a modular form whose $q$-expansion satisfies $f(q)=\sum _{n=0}^{\infty} b_nq^{n\ell}$. Then, there exists a form $g \in M_{k, R}(N/\ell, \Delta \cap (\Z/(N/\ell)\Z)^{\times})$ with $q$-expansion $g(q)=\sum _{n=0}^{\infty} b_nq^{n}$. Moreover, 
\[
f=\ell^{-k} \dia{\ell}_{N/\ell}^{-1}\circ \mathbf{w}_{\ell} g.
\]

\end{lemma}

\begin{proof}
The proof can readily be adapted from that the case in of $\Delta=(\Z/N\Z)^{\times}$ treated in \cite [Lem.\ 2.1.1]{ohta2}. We omit the details.
\end{proof}

\begin{lemma} 
\label{lem: f is constant}
Let $N \in\Z_{\geq 1}$, let $\Delta\subset (\Z/N\Z)^{\times}$, and let $R$ be a $\Z[1/6N]$-algebra. Let  $M \mid N$ be squarefree and AL-admissible for $(N, \Delta)$. 
If $f \in M_{k,R} (N, \Delta)$ is a modular form such that
\begin{equation}
\label{eq: AL-vanishing}
a_n(\dia{d}\mathbf{w}_e f)=0 
\end{equation}
for every $n\in \Z_{> 0}$ with $(n,M)=1$, every $e \mid M$, and every $(d, N)=1$, then $f(q)$ is constant. 
\end{lemma}

\begin{proof}
We prove this by induction on the number of prime divisors of $M$. Note that, as $M$ is squarefree, each divisor of $M$ is also AL-admissible for $(N, \Delta)$. The case $M=1$ is trivial. Let $M=m\ell \in \Z_{>1}$ be AL-admissible for $(N, \Delta)$ for some prime number $\ell$, and assume that $f$ satisfies the assumption and assume that the desired claim holds for $m$.
Let $e \mid m$, let $d$ be an integer coprime with $N$ and let 
\[
g_{0}:=(\dia{d}\bw_{e}f)^{[m]} \in M_{k, R}(Nm, \Delta_{Nm}).
\]
By assumption, $g_0 \in R\lb q^{\ell}\rb$, which by Lemma $\ref{lem: ohta}$ is of the form 
\[
g_0=\ell^{-k} \dia{\ell}_{Nm/\ell}^{-1} \circ \mathbf w_{\ell}g_1, \qquad g_0(q)=g_1(q^{\ell}) 
\]
for a form 
\[
g_1 \in M_{k, R}(Nm/\ell, \Delta_{Nm} \cap (\Z/(Nm/\ell)\Z)^{\times}) \subset M_{k, R}(Nm, \Delta_{Nm}),
\]
where the inclusion is given by $B_1$. Moreover, by the relation $\mathbf{w}_{\ell}^2=\ell^k\cdot \dia{\ell}$, the form $g_1$ can be written as
\[
g_1=\mathbf w_{\ell}((\dia{d} \mathbf w_{e}f)^{[m]})=
(\dia{d}\mathbf w_{\ell e}f)^{[m]}, 
\]
as $\ell \nmid m$ by \eqref{eq: w deplete commute}.  It then follows from the assumption \eqref{eq: AL-vanishing} that $g_1(q)\in R\lb q^{\ell}\rb$. Proceeding as above and applying Lemma \ref{lem: ohta}, one obtains a sequence $(g_i)$ of elements in  $M_{k, R}(Nm, \Delta_{Nm})$ such that $g_i(q)=g_{i+1}(q^{\ell})$ and
\[
g_i=\mathbf w_{\ell}^ig_0=(\ell^k \dia{\ell})^{\lfloor{i/2}\rfloor}\mathbf{w}_{\ell}^{{i-2\lfloor{i/2}\rfloor}}g_0.
\]
In particular, this means $g_0(q)=g_{i}(q^{\ell^i})$, so if we let $r$ be the order of $\dia{\ell}_{Nm/\ell}$, one obtains that  
\[
g_{2r}(q)=\ell^{rk}g_0, \quad g_{0}(q)=g_{2r}(q^{\ell^{2r}}).
\]
This forces $g_0=(\dia{d}\mathbf{w}_{e} f)^{[m]}$ to be constant, which shows that 
\[
a_{n}(\dia{d}\mathbf{w}_ef)=0 
\]
for every $(n, m)=1$. The conclusion now follows from inductive hypothesis. 
\end{proof}

\begin{proof}[Proof of Proposition \ref{prop:duality}]
We first prove non-degeneracy of the pairing. The case where  $\cS = \cN$, that is, all ramified Hecke operators are chosen to be $U_{\ell}$, is straightforward due to the $q$-expansion principle of Proposition \ref{prop: coherent MFs}, the well-known fact that
 \[
\lr{T_n, f} = a_n(f), \quad \lr{U_\ell, f} = a_\ell(f), \quad \text{ for } (N,n) = 1, \ell \in \cS,
\]
and the fact that no modular form of positive weight over $\Z_p$ has a constant $q$-series. 
 
For a general subset $\cS \subset \cN$, Lemma \ref{lem: f is constant} allows one to replace any $U_\ell$ with $\mathbf{w}_\ell$ in the same argument, proving non-degeneracy of the pairing. 
 
Thus, perfect duality of $\lr{-,-}$ is equivalent to the surjectivity of the map
\begin{equation}
\label{eq:surjectivity map}
M_{k,\Z_p}(N, \Delta)\longrightarrow\,\Hom_{\Z_p}(\nlTwt{\Delta}{\cS}{k},\Z_p). 
\end{equation}
(Because $\Z_p$ is a PID, the surjectivity of one of the injections of \eqref{eq: bad duals} implies the surjectivity of the other.) Let $\cN \setminus\cS = \{\ell_1,\dots,\ell_r\}$, and let
\[
\lambda: \nlTwt{\Delta}{\cS}{k}\to\,\Z_p
\]
be an arbitrary element in $\Hom(\nlTwt{\Delta}{\cS}{k},\Z_p)$. Since the pairing is non-degenerate, \eqref{eq:surjectivity map} becomes surjective after inverting $p$ on both sides. This implies that for each $\lambda$, there exists a minimal $m_\lambda \geq 0$ such that $p^{m_\lambda}\lambda$ is in the image of \eqref{eq:surjectivity map}. Fix $m_\lambda$ accordingly, and let $m \geq 0$ be the maximum of all $m_\lambda$. 

With $\lambda$ and $m_\lambda$ as specified, there exists $f\in M_{k,\Z_p}(N, \Delta)$ such that 
\[
(p^{m_\lambda}\lambda)(T)=a_1(Tf) \quad \text{ for all } \quad T \in \nlTwt{\Delta}{\cS}{k}.
\]
The minimality of $m_\lambda$ implies that $f \not \in pM_{k,\Z_p}(N, \Delta)$. Applying this to the operators $\dia{d}\mathbf{w}_{e}T_n$ for all $n$ with $(n,\ell_1\cdots\ell_r)=1$, all divisors $e\mid \ell_1\cdots\ell_r$, and all $d$ with $(d,N)=1$, we obtain
\begin{align}
\label{eq:f coeff vanish1}
a_1(T_n \dia{d} \mathbf{w}_{e}f)=a_n(\dia{d}\mathbf{w}_{e}f)\in p^{m_\lambda}\Z_p.
\end{align}

Suppose that $m_\lambda \geq 1$, and consider the image $\overline{f}$ of $f$ under the map
\[
M_{k,\Z_p}(N, \Delta)\longrightarrow M_{k,\Z_p/p^{m_\lambda}\Z_p}(N, \Delta).
\]
According to Lemmas \ref{lem: ohta} and \ref{lem: f is constant}, a form $\overline{f}$ satisfying (\ref{eq:f coeff vanish1}) must have a constant $q$-expansion (mod $p^{m_\lambda}$). Because $f \not\in pM_{k,\Z_p}(N,\Delta)$, this constant is a unit, that is, $\ol f(q) = \bar c$ for $\bar c \in (\Z/p^{m_\lambda}\Z)^\times$. 

Because the same argument applies to $\lr{-,-}^\circ$ yet cusp forms have vanishing constant term, we must have $m=0$ in the case of $\lr{-,-}^\circ$, which implies (1). 

Next we address (2), noting that $\lr{-,-}$ fails to be perfect if and only if $m \geq 1$ if and only if some $\ol f$ (and, equivalently, its lift $f$) exists as constructed above. By \cite[Cor.\ 4.4.2]{katz1973p}, there exists such an element of $M_{k,\Z_p/p^{m'}\Z_p}(N,\Delta)$ if and only if 
\[
(p-1)p^{m'-1} \mid k
\] (Katz's result applies to levels $N \geq 3$, but, because $p \geq 5$, levels $N=1,2$ may also be addressed by pulling back to full level $\Gamma(NN')$ for $(N',Np)=1$ and $N' \geq 3$). Thus, the proof of (2) is complete, and we know that $m \leq t$. 

Let us recall some basic facts about modular forms of level $1$, which we denote by $M_{k,R}(1)$. Like $M_{k,R}(1)$, let $S_{k,R}(1)$, $\tilde \bT_k(1)$, etc., refer to level $1$ objects with coefficients in $R$. Since our assumption $(p-1)\mid k$ implies that $k \geq 4$ is even, the $\Z_p$-rank of $M_k(1)/S_k(1)$ is $1$ (due to e.g.\ \eqref{es: degree}) and a complement of $S_{k,\Q_p}(1)$ in $M_{k,\Q_p}(1)$ is given by the $\Q_p$-span of the normalized Eisenstein series $E_k \in M_{k,\Q_p}(1)$. Recall that $a_0(E_k) = \zeta(1-k)/2$. And recall our definition that $G_k \in M_{k,\Z_p}(1)$ satisfies $G_k = (2/\zeta(1-k)) \cdot E_k$, so that $a_0(G_k) = 1$. By the von Staudt--Clausen theorem and the theory of $p$-adic $L$-functions \cite[\S5.2]{Washington}, the $p$-valuation of $\zeta(1-k)$ satisfies 
\begin{equation}
\label{eq: index t def}
v_p(\zeta(1-k)) = 
\left\{
\begin{array}{ll}
\geq 0 & (p-1) \nmid k \\ 
-1 - v_p(k) & (p-1) \mid k. 
\end{array}
\right.
\end{equation}

To prove (3) and to make a comment about the ``only if'' implication of (2), we may and do assume $(p-1) \mid k$, which implies that $G_k \in M_{k,\Z_p}(1)$. Denote \[
t = 1 + v_p(k)= -v_p(\zeta(1-k)) .\] Because $\ol G_k \in M_{k,\Z_p/p^t\Z_p}(1)$ has constant $q$-expansion $\ol G_k(q) =1$, by pulling back $G_k$ to level $\Gamma_\Delta$  one obtains a saturated element $\pi^*(G_k) \in M_{k,\Z_p}(N, \Delta)$, whose image in $\Hom_{\Z_p}(\nlTwt{\Delta}{\cS}{k},\Z_p)$ is divisible by $p^t$. This $\pi^*(G_k)$ gives a concrete witness of the ``only if'' implication of (2), and also it demonstrates that $m \geq t$. We already showed that $m \leq t$, so we conclude that $m=t$.

Returning to the choice of $\lambda$ and accompanying objects $m_\lambda \in \Z_{\geq 1}$, $f \in M_{k,\Z_p}(N,\Delta)$, and $\bar c \in \Z_p/p^{m_\lambda}\Z_p$ as above, let $c \in \Z_p$ lift $\bar c$. Notice that $f - c \pi^*(G_k) \in p^{m_\lambda} M_{k,\Z_p}(N,\Delta)$. Thus $\lambda \in \Z_p \cdot \pi^*(E_k) + M_{k,\Z_p}(N,\Delta)$, finishing the proof of (3). 
\end{proof}

\begin{proof}[Proof of Corollary \ref{cor: explicit bad dual coker}]
The proof of Proposition \ref{prop:duality} established the claim that $E_k(\mathbbm 1,\mathbbm 1)$ generates the cokernel of $M_k(N, \Delta) \rinj \Hom_{\Z_p}(\nlTwt{\Delta}{\cS}{k},\Z_p)$ under the assumption $(p-1) \mid k$, which implies claim (2). Claim (1) follows from applying $\Hom_{\Z_p}(-,\Z_p)$ to the SES $M_k \rinj \Hom_{\Z_p}(\nlTwt{\Delta}{\cS}{k},\Z_p) \rsurj \lr{\pi^*(E_k)}/\lr{\pi^*(G_k)}$, obtaining 
\[
\nlTwt{\Delta}{\cS}{k} \rinj \Hom_{\Z_p}(M_k(N,\Delta), \Z_p) \to \Ext^1_{\Z_p}\left(\frac{\lr{\pi^*(E_k)}}{\lr{\pi^*(G_k)}}, \Z_p\right) \cong \left(\frac{\lr{\pi^*(E_k)}}{\lr{\pi^*(G_k)}}\right)^\vee,
\]
where $(-)^\vee$ denotes the Pontryagin dual. The claim about the scalar Hecke eigensystem now follows from Proposition \ref{prop: constant is eigen}. 
\end{proof}

One consequence of the proof of Proposition \ref{prop:duality} will be used many times going forward, so we record it here. To be clear, the statement means that while $G_k(\mathbbm 1, \mathbbm 1) \in M_{k,\Z_p}(N,\Delta)$ is not an eigenform for ramified Hecke operators, its image $\ol G_k(\mathbbm 1, \mathbbm 1)$ in $M_{k,\Z_p/p^t\Z_p}(N,\Delta)$ is eigen. 

\begin{prop}
\label{prop: constant is eigen}
    Adopt the setting of Proposition \ref{prop:duality}, assume $(p-1)\mid k$, and let $t = 1+v_p(k)$. Then the Eisenstein series of level 1 taken modulo $p^t$, $\ol G_k \in M_{k,\Z_p/p^t\Z_p}(N, \Delta)$, is a Hecke eigenform for $\nlTwt{\Delta}{\cS}{k}$ (the full Hecke algebra of level $N$ as in Definition \ref{defn: Hecke algebras}, including ramified Hecke operators as specified by $\cS$). Its Hecke eigenvalues are given by
    \[
    T_q \mapsto 1+q^{-1},\ \lr{d} \mapsto 1,\ T_p \mapsto 1,\ U_\ell \mapsto 1,\ \mathbf{w}_{\ell'} \mapsto 1 \ \in \Z_p/p^t\Z_p 
    \]
    for primes $q \nmid Np$, $d \in (\Z/N\Z)^\times$, $\ell \in \cS$, and $\ell' \in \cN \setminus \cS$. 
\end{prop}

\begin{proof}
    For the unramified Hecke operators, $G_k$ is eigen over $\Z_p$ with $T_q$-eigenvalue $1 + q^{k-1}$, $\lr{d}$-eigenvalue $1$, and $T_p$-eigenvalue $1 + p^{k-1}$. The claimed $T_q$-eigenvalue in $\Z_p/p^t\Z_p$ follows from the definition of $t$, and likewise for $T_p$. 

    The claimed $U_\ell$- and $\mathbf{w}_{\ell'}$-eigenvalues follow immediately from the fact that the $q$-series of $\ol G_k$ in $\Z_p/p^t\Z_p \lb q\rb$ is constant (see the proof of Proposition \ref{prop:duality}), along with standard formulas for the action of these operators on the $\ell$-oldspace of $G_k$ spanned by $\{G_k(q),G_k(q^\ell)\}$ provided in \eqref{eq: Uell oldspace} and \eqref{eq: w_ell oldspace}. These are valid because $G_k$ is $T_\ell$-eigen at levels prime to $\ell$. 
\end{proof}
It is also instructive to work out the $U_\ell$- (resp.\ $\mathbf{w}_{\ell'}$-) eigenvalues of $\ol G_k$ by expressing $G_k$ in terms of the $U_\ell$-eigen (resp. $\mathbf{w}_{\ell'}$-eigen) stabilizations of $G_k$.

\section{Tame Iwasawa module structures}
\label{sec: tame structure}

We continue with the notation for modular curves and cohomology from the previous section. Let $G$ be an abelian $p$-group. The goal of this section is to establish the $\Lambda := \Z_p[G]$-module structure of coherent cohomology modules over modular curves $\cX_\Delta$ of level $N$ that admit a $G$-action via diamond operators (and an isomorphism between $G$ and some subquotient of $(\Z/N\Z)^\times$), as well as of the Hecke algebras acting on them. While $\Lambda$-flatness results for modules as above are well-known under mild conditions, we include an analysis of more degenerate cases, e.g. when the $\Z_p$-duality between modular forms and Hecke algebras is not perfect. 

As such a $G$-action can be non-trivial only when $\ell \equiv 1 \pmod{p}$ for some $\ell \mid N$, such a $\Lambda$ may be called a tame Iwasawa algebra, since $G$ will account for tame ramification at the prime $\ell$ via class field theory.

Following Lemma \ref{lem: modular curve Delta cover}, let $\pi$ be a $p$-power \'{e}tale cover of stacky modular curves over $\Z_p$
\begin{equation}
\label{eq: p cover}
\pi : \cX_{\Delta'} \to \cX_\Delta,
\end{equation}
for some subgroups $\Delta' \subset \Delta \subset (\Z/N\Z)^\times$. We let $G = \Delta/\Delta'$, an abelian $p$-group. Because $p \geq 5$, by tameness of these stacks (Lemma \ref{lem: tame stack}), we may and do refer to cohomology of  modular curves $X_{(-)}$ in place of the stacks $\cX_{(-)}$ in this section. Also, because all stabilizers have order prime to $p$, the map of coarse spaces $X_{\Delta'} \to X_\Delta$ is \'etale. For such fixed data of modular curves, we establish the following notation that we will use only in this section. 
\begin{itemize}
\item $M_k := H^0(X_\Delta, \omega^k)$ 
\item $S_k := H^0(X_\Delta, \omega^k(-C))$, where $C \subset X_\Delta$ is the divisor of the cusps
\item $M'_k := H^0(X_{\Delta'}, \pi^* \omega^k)$ 
\item $S'_k := H^0(X_{\Delta'}, \pi^*\omega^k(-C'))$, where $C' \subset X_{\Delta'}$ is the divisor of the cusps. 
\end{itemize}
The main results of this section give the $\Lambda$-module structure of $M'_k$ and $S'_k$. 

\subsection{Structure of modules of modular forms and of cusp forms}
\label{subsec: tame structure modular forms}

Let $\Lambda := \Z_p[G]$, let $\fa \subset \Lambda$ be its augmentation ideal, and let $\m_\Lambda\subset \Lambda$ be its maximal ideal.

\begin{theorem}
\label{thm: coherent cohom structure}
Let $k \in \Z_{\geq 2}$. The natural inclusion under pullback induces isomorphisms
\[
M_k \cong M^{\prime G}_k, \qquad 
S_k \cong S^{\prime G}_k. 
\]
Moreover, 
\begin{enumerate}
    \item $M'_k$ is $\Lambda$-flat. 
    \item If $k \geq 3$, $S'_k$ is $\Lambda$-flat. 
    \item $S'_2 \simeq \Lambda^{\oplus r} \oplus \Omega^2_\Lambda(\Lambda/\fa \Lambda)$, where $\Omega^2_\Lambda(\Lambda/\fa \Lambda)$ denotes a minimal second syzygy module for $\Lambda/\fa \Lambda$ as a $\Lambda$-module and where $r := (\rank_{\Z_p} S_2) - \log_p \#(G/pG)$. In particular, if $G$ is cyclic, then $\Omega^2_\Lambda(\Lambda/\fa \Lambda) \simeq \Lambda/\fa \Lambda$. 
    \item Both $H^1(X_{\Delta'}, \omega^2(-C'))$ and $H^1(X_\Delta, \omega^2(-C))$ are isomorphic as $\Lambda$-modules to $\Lambda/\fa\Lambda$. 
    \item The pullback map $H^1(X_\Delta, \omega^2(-C)) \rinj H^1(X_{\Delta'}, \omega^2(-C'))$ is given by multiplication by $\# G$, after canonical identifications of its source and target with $\Z_p$. 
\end{enumerate}
\end{theorem}

The minimal second syzygy module lies in an exact sequence
\[
0 \to \Omega^2_\Lambda(\Lambda/\fa \Lambda) \to \Lambda^{\oplus \log_p \#(G/pG)} \to \Lambda \rsurj \Lambda/\fa \Lambda \to 0
\]
defined by the first map $\Lambda^{\oplus \log_p \#(G/pG)} \to \Lambda$ in a $\Lambda$-projective resolution of $\Lambda/\fa\Lambda$.

Theorem \ref{thm: coherent cohom structure} follows from  propositions that admit a more general setting. 
\begin{itemize}
\item Let $X, X'$ be smooth connected proper curves over $\Z_p$, and let $\pi : X' \to X$ be an \'etale cover with finite abelian Galois $p$-group $G$. It follows that $\deg \pi = \# G$. 
\item Let $\cL/X$ be a line bundle with vanishing higher coherent cohomology: $H^i(X, \cL) = 0$ and $H^i(X', \pi^* \cL) = 0$ for $i > 0$. 
\end{itemize}

Here $\cL$ can be taken to be a model for $\omega^k$ for $k \geq 2$ and for $\omega^k(-C)$ when $k \geq 3$. The Riemann--Hurwitz formula yields that
\[
\rank_{\Z_p} H^0(X', \pi^* \cL) = \# G \cdot \rank_{\Z_p} H^0(X, \cL)
\]
and that, to address cusp forms of weight 2 where $\omega^2(-C) \cong \Omega = \Omega^1_{X/\Z_p}$, 
\[
\rank_{\Z_p} H^0(X', \pi^* \Omega) = \# G \cdot (\rank_{\Z_p} H^0(X, \Omega)-1)+1.
\]

This consequence of the Riemann--Hurwitz formula agrees with Theorem \ref{thm: coherent cohom structure}; in particular, $\rank_{\Z_p} \Omega^2_\Lambda(\Lambda/\fa \Lambda) = \#G \cdot (\log_p \#(G/pG) - 1) + 1$. To prove Theorem \ref{thm: coherent cohom structure}, we need the following inputs beyond Riemann--Roch. 

\begin{lemma}
\label{lem: L red mod p}
There are natural isomorphisms 
\[
\frac{H^0(X', \pi^* \cL)}{p \cdot H^0(X', \pi^* \cL)} \cong H^0(X', \pi^*(\cL/p\cL)),
\]
and likewise with $X$ replacing $X'$ and/or $\Omega$ replacing $\cL$. 
\end{lemma}
\begin{proof}
This follows from long exact sequences in coherent cohomology arising from the short exact sequence $\pi^* \cL \buildrel{p \cdot}\over\to \pi^*\cL \to \pi^* \cL / p (\pi^* \cL)$, and from the input that $H^1(X', \pi^* \cL)$ is $\Z_p$-flat (which also holds for $X$ in place of $X'$ and for $\Omega$ in place of $\cL$). 
\end{proof}

\begin{lemma}
\label{lem: Leray}
For the \'etale cover $\pi : X' \to X$, the Leray spectral sequence calculating the coherent cohomology of $X$ amounts to a Hochschild--Serre spectral sequence, which is
    \[
    H^j(G,H^i(X', \pi^*\cL)) \implies H^{i+j}(X, \cL)
    \]
    for all \'etale sheaves $\cL$ on $X$ valued in abelian groups. 
\end{lemma}

\begin{proof}
See \cite[Thm.\ 14.9]{milne2025}. 
\end{proof}

\begin{proof}[Proof of Theorem \ref{thm: coherent cohom structure}]
We may apply the spectral sequence of Lemma \ref{lem: Leray}, coming from the \'etale topology on $X$, because line bundles are naturally \'etale sheaves and their \'etale cohomology matches their Zariski cohomology. 
The spectral sequence of Lemma \ref{lem: Leray} in degree $0$ is as simple as 
\[
H^0(X, \cL) = H^0(X', \pi^*\cL)^G, \qquad H^0(X, \cL/p) = H^0(X', \pi^*\cL/p)^G,
\]
which is the first claim of the theorem. 

It is standard that for a finitely generated $\Lambda$-module $W$ that is $p$-torsion-free, $W$ is $\Lambda$-flat if and only if $W/pW$ is $\Lambda/p\Lambda$-flat. And $W/pW$ is $\Lambda/p\Lambda$-flat if and only if 
\[
\Tor_1^{\Lambda/p\Lambda}(\Lambda/\m_\Lambda, W/pW) = 0.
\] Moreover, because $\Lambda/p\Lambda$ is a complete intersection ring of dimension $0$, flatness is equivalent to injectivity among finitely generated $\Lambda/p\Lambda$-modules. Thus, by Bass's criterion for injectivity, $W/pW$ is $\Lambda/p\Lambda$-flat if and only if $\Ext^1_{\Lambda/p\Lambda}(\Lambda/\m_\Lambda, W/pW) = H^1(G, W/pW)$ vanishes.

Letting $W = H^0(X', \pi^*\cL)$ so that Lemma \ref{lem: L red mod p} gives an isomorphism 
\[
W/pW \cong  H^0(X', \pi^*\cL/p\cL),
\]
we consider the five-term long exact sequence arising from the Hochschild--Serre spectral sequence of Lemma \ref{lem: Leray}, 
\begin{gather*}
0 \to H^1(G, H^0(X', \pi^*\cL/p)) \to H^1(X, \cL/p) \to H^1(X', \pi^*\cL/p)^G \\ \to H^2(G, H^0(X', \pi^*\cL/p)) \to H^2(X, \cL/p). 
\end{gather*}
Because $H^1(X, \cL/p) = 0$ and $H^1(X', \pi^*\cL/p) = 0$ (by assumption), it follows from this long exact sequence that $W/pW$ is $\Lambda/p\Lambda$-flat, as desired. Thus, $H^0(X', \pi^*\cL)$ is $\Lambda$-flat. Because $\cL = \omega^k$ satisfies these hypotheses for $k \geq 2$ and $\cL = \omega^k(-C)$ satisfies these hypotheses for $k \geq 3$, we have established parts (1) and (2) of Theorem \ref{thm: coherent cohom structure}. 

The two claims (4) and (5) follow from basic principles regarding the fundamental class. Namely, 
\begin{itemize}
\item because $X$ and $X'$ are smooth proper connected curves over $\Z_p$, both $H^1(X, \Omega)$ and $H^1(X', \pi^* \Omega)$ are $\Z_p$-free and generated by a canonical fundamental class
\item pullback under $\pi$ on fundamental classes amounts to multiplication by the degree $\#G$ of $\pi$. 
\end{itemize}

To prove part (3) of Theorem \ref{thm: coherent cohom structure}, we need to apply homological tools to an additional short exact sequence of sheaves. Using the Kodaira--Spencer isomorphism $\Omega \cong \omega^2(-C)$, this is the exact sequence of coherent sheaves on $X$ 
\[
0 \to \Omega \to \omega^2 \to \cC := \omega^2/I_C\omega^2 \to 0
\]
where $I_C$ is the ideal sheaf of the cusp divisor $C$ in $X$.

Now we consider the long exact sequence in coherent cohomology arising after applying $\pi^*$ to the short exact sequence, 
\begin{equation}
\label{eq: second syzygy}
0 \to S'_2 \to M'_2 \to H^0(X', \pi^* \cC) \to H^1(X', \pi^*\Omega) \to 0. 
\end{equation}
We already showed in part (2) that $M'_2$ is $\Lambda$-flat. By a similar but simpler argument, $H^0(X', \pi^* \cC)$ is $\Lambda$-flat. By a standard homological argument involving Schanuel's lemma \cite[Prop.\ 3.12]{rotman2009}, such as Exercise 6.4 (p.\ 338) \textit{op.\ cit.}, $S'_2$ is isomorphic to $\Omega_\Lambda^2(H^1(X', \pi^*\Omega))$ up to a $\Lambda$-flat direct summand. Because we know the $\Z_p$-rank behavior of $S'_2$ and $H^1(X', \pi^*\Omega)$ relative to $S_2$ and $H^1(X,\Omega)$, conclusion (3) follows. 
\end{proof}

\subsection{Tame Iwasawa module structure of Hecke algebras}
\label{subsec: tame structure Hecke algebras}

In this section, we establish the $\Lambda$-module structure of Hecke algebras, arising from their $\Lambda$-algebra structure given by the action of diamond operators. We address covers \eqref{eq: p cover}, as studied in \S\ref{subsec: tame structure modular forms}, given by $\Delta' \subset \Delta \subset (\Z/N\Z)^\times$ such that $G = \Delta/\Delta'$ is a $p$-group and $\Lambda = \Z_p[G]$. Our interest in a comparison of Hecke algebras at levels $\Delta$ and $\Delta'$ means that $\Delta$ and $\Delta'$ are limited by the set $\cN \setminus \cS$ of primes $\ell$ at which we use the Atkin--Lehner operator $\mathbf{w}_\ell$: recall that we assume throughout that $(\Z/\ell\Z)^\times \subset \Delta$ for all $\ell \in \cN \setminus \cS$ to define $\nlTwt{\Delta}{\cS}{k}$. Thus, our study of the  structure of $\nlTwt{\Delta'}{\cS}{k} \rsurj \nlTwt{\Delta}{\cS}{k}$ occurs under the assumption that $(\Z/\ell\Z)^\times \subset \Delta' \subset \Delta$ for all $\ell \in \cN \setminus \cS$. 

Generally these Hecke algebras $\nlTwt{\Delta'}{\cS}{k}$ are $\Lambda$-flat thanks to the $\Lambda$-flatness of modular forms, the fact that $\Lambda$ is a Gorenstein ring, and the duality result Proposition \ref{prop:duality}. But there are exceptions when $k=2$ and when $(p-1) \mid k$. 

We recall notation for the Hecke algebras of the modules of modular forms described in \S\ref{subsec: tame structure modular forms}.
\begin{itemize}
\item $\nlTwt{\Delta}{\cS}{k}$, the Hecke algebra of $M_k = M_{k,\Z_p}(N, \Delta)$
\item $\nlTwt{\Delta}{\cS}{k}^\circ$, the Hecke algebra of $S_k = S_{k,\Z_p}(N, \Delta)$. 
\item $\nlTwt{\Delta'}{\cS}{k}$, the Hecke algebra of $M'_k = M_{k,\Z_p}(N, \Delta')$
\item $\nlTwt{\Delta'}{\cS}{k}^\circ$, the Hecke algebra of $S'_k = S_{k,\Z_p}(N, \Delta')$. 
\end{itemize}

We must set up a certain ideal of $\Lambda$ that is determined by $G$ and $k$; it is only relevant when $(p-1) \mid k$. Recall that $\fa \subset \Lambda$ denotes the augmentation ideal. 
\begin{defn}
Assuming that $(p-1) \mid k$, let $t = 1 + v_p(k)$ as in \S\ref{subsec: duality}. Let $\mathfrak{a}_k$ denote the kernel of the composite surjection
\[
\Lambda \rsurj \Lambda/\fa \cong \Z_p \rsurj \Z_p/p^t \Z_p. 
\]
\end{defn}

Notice that $\fa_k = \m_\Lambda$ if and only if  $t =1$. In the following statement, let 
\[
\Omega_\Lambda^{-2}(\Lambda/\fa\Lambda) := \Hom_{\Z_p}(\Omega_\Lambda^2(\Lambda/\fa\Lambda),\Z_p).
\]

\begin{theorem}
\label{thm: HA structure}
Let $k \in \Z_{\geq 2}$. Assume $G \neq 1$. 
\begin{enumerate}
\item $\nlTwt{\Delta'}{\cS}{k}$ is $\Lambda$-flat if and only if $(p-1) \nmid k$. 
\item $\nlTwt{\Delta'}{\cS}{k}^\circ$ is $\Lambda$-flat if and only if  $k \neq 2$. 
\item If $(p-1) \mid k$, then there is a $\Lambda$-module isomorphism $\nlTwt{\Delta'}{\cS}{k} \simeq \Lambda^{\oplus r} \oplus \fa_k$ for some $r \geq 0$. The non-$\Lambda$-flat part is concentrated at the residual eigensystem of $\ol G_k(\mathbbm 1, \mathbbm 1) \in M_{k,\F_p}$. That is, for any maximal ideal $\m \subset \nlTwt{\Delta'}{\cS}{k}$ that does not annihilate $\ol G_k(\mathbbm 1, \mathbbm 1)$, $(\nlTwt{\Delta'}{\cS}{k})_\m$ is $\Lambda$-flat.
\item If $k=2$, then there is a $\Lambda$-module isomorphism 
\[
\nlTwt{\Delta'}{\cS}{2}^\circ \simeq \Lambda^{\oplus r} \oplus \Omega_\Lambda^{-2}(\Lambda/\fa \Lambda)
\]
with $r$ as in Theorem \ref{thm: coherent cohom structure}(3). If $G$ is cyclic, then 
\[
\nlTwt{\Delta'}{\cS}{2}^\circ \simeq \Lambda^{\oplus r} \oplus \Lambda/\fa \Lambda.
\]
The non-$\Lambda$-flat part of $\nlTwt{\Delta'}{\cS}{2}^\circ$ is concentrated at the localization at the mod $p$ degree eigensystem $\bar\lambda^{\deg}_\cS : \nlTwt{\Delta'}{\cS}{2}^\circ \to \F_p$ of \eqref{eq: deg eigensystem}; in particular, $\bar\lambda^{\deg}_\cS$ on $\nlTwt{\Delta'}{\cS}{2}^\all$ factors through $\nlTwt{\Delta'}{\cS}{2}^\circ$. That is, for any maximal ideal $\m \subset \nlTwt{\Delta'}{\cS}{2}^\circ$ not equal to $\ker \bar\lambda^{\deg}_\cS$, $(\nlTwt{\Delta'}{\cS}{2}^\circ)_\m$ is $\Lambda$-flat. 
\end{enumerate}
\end{theorem}

In particular, item (4) implies that there exist cusp forms of weight $2$ and level $\Gamma_{\Delta'}$ with Hecke eigensystem congruent to $\bar\lambda_\cS^{\deg}$. 

\begin{cor}
\label{cor: HA Gamma1 to Gamma0}
Let $k \in \Z_{\geq 2}$. Assume $G \neq 1$. 
\begin{enumerate}
\item The surjection $\nlTwt{\Delta'}{\cS}{k}/\fa \nlTwt{\Delta'}{\cS}{k} \rsurj \nlTwt{\Delta}{\cS}{k}$ has the following properties. 
\begin{enumerate}
\item It induces a bijection of maximal ideals $\MaxSpec \nlTwt{\Delta}{\cS}{k} \isoto \MaxSpec \nlTwt{\Delta'}{\cS}{k}$.  
\item It is an isomorphism if and only if $(p-1) \nmid k$. 
\item If $(p-1) \mid k$, its kernel admits a $\Lambda$-module isomorphism to $G /G^{p^t}$, on which $\nlTwt{\Delta'}{\cS}{k}$ acts by the scalar action $\nlTwt{\Delta'}{\cS}{k} \rsurj \Z_p/p^t\Z_p$ given by the eigensystem of $G_k(\mathbbm 1, \mathbbm 1) \pmod{p^t}$ (Proposition \ref{prop: constant is eigen}). 
\end{enumerate}
\item The surjection $\nlTwt{\Delta'}{\cS}{k}^\circ/\mathfrak{a} \nlTwt{\Delta'}{\cS}{k}^\circ \rsurj \nlTwt{\Delta}{\cS}{k}^\circ$ is an isomorphism and induces a bijection on maximal ideals $\MaxSpec \nlTwt{\Delta}{\cS}{k}^\circ \isoto \MaxSpec \nlTwt{\Delta'}{\cS}{k}^\circ$. 
\end{enumerate}
\end{cor}

Theorem \ref{thm: intro Hecke level change kernel} follows from Corollary \ref{cor: HA Gamma1 to Gamma0}(1c) after localization at prime-to-$p$ characters of $\Delta/\Delta'$, since the $\Delta/\Delta'$ of Theorem \ref{thm: intro Hecke level change kernel} may have a prime-to-$p$ part. 

\begin{rem}
The isomorphism of (1c) involving $G/G^{p^t}$ should be thought of first as an isomorphism to the $\Z_p$-torsion submodule of $\fa_k/\fa\fa_k$, which in turn is canonically isomorphic to $G/G^{p^t}$. See Lemma \ref{lem: tame augmentation}.      
\end{rem}

In the following proof, we use the fact that when $R$ is finite and flat over a Gorenstein ring $S$, then $\Hom_S(R,S)$ is a canonical module for $R$. Because $\Lambda$ is a complete intersection, hence Gorenstein, it follows that a perfect $\Z_p$-dual of a flat $\Lambda$-module is again $\Lambda$-flat. 

\begin{proof}[Proof of Theorem \ref{thm: HA structure}]
First we address the ``if'' claims of Parts (1) and (2). Part (1) follows directly from the perfect duality of Proposition \ref{prop:duality}(2), the $\Lambda$-flatness of $M'_k$ from Theorem \ref{thm: coherent cohom structure}, and the $\Lambda$-freeness of the dualizing module $\Hom_{\Z_p}(\Lambda, \Z_p)$ of $\Lambda$ (because $\Lambda$ is Gorenstein). Similarly, part (2) follows from Proposition \ref{prop:duality}(1) and the $\Lambda$-flatness of $S'_k$ from Theorem \ref{thm: coherent cohom structure}. 

The pairing of Proposition \ref{prop:duality} is Hecke-equivariant in the sense that each of the two maps of \eqref{eq: bad duals} is $\nlTwt{\Delta'}{\cS}{k}$-linear. The form of $\nlTwt{\Delta'}{\cS}{k}$ claimed in part (3) follows from the $\Lambda$-flatness of $M'_k$ and the Hecke-equivariant short exact sequence
\begin{equation}
\label{eq: T to Mdual bad}
    0 \to \nlTwt{\Delta'}{\cS}{k} \buildrel{\eqref{eq: bad duals}}\over\lra \Hom_{\Z_p}(M'_k, \Z_p) \lra \Z_p/p^t \Z_p \cdot \lr{T_0,-} \to 0
\end{equation}
and the conclusion of Corollary \ref{cor: explicit bad dual coker} that the Hecke eigensystem of $\lr{T_0,-}$ is equal to that of $G_k(\mathbbm 1, \mathbbm 1) \pmod{p^t}$, as described in Proposition \ref{prop: constant is eigen}. The additional argument is like the application of Schanuel's lemma to \eqref{eq: second syzygy}: $\fa_k$ is a first syzygy module of $\Z_p/p^t \Z_p \cdot \lr{T_0,-}$ due to the $\Lambda$-module isomorphism $\Z_p/p^t \Z_p \cdot \lr{T_0,-} \simeq \Lambda/\fa_k$, hence $\nlTwt{\Delta'}{\cS}{k}$ is isomorphic to $\fa_k$ up to a $\Lambda$-projective summand. 

Modulo the claim that $\bar\lambda_\cS^{\deg} : \nlTwt{\Delta'}{\cS}{2}^\all \to \F_p$ factors through $\nlTwt{\Delta'}{\cS}{2}^\all \rsurj \nlTwt{\Delta'}{\cS}{2}^\circ$, the argument for part (4) can be done in the same way as for part (3) as a consequence of the $\Lambda$-module form of $S'_2$ established in Theorem \ref{thm: coherent cohom structure}, but more straightforwardly because the duality $\lr{-,-}^\circ$ of Proposition \ref{prop:duality} is $\Z_p$-perfect. To see the factorization, consider that the sequence \eqref{eq: second syzygy} is $\nlTwt{\Delta'}{\cS}{2}^\all$-linear and localize it at $\m' := \ker \bar\lambda_\cS^{\deg} \subset \nlTwt{\Delta'}{\cS}{2}^\all$; next, we examine its $\Lambda$-linear structure. If $(S'_2)_{\m'} = 0$, then the $\m'$-localization of \eqref{eq: second syzygy} provides a flat $\Lambda$-module resolution of $H^1(X',\pi^*\Omega)_{\m'} = H^1(X',\pi^*\Omega) \simeq \Lambda/\fa\Lambda \cong \Z_p$ of length $1$. But such a resolution must not exist, because $\Lambda/\fa\Lambda$ has infinite projective dimension as a $\Lambda$-module. Thus $(S'_2)_{\m'} \neq 0$ and hence the annihilator of $S'_2$ in $\nlTwt{\Delta'}{\cS}{2}^\all$ is contained in $\m'$, which is the same as saying that $\bar\lambda_\cS^{\deg}$ factors through $\nlTwt{\Delta'}{\cS}{2}^\circ$. 

Finally, the ``only if'' claims of Parts (1) and (2) follow from (3) and (4), respectively. 
\end{proof}

Before proving the corollary, we prepare a calculation regarding $\fa_k$. 
\begin{lemma}
\label{lem: tame augmentation}
Let $G$ be a finite abelian $p$-group, let $\Lambda = \Z_p[G]$, and let $\mathfrak{a} \subset \Lambda$ denote the augmentation ideal. Let $b \in \Z_{\geq 1}$. There is a canonical isomorphism
\[
\frac{(p^b,\mathfrak{a})}{\mathfrak{a}\cdot (p^b,\mathfrak{a})} \cong p^b \cdot \Lambda/\mathfrak{a} \oplus \frac{G}{p^b\cdot G}. 
\]
\end{lemma}

\begin{proof}
The submodule of $(p^b,\mathfrak{a})/\mathfrak{a}\cdot (p^b,\mathfrak{a})$ generated by $p^b$ is a $\Lambda$-summand of the claimed form because the annihilator of $p^b$ is $\mathfrak{a}$. Its complement is the image of $\mathfrak{a}$. The image of $\mathfrak{a}$ has the claimed form due to the canonical isomorphism $G \isoto \mathfrak{a}/\mathfrak{a}^2$ via $g \mapsto g-1$. 
\end{proof}

\begin{proof}[Proof of Corollary \ref{cor: HA Gamma1 to Gamma0}]
In part (2) (resp.\ in part (1) when $(p-1) \nmid k$), the surjection is claimed to be an isomorphism. In those cases, the duality $\lr{-,-}^\circ$ (resp.\ $\lr{-,-}$) of Proposition \ref{prop:duality} is perfect. Thus, when $S'_k$ is $\Lambda$-flat, as it is for $k > 2$, part (2) follows. Likewise, in part (1) when $(p-1) \nmid k$, because $M'_k$ is $\Lambda$-flat, (1a) and (1b) follow. 

As for claim (2) when $k=2$, thanks to Theorem \ref{thm: HA structure}(4) and because the $\Z_p$-ranks of $\nlTwt{\Delta'}{\cS}{k}^\circ/\mathfrak{a} \nlTwt{\Delta'}{\cS}{k}^\circ$ and $\nlTwt{\Delta}{\cS}{k}^\circ$ are equal, it reduces to the claim that $\Omega^{-2}_\Lambda(\Lambda/\fa\Lambda) \otimes_\Lambda \Lambda/\fa\Lambda$ is $\Z_p$-torsion-free. We sketch the argument proving the claim: taking the $\Z_p$-dual of the sequence defining $\Omega^2_\Lambda(\Lambda/\fa\Lambda)$, we get an exact sequence of $\Lambda$-modules
\[
0 \to \Lambda/\fa\Lambda \to \Lambda \buildrel{\gamma}\over\to \Lambda^{\oplus d} \to \Omega^{-2}_\Lambda(\Lambda/\fa\Lambda) \to 0. 
\]
One shows that the image of $\gamma$ lies in $\fa \cdot \Lambda^{\oplus d}$, from which an isomorphism $(\Lambda/\fa\Lambda)^{\oplus d} \isoto \Omega^{-2}_\Lambda(\Lambda/\fa\Lambda) \otimes_\Lambda \Lambda/\fa\Lambda$ follows. 

The case $(p-1) \mid k$ of part (1) remains. Claim (a) follows from Theorem \ref{thm: HA structure}(3)'s result that the non-flat part of $\nlTwt{\Delta'}{\cS}{k}$ is concentrated at the residual eigensystem of $G_k(\mathbbm 1,\mathbbm 1)$ and the fact that this eigensystem is already present in $\nlTwt{\Delta}{\cS}{k}$. To establish (b) and (c), first note that the non-degeneracy of the pairing $\lr{-,-}$ of Proposition \ref{prop:duality} and the fact that $M_k = M^{\prime G}_k$ implies that the kernel of $\nlTwt{\Delta'}{\cS}{k}/\fa \nlTwt{\Delta'}{\cS}{k} \rsurj \nlTwt{\Delta}{\cS}{k}$ is $\Z_p$-torsion. On the other hand, because $\nlTwt{\Delta}{\cS}{k}$ is $\Z_p$-torsion-free, the kernel must include all of the $\Z_p$-torsion of $\nlTwt{\Delta'}{\cS}{k}/\fa \nlTwt{\Delta'}{\cS}{k}$. Theorem \ref{thm: HA structure} and Lemma \ref{lem: tame augmentation} determine the kernel's $\Lambda$-linear isomorphism class, as claimed. Finally, the claimed Hecke action on the kernel follows from the Hecke equivariant 4-term $\Tor$ exact sequence obtained by applying $- \otimes_\Lambda \Lambda/\fa$ to the Hecke-equivariant short exact sequence \eqref{eq: T to Mdual bad} and the fact, noted below \eqref{eq: T to Mdual bad}, that the Hecke action on $\Z_p/p^t\Z_p \cdot \lr{T_0,-}$ is that of $G_k(\mathbbm 1, \mathbbm 1) \pmod{p^t}$.  
\end{proof}

\section{Local pseudodeformation theory at levels $\Gamma_1(\ell)$ and $\Gamma_0(\ell)$}
\label{sec: local pseudo theory}

For this section and \S \ref{sec: global R side tame level} only, our assumption on $p$ is that $p \geq 3$; elsewhere in the paper, $p \geq 5$. Coefficient rings for pseudorepresentations are topologically finitely generated $\Z_p$-algebras, usually denoted by $A$. 

As discussed in \S\ref{subsec: intro pseudodef}, we know very well what we want for a $\Gamma_i(\ell)$ condition ($i = 0,1$) on a pair $(\rho_\ell : G_\ell \to \GL_2(A), u_\ell \in A^\times)$. Namely, $\rho_\ell$ must have an unramified $A$-rank 1 quotient on which $\Fr_\ell \in G_\ell$ acts as $u_\ell$. The challenge is to impose this condition on pseudorepresentations. In this section, we formulate the $\Gamma_i(\ell)$ condition on such pairs, produce universal objects, and give complete presentations (as $\Z_p$-algebras) for these universal objects. 

Because it is crucial for one of our goals in the second paper in this series---propagating $R = \bT$ results after changing the choice of ramified Hecke operators from $\mathbf{w}_\ell$ to $U_\ell$ (as discussed in \S\ref{subsec: intro series})---we carry out a close comparison of our $\Gamma_0(\ell)$-based and $U_\ell$-based theory with the $\mathbf{w}_\ell$-based ``unramified-or-Steinberg'' theory of pseudorepresentations of $\ell$-local level $\Gamma_0(\ell)$ developed in \cite{WWE5}. In fact, we generalize the unramified-or-Steinberg theory to make the comparison. 

\subsection{Overview of conditions on pseudorepresentations via conditions on Cayley--Hamilton representations}
\label{subsec: CH conditions} 

Given a condition on representations, we want to make sense of it for pseudorepresentations. The main obstacle is that pseudorepresentations valued in $A$---especially those valued in non-domains $A$, which we must access when doing deformation theory---may not arise as the characteristic polynomials of  representations valued in any $A$-algebra. Therefore the notion of ``unramified rank 1 quotient'' and its $\Fr_\ell$-eigenvalue must be formulated without relying on matrix algebras or projective modules. To surmount this obstacle, we roughly follow the approach of \cite{WWE5,WWE4}, with the novel addition of a scalar datum $u_\ell$. 

The philosophy of \cite{WWE5,WWE4} is that a pseudorepresentation should be said to have a property when it arises from some Cayley--Hamilton representation satisfying that property. This is not a radical philosophy: it amounts to saying that conditions on representations should be imposed on the moduli stack of representations, then passed along to pseudorepresentations from there. This philosophy reduces our goal to formulating ``unramified rank 1 quotient with $\Fr_\ell$-eigenvalue $u_\ell$'' for a Cayley--Hamilton representation, which we do in \S\ref{subsec: Gamma1 pseudodef}.

\subsection{Recollections about pseudorepresentations and Cayley--Hamilton algebras}
\label{subsec: pseudo setup}

We use the definition of pseudorepresentations of Chenevier \cite{chenevier2014}. Our conventions and definitions are compatible with those of \cite{HWWE1}. 

Let $G$ be a profinite group satisfying the $\Phi_p$ finiteness condition. Let $A$ be a ring with a $p$-adic topology, typically a topologically finitely generated $\Z_p$-algebra. We include some fundamental facts in this definition.  
\begin{defn}
    \label{defn: background on PsR and CH}
    We refer the reader to \cite[\S2.2-2.3]{WWE4} for a more detailed exposition of the following definitions. 
    \begin{itemize}[leftmargin=1.5em]
        \item We use the term \emph{pseudorepresentation $D : G \to A$} to refer to a 2-dimensional continuous pseudorepresentation $D : A[G] \to A$. 
        \item We refer to certain equivalence classes of pseudorepresentations $\Db: G \to \oF_p$ as \emph{residual pseudorepresentations} and present them over their finite field $\F$ of definition, $\Db : G \to \F$. 
        \item We let $\PsR$ denote the moduli formal scheme of pseudorepresentations and let $R_\Db$ denote the universal deformation ring for $\Db$; in fact, $\PsR \cong \coprod_{\Db} \Spf R_\Db$. 
        \item We say that a pseudorepresentation $D : G \to A$ \emph{deforms $\Db$} or is \emph{over $\Db$} or \emph{has constant residual pseudorepresentation $\Db$} if the corresponding $A$-point of $\PsR$ is concentrated in the connected component $\Spf R_\Db$ of $\PsR$. Here $R_\Db$ is a complete Noetherian $W(\F)$-algebra with residue field $\F$ and the universal deformation of $\Db$ is denoted $D_\Db^u : G \to R_\Db$. 
        \item Given a rank 2 $A$-linear representation $\rho$ of $G$, we write $\psi(\rho) : G \to A$ for the pseudorepresentation arising from $\rho$. 
        \item A \emph{Cayley--Hamilton $A$-algebra} is an associative $A$-algebra $E$ equipped with a pseudorepresentation $D_E: E \to A$ satisfying the Cayley--Hamilton property. We call $A$ the \emph{scalar ring} of $E$. There is a category of Cayley--Hamilton algebras fibered over the category of rings (via the scalar ring). These triples $(E,A,D_E)$ are typically represented in two alternative ways as pairs: $(E,A)$, leaving the pseudorepresentation $D_E : E \to A$ implicit; or $(E,D_E : E \to A)$ (or $(E,D_E)$) to emphasize the $D_E$. A morphism of Cayley--Hamilton algebras is typically written $(E,A) \to (E',A')$, emphasizing that the category of Cayley--Hamilton algebras is fibered over the category of commutative rings. 
        \item Given a Cayley--Hamilton $A$-algebra $E$ and a subset $I \subset E$, the \emph{Cayley--Hamilton quotient of $E$ by $I$} is the maximal quotient of $(E,A)$ in the category of Cayley--Hamilton algebras in which $I$ vanishes. Concretely, this quotient $(E',A/J)$ is determined as follows: the kernel of $E \rsurj E'$ is the two-sided ideal generated by $I \cup J$, where $J := \{\Tr_{D_E}(x), {\det}_{D_E}(x) : x \in EIE\}$. In particular, $E'$ is a Cayley--Hamilton $A/J$-algebra. For more discussion, see \cite[Def.\ 2.4.8]{WWE4}. 
        \item A \emph{Cayley--Hamilton representation of $G$} is a tuple $(\rho, E, A, D_E)$ where $(E,A,D_E)$ is a Cayley--Hamilton $A$-algebra equipped with a homomorphism $\rho: G \to E^\times$. We often call this a \emph{Cayley--Hamilton representation $\rho : G \to E^\times$ with scalar ring $A$}. We most often denote these as triples $(\rho : G \to E^\times, A, D_E)$. 
        \item Given a Cayley--Hamilton representation of $G$, which we sometimes represent by $\rho$ to shorten $(\rho : G \to E^\times,A,D_E)$, the associated pseudorepresentation of $G$ is denoted by $\psi(\rho) : G \to A$. It is given by 
        \[
        \psi(\rho) = D_E \circ \rho.
        \]
        \item We often work with Cayley--Hamilton representations $(\rho : G \to E^\times, A, D_E)$ of $G$ \emph{over $\Db$}, where $\Db : G \to \F$ is a fixed residual pseudorepresentation. This ``over $\Db$'' condition means that $A$ is a $\Z_p$-algebra and that $\psi(\rho) : G \to A$  has constant residual pseudorepresentation $\Db$. Because such $A$ are naturally $W(\F)$-algebras (because $R_\Db$ is a $W(\F)$-algebra), we refer to $A$ as a $W(\F)$ algebra when working ``over $\Db$.''
        \item Given a property $\cP$ of Cayley--Hamilton representations of $G$ that is stable under Cayley--Hamilton quotients, a pseudorepresentation $D : G \to A$ is said to satisfy $\cP$ if there exists a Cayley--Hamilton representation $\rho$ of $G$ with scalar ring $A$ such that $\rho$ satisfies $\cP$ and $\psi(\rho) = D$. For more discussion of this formulation of $\cP$ for pseudorepresentations, see \cite[\S2.5]{WWE4}. 
        \item We define \emph{universal Cayley--Hamilton representation over $\Db$ with property $\cP$} in the usual way; likewise, we define \emph{universal deformation of $\Db$ with property $\cP$}. If 
        \[
        (\rho_\Db^\cP : G \to (E_\Db^\cP)^\times, R_\Db^\cP, D_{E_\Db^\cP})
        \]
        is the former, then $D_\Db^\cP := \psi(\rho_\Db^\cP)$ is the latter.
        \item In particular, we have the (unrestricted) universal Cayley--Hamilton representation over $\Db$ and the universal deformation of $\Db$, denoted 
        \[
        (\rho_\Db : G \to E_\Db^\times, R_\Db, D_{E_\Db}) \quad\text{and}\quad D_\Db  = D_{E_\Db} \circ \rho_\Db : G \to R_\Db \ \text{ respectively}.
        \]
    \end{itemize}
\end{defn}

Here is a sufficient criterion for the existence of $\rho^\cP$. 
\begin{prop}[{\cite[Thm.\ 2.5.3]{WWE4}}]
    Let $\cP$ be a property of finite length $\Z_p[G]$-modules that is stable under subquotients and finite direct sums. Then a universal Cayley--Hamilton representation $(E^\cP, R^\cP, D_{E^\cP}, \rho^\cP)$ with the property $\cP$ exists. 
\end{prop}

For future use, we record the aforementioned relationship between $\rho_\Db^\cP$ and $D_\Db^\cP$ as a lemma. 
\begin{lemma}[{\cite[Thm.\ 2.5.5]{WWE4}}]
    \label{lem: R is scalar ring}
    If $(\rho_\Db^\cP : G \to (E_\Db^\cP)^\times, R_\Db^\cP, D_{E_\Db^\cP})$ is the universal Cayley--Hamilton representation over $\Db$ with property $\cP$, then $D_\Db^\cP = \psi(\rho_\Db^\cP)$ is the universal pseudodeformation of $\Db$ with property $\cP$. In particular, the scalar ring $R_\Db^\cP$ of $E_\Db^\cP$ is the universal pseudodeformation ring of $\Db$ with property $\cP$. 
\end{lemma}

Finally, we establish some notation. 
\begin{defn}
\label{defn: nu}
    Let $\Fr_\ell \in G_\ell$ denote an arithmetic Frobenius element. Let $A$ be a commutative topological ring, and let $u \in A^\times$. Then $\nu(u) : G_\ell \to A^\times$ denotes the unramified character of $G_\ell$ characterized by sending $\Fr_\ell$ to $u$. Use of this formulation presupposes the existence and continuity of this character. 
\end{defn}

\subsection{Definition of $\ell$-local level $\Gamma_1$ pseudodeformation theory}
\label{subsec: Gamma1 pseudodef}

For the remainder of this section, $A$ denotes a $\Z_p$-algebra that is topologically finitely generated. Fix a prime number $\ell$ such that $\ell \neq p$.  We will use ``$u$'' (or ``$u_\ell$'', in global settings) as the variable added to the Galois deformation problems in correspondence with the $U_\ell$ operator. Our goal is to produce $\ell$-local theories of 2-dimensional $p$-adic pseudorepresentations of $G_\ell$ with $\ell$-local levels $\Gamma_1(\ell)$ and $\Gamma_0(\ell)$. 

Let $\Db : G_\ell \to \F$ denote a residual pseudorepresentation. All that follows will create a trivial theory for deformations of $\Db$ and representations over $\Db$ unless $\Db$ is reducible, in which case there are characters $\chi_1, \chi_2 : G_\ell \to \oF^\times$ such that $\Db = \psi(\chi_1 \oplus \chi_2)$, so the reader may assume this. 

Our starting point is thorough knowledge about the representations of $G_\ell$ associated to $\GL_2(\Q_\ell)$ representations with a vector fixed by $K_1(\ell) = \{\sm{a}{b}{c}{d} \in \GL_2(\Z_\ell) : \ell \mid c, \ell \mid (d-1)\}$. Here is a global manifestation of this local phenomenon, expressed via modular forms. 

\begin{prop}[{\cite{Carayol, DeligneBourbaki,DelignetoSerre}}]
\label{prop: galois rep mod form}
    Let $f$ denote a weight $k$ modular Hecke eigenform over $\oQ_p$ with level $N$, with respect to the standard Hecke operators ($\cS = \cN$ in Definition \ref{defn: Hecke algebras}). Let $f$ have nebentypus $\chi$, $\ell$-local level $\Gamma_1(\ell)$, and associated semi-simple $p$-adic Galois representation $\rho_f: G_\Q \to \GL_2(\oQ_p)$, which is characterized by $\Tr \rho_f(\Fr_q)$ being equal to the $T_q$-eigenvalue of $f$ for every prime number $q$ such that $q \nmid Np$. Then $\rho_f\vert_{G_\ell}$ has the form 
    \begin{equation}
    \label{eq: example level k rho}
    \rho_f\vert_{G_\ell} \cong \ttmat{\kappa^{k-1}\nu(u)^{-1} \chi}{*}{0}{\nu(u)},    
    \end{equation}
    where $u \in \overline{\Z}_p^\times$ denotes the $U_\ell$-eigenvalue of $f$ and $\nu(u): G_\ell \to \oQ_p^\times$ is as in Definition \ref{defn: nu}. 
\end{prop}

\begin{defn}
\label{defn: Gamma1 ell}
    Let $V$ be a rank 2 projective $A$-module. Let $\rho : G_\ell \to \Aut_A(V)$. We say that $\rho$ has \emph{($\ell$-local) level $\Gamma_1(\ell)$} when $\rho$ admits a rank 1 $G_\ell$-stable quotient $\pi : V \rsurj V'$ such that the $I_\ell$-action on $V'$ is trivial and such that the $I_\ell$-action on $\ker(\pi)$ is tamely ramified, i.e.\ it factors through its canonical quotient $\F_\ell^\times$ of local class field theory. A \emph{$\Fr_\ell$-eigenvalue} of $\rho$ is an eigenvalue of the $G_\ell/I_\ell \cong \Gal(\oF_\ell/\F_\ell)$-action on any rank 1 projective $G_\ell$-stable quotient of $V$. 
\end{defn}

Using Definition \ref{defn: Gamma1 ell}, we work toward a definition of Cayley--Hamilton representations and pseudorepresentations of $G_\ell$ with $\ell$-local level $\Gamma_1(\ell)$.

\begin{defn}
    \label{defn: level Gamma1 ell}
    Let $\rho : G_\ell \to E^\times$ be a Cayley--Hamilton representation with scalar ring $A$ and determinant $\delta : G_\ell \to A^\times$. Let $u \in A^\times$. A pair $(\rho,u)$ is said to admit $u$ as a \emph{$\Fr_\ell$-eigenvalue} of $\rho$ provided that 
    \begin{equation}
        \label{eq: pseudo Fr eigen}
        \psi(\rho) = \psi(\delta \cdot \nu(u)^{-1}  \oplus \nu(u)).
    \end{equation}
    In what follows we will call such a pair simply ``a pair $(\rho,u)$'', for short. 
    
    We say that $(\rho,u)$ is of \emph{level $\Gamma_1(\ell)$} or \emph{$\rho$ is of level $\Gamma_1(\ell)$ with $\Fr_\ell$-eigenvalue $u$} when, in addition to $u$ being a $\Fr_\ell$-eigenvalue of $\rho$, $\delta$ is tamely ramified and 
    \begin{equation}
    \label{eq: Gamma1 flag equation}
    \big(\rho(\sigma) - (\delta \cdot \nu(u)^{-1})(\sigma)\big)\cdot \big(\rho(\tau) - \nu(u)(\tau)\big) = 0 \quad \text{ for all }    (\sigma, \tau) \in G_\ell \times G_\ell. 
    \end{equation}
    When in addition $\delta\vert_{I_\ell} = 1$, say that $\rho$ is of \emph{level $\Gamma_0(\ell)$}. 
\end{defn}

Note that ``has a $\Fr_\ell$-eigenvalue $u$'' in this context is stronger than its plain meaning. For example, when $A$ is a field and $\rho$ ``has a $\Fr_\ell$-eigenvalue'' $u$, this means that $\rho$ is reducible with one of its Jordan--H\"older factors being the unramified character $\nu(u)$. 

The motivating idea behind Definition \ref{defn: level Gamma1 ell} is expressed in the following lemma. 
\begin{lemma}
    \label{lem: Gamma1ell check}
    Any pair $(\rho : G_\ell \to \GL_2(A), u)$ of the form \eqref{eq: example level k rho} is of level $\Gamma_1(\ell)$. 
\end{lemma}
\begin{proof}
    If $(\rho,u)$ has the form as in \eqref{eq: example level k rho}, then the product in \eqref{eq: Gamma1 flag equation} has the form
\begin{equation}
    \label{eq: matrix product zero}
    \ttmat{0}{*}{0}{*} \cdot \ttmat{*}{*}{0}{0} = 0, \quad \text{ for all }  (\sigma,\tau) \in G_\ell \times G_\ell. \qedhere
\end{equation}
\end{proof}

\begin{defn}
    \label{defn: pseudo Gamma1}
    Let $D_A : G_\ell \to A$ be a pseudorepresentation and let $u_A \in A^\times$. We say that the pair $(D_A, u_A)$ admits $u_A$ as a $\Fr_\ell$-eigenvalue of $D_A$ provided that
    \[
    D_A = \psi({\det}_{D_A} \cdot \nu(u_A)^{-1} \oplus \nu(u_A)). 
    \]
    In what follows we will call such a pair simply ``a pair $(D_A,u_A)$'', for short. 
    
    The pair $(D_A,u_A)$ is said to have \emph{level $\Gamma_1(\ell)$} (resp.\ \emph{level $\Gamma_0(\ell)$}) if, in addition to $u_A$ being a $\Fr_\ell$-eigenvalue of $D_A$, there exists a Cayley--Hamilton representation $\rho_A : G_\ell \to E^\times$ with scalar ring $A$ such that $\psi(\rho_A) = D_A$ and $(\rho_A,u_A)$ has level $\Gamma_1(\ell)$ (resp.\ level $\Gamma_0(\ell)$) in the sense of Definition \ref{defn: level Gamma1 ell}. 
\end{defn}

The definition above may seem overly convoluted due to the simplification provided by the following lemma, but we refer to the discussion in \S\ref{subsec: CH conditions}. 

\begin{lemma}
    \label{lem: Gamma on PsR is simple}
    Assume that a pair $(D_A, u_A)$ has $u_A$ as a $\Fr_\ell$-eigenvalue of $D_A$, as in Definition \ref{defn: pseudo Gamma1}. Then 
    \begin{enumerate}[label=(\roman*)]
        \item $(D_A, u_A)$ has level $\Gamma_1(\ell)$ if and only if the determinant homomorphism $\det_{D_A} : G_\ell \to A^\times$ is tamely ramified. 
        \item $(D_A, u_A)$ has level $\Gamma_0(\ell)$ if and only if $\det_{D_A}$ is unramified.
    \end{enumerate}
\end{lemma}

\begin{proof}
The assumption that $(D_A,u_A)$ has a $\Fr_\ell$-eigenvalue $u_A$ provides a Cayley--Hamilton representation $\det_{D_A} \nu(u_A)^{-1} \oplus \nu(u_A) : G_\ell \to A \times A$ inducing $D_A$ by definition. Then the claimed ``if'' implications are immediate. For the converse implications, applying the definition of level $\Gamma_i(\ell)$ to $(D_A,u_A)$ means, in particular, that $\det_{D_A}$ is tamely ramified if $i=1$ and unramified if $i=0$. 
\end{proof}

We also will consider deformation theory of such objects, beginning with fixing a residual object, which is a pair $(\Db,\bar u)$ over a finite field $\F$. 
\begin{defn}
    Let $(\Db, \bar u)$ be a pair, consisting of a pseudorepresentation of $G_\ell$ and a choice of $\Fr_\ell$-eigenvalue, valued in a finite field $\F$ of characteristic $p$. Let $A$ be endowed with a $W(\F)$-algebra structure and let $(D_A,u_A)$ be a pair valued in $A$. We say that $(D_A,u_A)$ is a \emph{deformation of $(\Db,\bar u)$} if, for every maximal ideal $\m \subset A$, we have 
    \[
    (D_A,u_A) \otimes_A A/\m = (\Db,\bar u) \otimes_{\F} A/\m. 
    \]
    Likewise, we say that a pair $(\rho,u)$ consisting of a Cayley--Hamilton representation $\rho : G_\ell \to E^\times$ with scalar ring $A$ and a scalar $u \in A^\times$ is \emph{over} $(\Db,\bar u)$ if $(\psi(\rho), u)$ is a deformation of $(\Db,\bar u)$. Naturally, we also may consider the level $\Gamma_1(\ell)$ condition on such objects.
\end{defn}

\subsection{Universal objects}\label{subsec: universal objects local}

Next we discuss universal objects with level $\Gamma_i(\ell)$, as well as universal objects over a fixed residual pseudorepresentation $\Db : G_\ell \to \F$. Following the form of Definition \ref{defn: level Gamma1 ell}, we will present universal objects relative to the deformation theory of their determinant. 

Let 
\[
\tilde \delta : G_\ell \to \tilde \Lambda^\times
\]
be the universal tamely ramified character of $G_\ell$. Its coefficient ring $\tilde \Lambda$ is the Iwasawa algebra $\tilde \Lambda = \Z_p \lb G'_\ell\rb$ of the maximal tamely ramified abelian quotient $G_\ell \rsurj G'_\ell$. Thanks to local class field theory, $\tilde \Lambda$ is a product (topological) ring with complete Noetherian local factors indexed by $\Gal(\oF_p/\F_p)$-orbits $[\bar\delta]$ of tamely ramified characters $\bar\delta : G_\ell \to \oF_p^\times$. Similarly, let $\tilde \Lambda_0$ denote the coefficient ring of the universal unramified character of $G_\ell$. 

The local factor rings of $\tilde \Lambda$ are described by the following proposition. Let $\bar \delta$ be defined over its field of definition $\F = \F_{\bar\delta}$, and let $\delta'$ denote the $W(\F)^\times$-valued canonical lift of $\bar\delta$. Note that $G^{(p)}$ denotes the $p$-part of an abelian profinite group $G$.

\begin{prop}
    \label{prop: univ deteterminant}
    The universal deformation ring $\Lambda_{\bar \delta}$ of $\bar\delta$ admits a unique isomorphism 
    \[
    \Lambda_{\bar\delta} \isoto W(\F)[ (\F_\ell^\times)^{(p)}]\lb y\rb,
    \]
    characterized by the following two properties under this isomorphism: $(\tilde\delta \cdot \delta'^{-1})\vert_{I_\ell}$ is the canonical projection $I_\ell \rsurj (\F_\ell^\times)^{(p)}$; and $(\tilde\delta \cdot \delta'^{-1})(\Fr_\ell) = 1+y$. 

    There is a natural product decomposition $\tilde\Lambda \isoto \prod_{[\bar\delta]} \Lambda_{\bar\delta}$. The natural surjection $\tilde \Lambda \rsurj \tilde \Lambda_0$ kills exactly those factor rings $\Lambda_{[\bar\delta]}$ such that $\bar\delta$ is ramified; and on factors labeled by unramified character $\bar\delta$, is the $(\F_\ell^\times)^{(p)}$ augmentation quotient $W(\F)[(\F_\ell^\times)^{(p)}]\lb y\rb \rsurj W(\F)\lb y\rb$. 
\end{prop}

\begin{proof}
    This follows from the characterization of deformation rings as group algebras according to \cite[\S1.4]{mazur1989} along with the projection from $G_\ell$ to a maximal abelian pro-$p$ quotient $G_\ell^\mathrm{ab} \rsurj (\F_\ell^\times)^{(p)} \oplus \Z_p \cdot \Fr_\ell$ given by local class field theory.
\end{proof}
Because $\ell \neq p$, any deformation of a tamely ramified character of $G_\ell$ remains tamely ramified. Thus $\Lambda_{\bar\delta}$ is also a universal tamely ramified deformation ring for $\bar\delta$.

Next is a universal Cayley--Hamilton representation over $\Db$ with level $\Gamma_1(\ell)$. 

\begin{prop}
    \label{prop: univ obj Gamma1} 
    There exists a \emph{universal Cayley--Hamilton representation of level $\Gamma_1(\ell)$} (resp.\ over $\Db$), denoted
    \[
    \left((\tilde\rho_{\Gamma_1} : G_\ell \to \tilde E_{\Gamma_1}^\times, \tilde R_{\Gamma_1}, D_{\tilde E_{\Gamma_1}}), u_{\Gamma_1}\right) \quad \left(\mathrm{resp.\ } 
    \left((\rho_{\Gamma_1} : G_\ell \to E_{\Gamma_1}^\times, R_{\Gamma_1}, D_{E_{\Gamma_1}}), u_{\Gamma_1}\right)
    \right)
    \]
    where $u_{\Gamma_1} \in \tilde R_{\Gamma_1}^\times$ (resp.\ $u_{\Gamma_1} \in R_{\Gamma_1}^\times$). This data is universal in the sense that, for every pair $((\rho_A : G_\ell \to  E_A^\times, A, D_{E_A}), u_A)$ (resp.\ over $\Db$), there exists a unique morphism of Cayley--Hamilton algebras (resp.\ Cayley--Hamilton $W(\F)$-algebras) 
    \[
    \phi : (E_{\Gamma_1}, R_{\Gamma_1}) \to (E_A,A) \qquad \text{such that} \quad u_{\Gamma_1} \mapsto u_A
    \]
    and such that
    \[
    \phi \circ \rho_{\Gamma_1} = \rho_A
    \]
    if and only if $((\rho_A : G_\ell \to  E_A^\times, A, D_{E_A}), u_A)$ is of level $\Gamma_1(\ell)$. Letting 
    \[
    \tilde D_{\Gamma_1} := D_{\tilde E_{\Gamma_1}} \circ \tilde\rho_{\Gamma_1} : G_\ell \to \tilde R_{\Gamma_1}, 
    \qquad 
    \left(\mathrm{resp.\ } 
    D_{\Gamma_1} := D_{E_{\Gamma_1}} \circ \rho_{\Gamma_1} : G_\ell \to R_{\Gamma_1}
    \right),
    \]
    the  pair $(\tilde D_{\Gamma_1}, u_{\Gamma_1})$ (resp.\ $(D_{\Gamma_1}, u_{\Gamma_1})$) is a \emph{universal pseudorepresentation of level $\Gamma_1(\ell)$} (resp.\ \emph{over $\Db$}) in the sense that, for every pair $(D_A : G_\ell \to A, u_A)$ (resp.\ over $\Db$, such that $D_A$ is a deformation of $\Db$), there exists a unique homomorphism (resp.\ $W(\F)$-algebra homomorphism) 
    \[
    \phi' : \tilde R_{\Gamma_1} \to A \ \left(\text{resp.\ } \phi' : R_{\Gamma_1} \to A\right)  \quad \text{ such that } \quad u_{\Gamma_1} \mapsto u_A
    \]
    and such that 
    \[
    \phi' \circ \tilde D_{\Gamma_1} = D_A \quad \left(\mathrm{resp.\ } \phi' \circ D_{\Gamma_1} = D_A\right) 
    \]
    if and only if $(D_A,u_A)$ is of level $\Gamma_1(\ell)$. 

    Finally, if, for every $\Db$, the finite field $\F$ is taken to be the minimal field of definition of $\Db$, then all of the non-localized objects (decorated with tildes) above are the product over the set of $\Db$ of the localized objects. 
\end{prop} 

Note that $R_{\Gamma_1}$, the universal pseudodeformation ring of level $\Gamma_1(\ell)$ over $\Db$,  may not be a local ring. Indeed, $R_{\Gamma_1}$ parameterizes not only a pseudorepresentation but also the additional datum of $u$, which is a root of 
\[
D_{\Gamma_1}(X-\Fr_\ell) =X^2 - \Tr_{D_{\Gamma_1}}(\Fr_\ell)X + {\det}_{D_{\Gamma_1}}(\Fr_\ell) \in R_{\Gamma_1}[X]. 
\] 
Therefore, for $R_{\Gamma_1}$ to be non-local, it is necessary that $\Db(X-\Fr_\ell)$ has distinct roots. In Proposition \ref{prop: present RGamma1}, we characterize exactly when $R_{\Gamma_1}$ is local.

\begin{proof}[{Proof of Proposition \ref{prop: univ obj Gamma1}}]
    We know (see Definition \ref{defn: background on PsR and CH}) that the moduli of pseudorepresentations is a disjoint union of the deformation spaces of pseudorepresentations. Consequently, the localized-at-$\Db$ part of the proposition implies the whole. 
    
    Let $(\rho_\Db : G_\ell \to E_\Db^\times, R_\Db, D_{E_\Db})$ denote the universal Cayley--Hamilton representation over $\Db$, whose scalar ring is the universal pseudodeformation ring $R_\Db$ of $\Db$; this is the notation set up in \S\ref{subsec: pseudo setup}. First we form the polynomial algebra $R_\Db[u]$ and let $R_\Db[u] \rsurj R'$ denote its quotient cutting out the condition \eqref{eq: pseudo Fr eigen}. To allay any concerns about topology, we point out that $R'$ is a finite $R_\Db$-algebra (and thereby inherits a profinite $\m_\Db$-adic topology) because it is a quotient of 
    \begin{equation}
    \label{eq: RGamma1 quadratic presentation}
        \frac{R_\Db[u]}{u^2 - \Tr_{D^u_\Db}(\Fr_\ell)u + {\det}_{D^u_\Db}(\Fr_\ell)}.
    \end{equation}
    
    Let $(\rho' : G_\ell \to E'^\times, R', D_{E'})$ denote the base change of the universal Cayley--Hamilton representation over $R_\Db$ along $R_\Db \to R'$. Next we pass to the Cayley--Hamilton quotient $(E_{\Gamma_1},R_{\Gamma_1})$ of $(E', R')$ cut out by the condition \eqref{eq: Gamma1 flag equation}; note that the term ``Cayley--Hamilton quotient'' must be interpreted as in Definition \ref{defn: background on PsR and CH}, which points to  \cite[Def.\ 2.4.8]{WWE4}. 
    
    Thus we arrive at the data we are claiming is universal over $\Db$: a Cayley--Hamilton representation $(\rho_{\Gamma_1} : G_\ell \to E_{\Gamma_1}^\times, R_{\Gamma_1}, D_{E_{\Gamma_1}})$ along with the projection $u_{\Gamma_1} \in R_{\Gamma_1}$ of $u$ under the surjection $R_\Db[u] \rsurj R_{\Gamma_1}$. 

    Finally, we prove universality. Let $(\rho_A : G_\ell \to E_A^\times, A, D_{E_A})$ be over $\Db$, and let $u_A \in A^\times$ be a $\Fr_\ell$-eigenvalue of $D_A = D_{E_A} \circ \rho_A$. By the universal property of $\rho_\Db \otimes_{R_\Db} R_\Db [u]$, there is a unique morphism of Cayley--Hamilton algebras 
    \[
    \phi_A : (E_\Db[u], R_\Db[u]) \to (E_A,A)
    \]
    such that $\rho_A = \phi_A \circ \rho_\Db$, $D_{E_A} \circ \rho_A = \phi_A \circ D_{E_\Db} \circ \rho_\Db$, and $\phi_A(u) = u_A$. Denote by $\phi_{\Gamma_1}$ the morphism of Cayley--Hamilton representations 
    \[
    \phi_{\Gamma_1} : \left(\rho_\Db[u] : G_\ell \to  E_\Db[u]^\times, R_\Db[u], D_{E_\Db} \otimes_{R_\Db}R_\Db[u]\right) \to (\rho_{\Gamma_1} : G_\ell \to E_{\Gamma_1}^\times,R_{\Gamma_1}, D_{E_{\Gamma_1}}).
    \]
    Reading Definition \ref{defn: level Gamma1 ell}, it is apparent that $(\rho_A, u_A)$ is of level $\Gamma_1(\ell)$ if and only if $\phi_A$ factors through $\phi_{\Gamma_1}$ because $(\rho_A, u_A)$ is of level $\Gamma_1(\ell)$ if and only if the relations generating the kernel of $\phi_{\Gamma_1}$ vanish in $(E_A,A)$, and those relations generate the kernel of $\phi_{\Gamma_1}$.

    Having established the universality of $(\rho_{\Gamma_1},u)$ among Cayley--Hamilton representations of level $\Gamma_1(\ell)$, the universality of $D_{\Gamma_1} := D_{E_{\Gamma_1}} \circ \rho_{\Gamma_1}$ follows according to a standard argument; see e.g.\ the proof of \cite[Thm.\ 2.5.5]{WWE4}. 
\end{proof}

We continue our study locally on the moduli space of pseudorepresentations, that is, over $\Db : G_\ell \to \F$. Let $\Lambda = \Lambda_{[\det \Db]}$ denote the local factor of $\tilde \Lambda$ corresponding to the tamely ramified character $\det \Db : G_\ell \to \F^\times$. For varying coefficient rings, we let $A$ denote a topologically finite type $W(\F)$-algebra equipped with a $\Lambda$-algebra structure. This means that we take our coefficient rings $A$ to carry a tamely ramified determinant character $\delta_A : G_\ell \to A^\times$ deforming $\det \Db$ (Proposition \ref{prop: univ deteterminant}). 

Let $\bar u, \bar w \in \F$ denote roots of $\Db(X-\Fr_\ell)$. Note that it is possible that $\bar u = \bar w$; likewise, when $\Db$ is defined over $\F$, it is possible that the monic quadratic polynomial $\Db(X-\Fr_\ell)$ is irreducible, in which case $\bar u, \bar w$ are defined up to Galois conjugacy in the quadratic extension $\F'$ of $\F$. Let $u', w' \in A$ denote their canonical lifts to $W(\F)$, or to $W(\F')$ in the irreducible case, respectively (they are roots of unity of order prime to $p$)

Consider some pseudorepresentation $D : G_\ell \to A$ over $\Db$ such that ${\det}_D = \delta_A$. Let $u \in A^\times$ be a root of the characteristic polynomial $D(X-\Fr_\ell)$ of $\Fr_\ell$ and assume that $u - u' \in \m_A$ for all maximal ideals $\m_A \subset A$. Then we let 
\[
\tilde u := u \cdot u'^{-1}-1 \in \mathrm{Jac}(A). 
\]
Thus there exists some root $w \in A^\times$ of $D(X-\Fr_\ell)$ such that $D(X-\Fr_\ell) = (X-u)(X-w)$, and it may be given by
\[
w := \delta_A(\Fr_\ell)\cdot u^{-1} \in A^\times; \quad \text{also, let } \tilde w := w \cdot w'^{-1}-1 \in \mathrm{Jac}(A). 
\]

In particular, we set up the universal instance of this notation with the level $\Gamma_1(\ell)$ condition, letting $A = R_{\Gamma_1}$: given $u_{\Gamma_1} \in R_{\Gamma_1}$ as in Proposition \ref{prop: univ obj Gamma1}, we have $\tilde u_{\Gamma_1} = u_{\Gamma_1} \cdot u'^{-1}-1 \in R_{\Gamma_1}$, and likewise $w_{\Gamma_1}$ and $\tilde w_{\Gamma_1}$ as given above. The ring $R_{\Gamma_1}$ has a $\Lambda$-algebra structure via the determinant character coming from the determinant of the universal pseudorepresentation: $\delta_{\Gamma_1} := \delta_{R_{\Gamma_1}} = \det_{D_{\Gamma_1}}$. 

\begin{prop}
\label{prop: present RGamma1}
Let $\Db$ be as above, and let $\bar u, \bar w \in \bF$ be chosen as above. There is a presentation of $R_{\Gamma_1}$ over $\Lambda$ as follows, expressed in five cases. 
\begin{enumerate}[label=(\roman*)]
    \item[(0)] Case (0) is a trivial case defined by the condition that neither $(\Db,\bar u)$ nor $(\Db,\bar w)$ has level $\Gamma_1(\ell)$. In this case, $R_{\Gamma_1} = 0$. 
    \item Case (i) is defined by the condition that $\Db = \psi(\nu(\bar u)\oplus \nu(\bar w))$ for distinct $\Fr_\ell$-eigenvalues $\bar u \neq \bar w$ in $\F^\times$. There is a presentation of $R_{\Gamma_1}$ by
    \[
    \Lambda\lb \tilde u \rb  \times \Lambda \lb \tilde w\rb  \risom R_{\Gamma_1}
    \]
    such that $(u, w) \mapsto  u_{\Gamma_1} \in R_{\Gamma_1}$. The universal level $\Gamma_1(\ell)$ deformation of $\Db$, $D_{\Gamma_1}: G_\ell \to R_{\Gamma_1}$, is given under this presentation by  
    \[
    D_{\Gamma_1} = \psi\left(\delta_{\Gamma_1} \cdot \nu((u,w))^{-1} \oplus \nu((u,w))\right).
    \]
    \item Case (ii) is defined by the condition that the determinant character $\bar \delta = {\det}_\Db$ of $\Db$ is ramified; thanks to the $\Gamma_1(\ell)$ condition, it follows that $\Db = \psi(\bar \delta \cdot \nu(\bar u)^{-1} \oplus \nu(\bar u))$ for some unique $\bar u \in \F^\times$. There is a presentation of $R_{\Gamma_1}$ by 
    \[
    \Lambda\lb \tilde u \rb  \risom R_{\Gamma_1}
    \]
    where the formal variable $\tilde u$ is sent to $\tilde u_{\Gamma_1} \in R_{\Gamma_1}$. The universal level $\Gamma_1(\ell)$ deformation of $\Db$, $D_{\Gamma_1}: G_\ell \to R_{\Gamma_1}$, is given under this presentation by 
    \[
    D_{\Gamma_1} = \psi\left(\delta_{\Gamma_1} \cdot \nu(u)^{-1} \oplus \nu(u)\right).
    \]
    \item Case (iii) is defined by the condition that $\Db = \psi(\nu(\bar u) \oplus \nu(\bar u))$ for some $\bar u \in \F^\times$; in other words, $\Db$ comes from an unramified scalar representation. There is a presentation of $R_{\Gamma_1}$ by $\Lambda\lb \tilde u \rb  \risom R_{\Gamma_1}$ and a formula for $D_{\Gamma_1}$ exactly as in Case (ii). 
    \item Case (iv) is defined by the condition that $\Db$ is irreducible over $\F$ but reducible over the quadratic extension $\F'/\F$, which is equivalent to $\Db \otimes_\F \F' = \psi(\nu(\bar u) \oplus \nu(\bar w))$ where $\bar u, \bar w \in \F'$ are distinct and Galois conjugate over $\F$. There is a presentation of $R_{\Gamma_1}$ by 
    \[
    \left(\Lambda \otimes_{W(\F)} W(\F')\right) \lb \tilde u\rb \isoto R_{\Gamma_1}
    \]
    such that $u \mapsto u_{\Gamma_1} \in R_{\Gamma_1}$. Under base extension of $R_{\Gamma_1}$ to $R_{\Gamma_1} \otimes_{W(\F)} W(\F')$ (i.e.\ replacing $\F$ by $\F'$), one has the situation of Case (i). 
\end{enumerate}
\end{prop}

\begin{proof}
    In all cases, the description of $R_{\Gamma_1}$ lies over its $\Lambda$-algebra structure arising from $\delta_{\Gamma_1} = {\det}_{D_{\Gamma_1}}$.

    First we address Case (i). The assumption $\bar u \neq \bar w$ implies that the universal reducible pseudodeformation ring $R_\Db^\mathrm{red}$ of $\Db$ has the form $R_{\nu(\bar u)} \hat\otimes_{W(\F)} R_{\nu(\bar w)}$ \cite[Prop.\ 4.2.6]{WWE4}, or, equivalently, that deforming $\Db$ amounts to independently deforming the characters $\nu(\bar u), \nu(\bar w) : G_\ell \to \F^\times$ to characters we will call $\chi_{\bar u}, \chi_{\bar w} : G_\ell \to A^\times$, respectively. Therefore condition \eqref{eq: pseudo Fr eigen} cuts out the subfunctor of $\Spec R_\Db[u]$ that is the disjoint union of 
    \begin{itemize}
        \item the subfunctor characterized by $\chi_{\bar u} = \nu(u)$, which determines $\chi_{\bar w}$ as $\chi_{\bar w} = \delta \cdot \nu(u)^{-1}$, and 
        \item the subfunctor characterized by $\chi_{\bar w} = \nu(u)$, which determines $\chi_{\bar u}$ as $\chi_{\bar u} = \delta \cdot \nu(u)^{-1}$. 
    \end{itemize} 
    Each subfunctor is parameterized by $R_{\Gamma_1} \rsurj \Lambda\lb \tilde u\rb$ where $u_{\Gamma_1} \mapsto u$ (resp.\ by $R_{\Gamma_1} \rsurj \Lambda \lb \tilde w\rb$ where $u_{\Gamma_1} \mapsto w$), because $\Lambda\lb \tilde u\rb$ accounts for exactly the data of the determinant $\delta_A = \chi_{\bar u} \chi_{\bar w}$ along with an unramified deformation $\chi_{\bar u}$ of $\nu(\bar u)$ (resp.\ $\chi_{\bar w}$ of $\nu(\bar w)$). Thus we have a $\Lambda$-algebra map $R_{\Gamma_1} \to \Lambda \lb \tilde u\rb \times \Lambda \lb \tilde w \rb$. 

    We claim the composite map with the product of the pair of surjections to residue fields 
    \[
    R_{\Gamma_1} \to \Lambda \lb \tilde u\rb \times \Lambda \lb \tilde w \rb \rsurj \F \times \F
    \]
    is surjective. For this surjectivity, it suffices to observe that, by their definitions, \[
    R_{\Gamma_1} \ni u_{\Gamma_1}-u' \mapsto (0,\bar w - \bar u)
   \quad\text{ but } \quad R_{\Gamma_1} \ni u_{\Gamma_1}-w' \mapsto (\bar u - \bar w,0).
   \] 

    By the henselian property of $R_{\Gamma_1}$, we uniquely lift the idempotents $(1,0), (0,1) \in \F \times \F$ to orthogonal complementary idempotents $e_u, e_w \in R_{\Gamma_1}$, respectively, over the surjection above. Using these idempotents, we define a $\Lambda$-algebra map
    \[
    \Lambda\lb \tilde u\rb \times \Lambda\lb \tilde w\rb \to R_{\Gamma_1}
    \]
    characterized by 
    \begin{gather*}
    (u,0) = ((\tilde u + 1)u',0) \mapsto u_{\Gamma_1} \cdot e_u, \qquad (0,w)=(0,(\tilde w +1)w') \mapsto u_{\Gamma_1} \cdot e_w \\ 
    \Lambda \times \Lambda \ni (\lambda, \lambda') \mapsto \lambda e_u + \lambda' e_w. 
    \end{gather*}
    Now it is straightforward to check that the two maps above are mutually inverse, establishing the desired isomorphism of $\Lambda$-algebras $R_{\Gamma_1} \to \Lambda \lb \tilde u\rb \times \Lambda \lb \tilde w \rb$. 

    In Case (ii), the assumption that $(\Db,\bar u)$ has level $\Gamma_1(\ell)$ implies by Lemma \ref{lem: Gamma on PsR is simple} that $\Db = \psi(\bar\delta \cdot \nu(\bar u)^{-1} \oplus \nu(\bar u))$. And like Case (i), because the characters comprising $\Db$ are unequal, a deformation $D_A$ of $\Db$ to $A$ amounts to a pair of deformations $(\chi_1, \chi_{\bar u})$ to $A$ of the pair $(\bar\delta \cdot \nu(\bar u)^{-1}, \nu(\bar u))$. Because any deformation of $\bar\delta \cdot \nu(\bar u)^{-1}$ remains ramified, it follows from Lemma \ref{lem: Gamma on PsR is simple} and the argument of Case (i) that $((\chi_1, \chi_{\bar u}), x)$ (for $x \in A^\times$) has level $\Gamma_1(\ell)$ if and only if $\chi_{\bar u} = \nu(x)$. Then it follows from the same argument as in Case (i) that the map $R_{\Gamma_1} \to \Lambda\lb \tilde u_{\Gamma_1}\rb$ corresponding to the pair consisting of 
    \[
    D_{\Lambda\lb \tilde u_{\Gamma_1}\rb} = \psi(\tilde \delta \cdot \nu(u_{\Gamma_1})^{-1} \oplus \nu(u_{\Gamma_1}))
    \]
    and $u_{\Gamma_1}$ is an isomorphism.

    We begin our proof in Case (iii) by noticing that $R_{\Gamma_1}$ is local, due to its quadratic presentation \eqref{eq: RGamma1 quadratic presentation} over $R_\Db$ and the assumption that $\Db(X-\Fr_\ell) = (X-\bar u)^2$ has a double root. Now we produce a $\Lambda$-algebra homomorphism $\Lambda\lb \tilde u \rb \to R_{\Gamma_1}$ by sending $\tilde u$ to $u_{\Gamma_1} u'^{-1}-1$. This is a legitimate local homomorphism of complete local rings because $u_{\Gamma_1} u'^{-1}-1$ lies in the maximal ideal of $R_{\Gamma_1}$. 

    On the other hand, we can produce a pseudorepresentation $D_{\Lambda\lb \tilde u\rb} : G_\ell \to \Lambda\lb \tilde u\rb$ whose determinant is the universal determinant valued in $\Lambda$, 
    \[
    D_{\Lambda\lb \tilde u\rb} := \psi\left(\tilde \delta \cdot \nu(u)^{-1} \oplus \nu(u)\right), 
    \]
    where $u=u'(\tilde u+1) \in \Lambda\lb \tilde u\rb$ as usual. As in Lemma \ref{lem: Gamma on PsR is simple}, it is straightforward to see that the diagonal representation $\rho_{\Lambda\lb \tilde u\rb} : G_\ell \to \GL_2(\Lambda\lb \tilde u\rb)$ that is the direct sum of characters $\tilde \delta \cdot \nu(u)^{-1} \oplus \nu(u)$ forms a pair $(\rho, u)$ that has level $\Gamma_1(\ell)$. Thus, reading Definition \ref{defn: pseudo Gamma1}, the existence of this $(\rho,u)$ means that $(D_{\Lambda\lb \tilde u\rb},u)$ also has level $\Gamma_1(\ell)$. 

    It is visible that the local homomorphism $R_{\Gamma_1} \to \Lambda\lb \tilde u\rb$, which arises from the moduli interpretation of $R_{\Gamma_1}$ applied to the pair $(D_{\Lambda\lb \tilde u\rb}, u)$, is a two-sided inverse of the previously constructed homomorphism $\Lambda \lb \tilde u \rb \to R_{\Gamma_1}$, completing Case (iii). 

    In Case (iv), the statement about the compatibility with Case (i) after base extension along $\otimes_{W(\F)} W(\F')$ is clear; in particular, such $\Db$ are unramified with distinct $\Fr_\ell$-eigenvalues. Thus it will suffice to define a $W(\F)$-algebra homomorphism $W(\F') \to R_{\Gamma_1}$ and a target of $\tilde u$ in $R_{\Gamma_1}$ such that, after base extension, it corresponds with either one of $\tilde u$ or $\tilde w$ as in Case (i). 
    
    Letting $\bar u, \bar w \in \F'^\times$ be the roots of $\Db(X-\Fr_\ell)$ and letting $u',w' \in W(\F')^\times$ denote their canonical lifts, we have a canonical polynomial with coefficients in $W(\F)$, 
    \[
    (X-u')(X-w') \in W(\F)[X].
    \]
    The data $(\Db \otimes_\F \F', \bar u)$ defines a surjection $R_{\Gamma_1} \to \F'$ sending $u_{\Gamma_1} \mapsto \bar u$. Because $R_{\Gamma_1}$ is henselian, it admits a unique root of $(X-u')(X-w')$ that maps to $\bar u$. We will also call this root by the name $u' \in R_{\Gamma_1}$ and use it to define a $W(\F)$-algebra homomorphism 
    \[
    W(\F') = W(\F)[u'] \to R_{\Gamma_1}.
    \]
    Then let $\tilde u := u_{\Gamma_1} \cdot u'^{-1} - 1 \in R_{\Gamma_1}$, as usual.
\end{proof}

The level $\Gamma_0$ expression of the universal objects is simply the specialization of the $\Gamma_1$ objects along the condition that the determinant $\delta$ is unramified. For this, we use the unramified deformation ring $\Lambda_0$ of $\bar\delta = {\det}_{\Db}$, which Proposition \ref{prop: univ deteterminant} describes as the augmentation quotient of $\Lambda$ by the augmentation ideal for the group $(\F_\ell^\times)^{(p)}$.  

\begin{cor}
    \label{cor: univ obj Gamma0}
    There exists a \emph{universal Cayley--Hamilton representation of level $\Gamma_0(\ell)$ over $\Db$}, denoted
    \[
    \left((\rho_{\Gamma_0} : G_\ell \to E_{\Gamma_0}^\times, R_{\Gamma_0}, D_{E_{\Gamma_0}}), u_{\Gamma_0}\right)
    \]
    (where $u_{\Gamma_0} \in R_{\Gamma_0}^\times$). This data is universal in the same sense as in the $\Gamma_1$ case described in Proposition \ref{prop: univ obj Gamma1}. In particular, letting $D_{\Gamma_0} := D_{E_{\Gamma_0}} \circ \rho_{\Gamma_0} : G_\ell \to R_{\Gamma_0}$, the  pair $(D_{\Gamma_0}, u_{\Gamma_0})$ is a \emph{universal pseudorepresentation of level $\Gamma_0(\ell)$ over $\Db$} in the same sense as in the $\Gamma_1$ case described in Proposition \ref{prop: univ obj Gamma1}. 

    All of the level $\Gamma_0$ universal objects described here are the pushout over $\Lambda$ along the quotient map $\Lambda \rsurj \Lambda_0 \cong W(\F)\lb y\rb$. In particular, 
    \[
    (E_{\Gamma_1}, R_{\Gamma_1}) \otimes_{\Lambda} \Lambda_0  \isoto (E_{\Gamma_0}, R_{\Gamma_0}) 
    \]
    and $u_{\Gamma_1} \mapsto u_{\Gamma_0}$ along these maps. 
\end{cor}

\subsection{Comparison of $U$ vs.\ $w$ theories at level $\Gamma_0$}\label{subsec: comparison R side}
\label{subsec: local def compare U and W}

The authors of \cite{WWE5} have formulated an \emph{unramified-or-Steinberg} condition on $p$-adic Cayley--Hamilton representations of $G_\ell$ that was meant to characterize those Galois representations arising from modular eigenforms of weight $2$ and $\ell$-local level $\Gamma_0(\ell)$ that are eigenforms for the Hecke algebra whose $\ell$-local operator is the Atkin--Lehner operator $w_\ell$. The purpose of this section is to compare the $w_\ell$-based theory of \cite{WWE5} with the $U_\ell$-based theory of $\ell$-local level $\Gamma_0(\ell)$ that we developed in \S\ref{subsec: Gamma1 pseudodef} and characterized in Corollary \ref{cor: univ obj Gamma0}. We will express this theory without the restriction to weight $2$ of \cite{WWE5}.

We state below the unramified-or-Steinberg condition \textit{of weight 2}, which is a correction of the definition of \cite[\S3.4]{WWE5}; the correction appeared in \cite[Def.\ 2.2.2]{HWWE1}. 
\begin{defn}
    \label{defn: US wt 2}
    Let $\rho : G_\ell \to E^\times$ be an $E$-valued Cayley--Hamilton representation with scalar ring $A$. Let $\ep \in \{\pm 1\}$. Call $\rho$ \emph{$\ep$-unramified-or-Steinberg (of weight 2)} provided that 
    \begin{enumerate}[label = (\roman*)]
    \item the determinant homomorphism $\det \rho : G_\ell \to A^\times$ is unramified
    \item for all $(\sigma,\tau) \in G_\ell \times I_\ell \cup I_\ell \times G_\ell$,
        \[
        (\rho(\sigma) - (\kappa\cdot\nu(-\epsilon))(\sigma)) \cdot (\rho(\tau) - \nu(-\epsilon)(\tau)) = 0. 
        \]
    \end{enumerate}
\end{defn}

Like the $\ell$-local level $\Gamma_1(\ell)$ of \S\ref{subsec: Gamma1 pseudodef}, the idea behind this definition is that condition (ii) is satisfied for Galois representations arising from modular eigenforms of weight 2 and level $\Gamma_0(N)$ with $\ell \mid \mid N$ and with $w_\ell$-eigenvalue $\ep$; this matches with $\mathbf{w}_\ell$-eigenvalue $\bep = \ep \cdot \ell$ in weight $2$, and via $\bep = \ep \cdot \ell^{k/2}$ in general weights $k$ (Remark \ref{rem: A-L scaling comparison} compares $\mathbf{w}_\ell$ and $w_\ell$).

Here is an expression of the form of the Galois representation in terms of Atkin--Lehner eigenvalues. This results from combining Propositions \ref{prop: galois rep mod form} and \ref{prop:U-AL relation}. 

\begin{cor}
\label{cor: galois rep mod form A-L}
Let $f$ denote a weight $k$ modular Hecke eigenform over $\oQ_p$ with level $N$, $\ell$-local level $\Gamma_0(\ell)$, and nebentypus $\chi$ with respect to a system of Hecke operators such that the ramified operator at $\ell$ is the Atkin--Lehner operator $\mathbf{w}_\ell$ (with $\ell \in \cN \setminus \cS$ as in Definition \ref{defn: Hecke algebras}) and $\mathbf{w}_\ell \cdot f = \bep_\ell f$. Let $\rho_f$ as in Proposition \ref{prop: galois rep mod form}. Then either $\rho_f$ is unramified at $\ell$ or $\rho_f\vert_{G_\ell}$ has the form
\[
\rho_f\vert_{G_\ell} \simeq \nu(-\upsilon_\ell) \otimes \ttmat{\kappa}{\mathrm{Kum}(\ell)}{0}{1},
\]
where $\mathrm{Kum}(\ell) \in \Ext^1_{G_\ell}(1,\kappa)$ denotes the Kummer class of $\ell$, and we define
\begin{equation}
    \label{eq: upsilon epsilon comparison}
    \upsilon_\ell := \ell^{-1} \cdot \bep_\ell = \ell^{k-1}\lr{\ell} \cdot \bep_\ell^{-1}. 
\end{equation}
\end{cor}

Importantly, \eqref{eq: upsilon epsilon comparison} expresses our convention for comparing $\upsilon_\ell$ to a $\mathbf{w}_\ell$-eigenvalue. The equality in \eqref{eq: upsilon epsilon comparison} follows from the facts that $\chi$ can be taken to have modulus $N/\ell$ because the $\ell$-local level is $\Gamma_0(\ell)$, and $\mathbf{w}_\ell^2$ acts as $\ell^k \lr{\ell}$ on $M_{k,\Z_p}(N, \Delta)$ as recorded in Remark \ref{rem: ramified Hecke op facts}.

We set up the following natively local generalization of Definition \ref{defn: US wt 2}---in particular, there are no longer implicit conditions on weight and on level away from $\ell$. We replace the sign ``$\ep$'' of Definition \ref{defn: US wt 2}, which was a choice of square root of $1$, with an undetermined root $\upsilon$ of 
\begin{equation}
\label{eq: upsilon poly}
X^2 - \delta(\Fr_\ell)/\ell, 
\end{equation}
i.e.\ a variable square root $\upsilon$ of $\delta(\Fr_\ell)/\ell$. Here $\delta : G_\ell \to A^\times$ continues to denote the determinant character of a 2-dimensional representation. 

\begin{defn}
    \label{defn: US(ep)}
    Let $\rho : G_\ell \to E^\times$ be an $E$-valued Cayley--Hamilton representation with scalar ring $A$ and determinant $\delta : G_\ell \to A^\times$. Let $\upsilon$ denote a choice of square root $\upsilon=\sqrt{\delta(\Fr_\ell)/\ell} \in A^\times$. Call $\rho$ \emph{$\upsilon$-unramified-or-Steinberg}, denoted $\mathrm{US}(\upsilon)$, provided that the following properties of the pair $(\rho,\upsilon)$ hold. 
    \begin{enumerate}[label = (\roman*)]
    \item $\delta$ is unramified and 
    \item for all $(\sigma,\tau) \in G_\ell \times I_\ell \cup I_\ell \times G_\ell$,
    \begin{equation}
        \label{eq: US relation}
        (\rho(\sigma) - (\kappa\cdot\nu(-\upsilon))(\sigma)) \cdot (\rho(\tau) - \nu(-\upsilon)(\tau)) = 0. 
    \end{equation}
    \end{enumerate}
    When the data of $A$ and $\delta$ are implicit, write $A[\upsilon] := A[X]/(X^2 - \delta(\Fr_\ell)/\ell)$. 
\end{defn}

For example, for Galois representations coming from modular eigenforms of weight $2$ and level $\Gamma_0(N)$, $\delta(\Fr_\ell)/\ell = 1$ and $\upsilon$ replaces $\epsilon$ as a choice of sign. More generally, for $f$ as in Corollary \ref{cor: galois rep mod form A-L}, 
\[
\det \rho_f(\Fr_\ell)/\ell = (\kappa \cdot \nu(-\upsilon_\ell)^2)(\Fr_\ell)/\ell = \upsilon_\ell^2.
\]
The scalar $\upsilon$ varies discretely relative to the determinant because we assume residue characteristic $p\neq 2$. 

\begin{rem}
 A possible alternate term for this condition is ``unramified, or an unramified twist of Steinberg (by $\nu(-\upsilon)$).'' We also remark that a weight $k$ version of the condition, meaning that one assumes that $\delta = \kappa^{k-1}$, was formulated by Deo \cite[Defs.\ 2.1, 2.3]{deo2024}.
\end{rem}

The definition is designed, like Definition \ref{defn: US wt 2}, so that \emph{any} unramified $\rho$ satisfies the definition, while ramification is supposed to be tolerated only when it appears as ``$\mathrm{Kum}(\ell)$'' for $\rho$ of the form stated in Corollary \ref{cor: galois rep mod form A-L}.

Here is the construction of a universal Cayley--Hamilton algebra and scalar $\upsilon$ with condition $\mathrm{US}(\upsilon)$ over $\Db$, which is a mild generalization of what appears in \cite[\S3]{WWE5}. We express this over the universal data $(\tilde \delta, \tilde \upsilon)$ of an unramified deformation $\tilde \delta : G_\ell \to \Lambda_0^\times$ of ${\det}_\Db$ and the universal root $\tilde \upsilon \in \Lambda [\tilde \upsilon]$ of \eqref{eq: upsilon poly}. 

Because the setup and argument are identical, we also give a universal version (not just over a fixed $\Db$) in which $\Db$ varies. This is expressed over the universal unramified determinant character $\tilde \delta : G_\ell \to \tilde \Lambda_0^\times$. 

\begin{prop}
    \label{prop: univ US}
    Suppose that the determinant $\det \Db : G_\ell \to \F^\times$ of $\Db$ is unramified. There exists a \emph{universal unramified-or-Steinberg Cayley--Hamilton representation} (resp.\ over $\Db$), denoted 
    \[
    \left((\tilde\rho_\mathrm{US}: G_\ell \to \tilde E_\mathrm{US}^\times, \tilde R_\mathrm{US}, D_{\tilde E_\mathrm{US}}), \upsilon_\mathrm{US}\right),
    \quad 
    \left(\text{resp. }\left(
    (\rho_\mathrm{US}: G_\ell \to E_\mathrm{US}^\times, R_\mathrm{US}, D_{E_\mathrm{US}}), \upsilon_\mathrm{US}
    \right)\right),
    \]
    where $\upsilon_\mathrm{US} \in \tilde R_\mathrm{US}$ (resp.\ $\upsilon_\mathrm{US} \in R_\mathrm{US}$). This data is universal in the sense that, for every pair $((\rho_A, E_A, D_{E_A}), \upsilon_A)$ (resp.\ over $\Db$), there exists a unique morphism of Cayley--Hamilton algebras (resp.\ Cayley--Hamilton $W(\F)$-algebras) 
    \[
    \phi : (E_\mathrm{US}, R_\mathrm{US}) \to (E_A,A) \qquad \text{such that} \quad \upsilon_\mathrm{US} \mapsto \upsilon_A
    \]
    and such that
    \[
    \phi \circ \rho_\mathrm{US} = \rho_A
    \]
    if and only if $((\rho_A, E_A, D_{E_A}),\upsilon_A)$ satisfies the $\mathrm{US}(\upsilon_A)$ condition. Letting 
    \[
    \tilde D_\mathrm{US} := D_{\tilde E_\mathrm{US}} \circ \tilde\rho_\mathrm{US} : G_\ell \to \tilde R_\mathrm{US}, 
    \qquad 
    \left(\mathrm{resp.\ } 
    D_\mathrm{US} := D_{E_\mathrm{US}} \circ \rho_\mathrm{US} : G_\ell \to R_\mathrm{US}
    \right),
    \]
    the  pair $(\tilde D_\mathrm{US}, \upsilon_\mathrm{US})$ (resp.\ $(D_\mathrm{US}, \upsilon_\mathrm{US})$) is a \emph{universal unramified-or-Steinberg pseudorepresentation} (resp.\ \emph{over $\Db$}) in the sense that, for every pair $(D_A : G_\ell \to A, \upsilon_A)$ (resp.\ over $\Db$, such that $D_A$ is a deformation of $\Db$), there exists a unique homomorphism (resp.\ $W(\F)$-algebra homomorphism) 
    \[
    \phi' : \tilde R_\mathrm{US} \to A \ \left(\mathrm{resp.\ } \phi' : R_\mathrm{US} \to A \right)  
    \quad \text{ such that } 
    \quad \upsilon_\mathrm{US} \mapsto \upsilon_A
    \]
    and such that 
    \[
    \phi' \circ \tilde D_\mathrm{US} = D_A \quad \left(\mathrm{resp.\ } \phi' \circ D_\mathrm{US} = D_A\right) 
    \]
    if and only if $(D_A,\upsilon_A)$ satisfies the $\mathrm{US}(\upsilon_A)$ condition.
\end{prop}

\begin{proof}
    This is proved in \cite[p.\ 25]{WWE5} in the special case where $\Db = \psi(\omega \oplus 1)$ over $\F_p$, and one fixes $\delta(\Fr_\ell) = \ell$ and $\upsilon = 1$ (hence $\Z_p$ plays the role of $\Lambda$). The same argument applies in this more general case, proceeding exactly along the lines of the $\Gamma_1(\ell)$ condition in Proposition \ref{prop: univ obj Gamma1}. 
\end{proof}

Having introduced the $\mathrm{US}(\upsilon)$ condition, we want to compare it with the level $\Gamma_0(\ell)$ condition of Definition \ref{defn: level Gamma1 ell}. Later, this will allow us to apply the results of \cite{WWE5}, which use the $\mathrm{US}(\upsilon)$ condition, to settings that use the $U_\ell$ operator instead of the $w_\ell$ operator.

\begin{prop}
\label{prop: UR implies US}
Let $\rho : G_\ell \to E^\times$ be a Cayley--Hamilton representation with local scalar ring $A$ and unramified determinant $\delta$. Let $u \in A^\times$ and assume that $A$ contains a square root of $\delta(\Fr_\ell)/\ell$. If $(\rho,u)$ is of level $\Gamma_0(\ell)$, then $\rho$ is $\mathrm{US}(\upsilon)$ for some choice of square root $\upsilon = \pm \sqrt{\delta(\Fr_\ell)/\ell}$. Moreover, $\rho$ is ramified if and only if there exists a unique choice of $\upsilon$ such that $\rho$ is $\mathrm{US}(\upsilon)$; this choice of $\upsilon$ is characterized by satisfying $-\upsilon \equiv u \pmod{\m_A}$. 
\end{prop}

\begin{proof}
    Let $\tau \in I_\ell$. The $\Gamma_0(\ell)$ condition \eqref{eq: Gamma1 flag equation} implies that $\rho(\tau)$ is unipotent, i.e., $\rho(\tau)$ has characteristic polynomial $(X-1)^2$. Also \eqref{eq: Gamma1 flag equation} implies that $\rho(\tau)-1$ is additive in $\tau \in I_\ell$: 
    \begin{equation}
        \label{eq: additivity rel}
        \text{for all } a \in \Z_p, \quad \rho(\tau^a)-1 = a(\rho(\tau)-1).
    \end{equation}
    It follows that $\rho$ is at most tamely ramified. 

    Next, letting $T \in I_\ell$ be a lift of a topological generator of the tame quotient of $I_\ell$, we apply \eqref{eq: Gamma1 flag equation} to $(\sigma,\tau) = (\Fr_\ell,T)$, obtaining
    \begin{equation}
        \label{eq: Fr-T relation}
        (\rho(\Fr_\ell) - \delta(\Fr_\ell)u^{-1})(\rho(T)-1) = 0.    
    \end{equation}
    Applying the tame inertia relation $\Fr_\ell T\Fr_\ell^{-1} = T^\ell$, we can commute the left side factors of the equation at the expense of scalings by $\ell$: we calculate that $(\rho(T^\ell)-1)(\rho(\Fr_\ell)-\delta(\Fr_\ell)u^{-1}\ell^{-1}) = 0$. In turn, because $\ell$ is a unit in $A$, the additivity relation \eqref{eq: additivity rel} implies that
    \[
    \left(\rho(T)-1\right)\left(\rho(\Fr_\ell)-\frac{\delta(\Fr_\ell)}{\ell}u^{-1}\right) = 0
    \]
    is equivalent to \eqref{eq: Fr-T relation}. On the other hand, applying \eqref{eq: Gamma1 flag equation} to $(\sigma,\tau) = (T,\Fr_\ell)$ yields
    \begin{equation}
        \label{eq: T Fr UR instance}
        (\rho(T)-1)(\rho(\Fr_\ell) - u) = 0.
    \end{equation}
    Subtracting this from the previous equation yields 
    \begin{equation}
        \label{eq: UR conclusion}
        (\rho(T)-1) \left(u- \frac{\delta(\Fr_\ell)}{\ell} u^{-1}\right) = 0
    \end{equation}
    as a consequence of the $\Gamma_0(\ell)$ condition on $(\rho,u)$. 

    Now choosing $\upsilon \in A^\times$ as in Definition \ref{defn: US(ep)}, we may factor 
    \[
    u- \frac{\delta(\Fr_\ell)}{\ell} u^{-1} = u^{-1}(u+\upsilon)(u-\upsilon). 
    \]
    Because $\rho$ is at most tamely ramified, we can now conclude from \eqref{eq: UR conclusion} that $u \not\equiv \pm \upsilon \pmod{\m_A}$ implies that $\rho$ is unramified. In this case, $\rho$ satisfies $\mathrm{US}(\upsilon)$ irrespective of the choice of $\upsilon$. 

    It remains to consider the case where $u \equiv -\upsilon \pmod{\m_A}$ for some choice of $\upsilon \in A$ satisfying $\upsilon^2 = \delta(\Fr_\ell)/\ell$. Fixing $\upsilon$ so that this congruence is satisfied and continuing with the assumption that $(\rho,u)$ has level $\Gamma_0(\ell)$, we will prove that $\rho$ is $\mathrm{US}(\upsilon)$.
    
    Using the factorization above, \eqref{eq: UR conclusion} reduces to 
    \begin{equation}
        \label{eq: EC instance}
        (\rho(T)-1)(u+\upsilon) = 0.    
    \end{equation}

    We claim that \eqref{eq: EC instance} implies that
    \begin{equation}
        \label{eq: EC}
        \left(\rho(\sigma)-1\right) \cdot \left(\nu(u)(\tau) - \nu(-\upsilon)(\tau)\right) = 0 \quad \text{ for all } (\sigma,\tau) \in I_\ell \times G_\ell. 
    \end{equation}
    The converse is clearly true, that is, \eqref{eq: EC} implies \eqref{eq: EC instance} by setting $(\sigma,\tau) = (T,\Fr_\ell)$. The special case $(T,\Fr_\ell)$ implies that \eqref{eq: EC} holds when restricted to $(\sigma,\tau) \in I_\ell \times \{\Fr_\ell\}$ because of the additivity relation \eqref{eq: additivity rel}. Because the right factor of \eqref{eq: EC} is a difference of unramified characters of $G_\ell$, the standard polynomial factorization for $n \in \Z_{\geq 1}$, $X^n-Y^n = (X-Y)(\dotsm)$ implies that \eqref{eq: EC} holds for $(\sigma, \tau)$ restricted to $I_\ell \times \mathscr{W}_\ell$, where $\mathscr{W}_\ell \subset G_\ell$ is the Weil group. By continuity, this establishes \eqref{eq: EC}. 

    Next, we will use \eqref{eq: EC} and the $\Gamma_0(\ell)$ condition to deduce that ``half'' of the $\mathrm{US}(\upsilon)$ condition \eqref{eq: US relation} holds; that is, we will first prove that
    \begin{equation}
        \label{eq: US instance}
        (\rho(\sigma) - 1)(\rho(\tau) - \nu(-\upsilon)(\tau)) = 0
    \end{equation}
     when restricted to $(\sigma,\tau) \in I_\ell \times G_\ell$. Indeed, the $\Gamma_0(\ell)$ condition implies a modified version of \eqref{eq: US instance} in which $\nu(-\upsilon)(\tau)$ is replaced by $\nu(u)(\tau)$, while \eqref{eq: EC} allows us to make exactly this replacement. Thus we have finished the ``first half.'' 

    It remains to prove the ``other half'' of \eqref{eq: US relation}, that is, where $(\sigma,\tau) \in G_\ell \times I_\ell$ and we must prove that
    \[
    \left(\rho(\sigma) - (\kappa \cdot \nu(-\upsilon))(\sigma)\right) \cdot (\rho(\tau)-1) = 0. 
    \] 
    To do this calculation, it will be useful to express \eqref{eq: EC} through an equivalent variant in which we change the scalar term $\left(\nu(u)(\tau) - \nu(-\upsilon)(\tau)\right)$ by replacing $\tau$ by $\tau^{-1}$, and then scaling it by $\delta(\tau)$. Also using the definition of $\upsilon$ as $\sqrt{\delta(\Fr_\ell)/\ell}$ and swapping $\sigma$ with $\tau$, this equivalent version of \eqref{eq: EC} simplifies to
     \[
     \left((\delta \cdot \nu(u^{-1}))(\sigma) - (\kappa \cdot \nu(-\upsilon))(\sigma)\right) \cdot \left(\rho(\tau)-1\right) = 0 \quad \text{ for all } (\sigma,\tau) \in G_\ell \times I_\ell. 
     \]   
    This implies the ``other half'' of \eqref{eq: US relation} through a closely analogous argument as in the first half, replacing $(\kappa \cdot \nu(-\upsilon))(\sigma)$ with $(\delta \cdot \nu(u^{-1}))(\sigma)$. 

    All that remains to prove the proposition is to note that when $\rho$ is ramified and $u \equiv -\upsilon \pmod{\m_A}$, then $\rho$ is not $\mathrm{US}(-\upsilon)$. This follows from noting that $(\rho(T)-1)(u-\upsilon) \neq 0$ because the right hand factor is a unit in $A$ (because $p$ is odd). This causes the $\mathrm{US}(-\upsilon)$ condition to fail when one evaluates it on $(\sigma,\tau) = (T,\Fr_\ell)$.
\end{proof}

We next give a converse statement relative to Proposition \ref{prop: UR implies US}. 

\begin{prop}
    \label{prop: US implies UR}
    Let $\rho : G_\ell \to E^\times$ be a Cayley--Hamilton representation with local scalar ring $A$ and unramified determinant $\delta$. If $\rho$ satisfies $\mathrm{US}(\upsilon)$ for some $\upsilon \in A^\times$ such that $-\upsilon$ is a root of the characteristic polynomial $\psi(\rho)_{A[Y]}(Y - \rho(\Fr_\ell))$ of $\Fr_\ell$, then $(\rho,-\upsilon)$ satisfies the $\Gamma_0(\ell)$ condition. 
\end{prop}

Note the condition ``$-\upsilon$ is a root ...'' is equivalent to the condition $\Tr \rho(\Fr_\ell)=-(\ell+1)\upsilon$. 

\begin{proof}
    We will first deduce that $\psi(\rho)$ is unramified, i.e.\ $I_\ell$ is in the kernel of $\psi(\rho)$ in the sense of \cite[\S1.17]{chenevier2014}. The $\mathrm{US}(\upsilon)$ condition implies that $(\rho(\tau)-1)^2 = 0$ for all $\tau \in I_\ell$. The determinant $\det \rho := \det_{\psi(\rho)}$ is unramified by definition of $\mathrm{US}(\upsilon)$. Thus by \cite[Cor.\ 1.14]{chenevier2014} and the fact that $2 \in A^\times$ (so that the trace determines the pseudorepresentation), it will suffice to show that $\Tr \rho := \Tr_{\psi(\rho)}$ is unramified in the sense that $\Tr \rho (\tau - 1) = 0$ for all $\tau \in I_\ell$; equivalently, by linearity of the trace, it suffices to show that $\Tr \rho (\tau) = 2$.  

    We will deduce $\Tr\rho$ is unramified from standard identities and the fact that $2 \in A^\times$. On one hand, we have the identity ``$2 \det(X) = \Tr(X)^2 - \Tr(X^2)$'' and apply it to $X = \rho(\tau) -1$. Using the input that $(\rho(\tau)-1)^2 = 0$ for all $\tau \in I_\ell$, we deduce that $2\det(X) = \Tr(X)^2$. On the other hand, because $\det \rho$ is unramified, we have (using $Y$ as a polynomial variable and using basic techniques for computing pseudorepresentations as in \cite[\S1.10]{chenevier2014})
    \begin{align*}
     {\det}_{\psi (\rho)}(X) & = {\det}_{\psi (\rho)}(\tau - 1) = {\det}_{\psi (\rho)}(\tau - Y)\vert_{Y=1} \\
    & = (1 - \Tr_{\psi (\rho)}(\tau) Y + Y^2)\vert_{Y=1} = 2 - \Tr_{\psi(\rho)}(\tau) = -\Tr_{\psi(\rho)}(X). 
    \end{align*}
    Putting together the two equalities, we deduce that $-2\Tr\rho(X) = \Tr\rho(X)^2$. We also know that $\Tr\rho(X) \equiv 0 \pmod{\m_A}$ due to \cite[Lem.\ 2.7(iv)]{chenevier2014}, which states that, when working over a scalar ring that is a field, nilpotence implies vanishing trace and determinant. Then the conclusion that $\Tr\rho(X) = 0$ follows from $2 \in A^\times$. 

    Now that we know that $\psi(\rho)$ is unramified, the assumption that the characteristic polynomial of $\rho(\Fr_\ell)$ has a root $u=-\upsilon$ in $A$ implies that $\psi(\rho) = \psi(\delta \cdot \nu(-\upsilon)^{-1}  \oplus \nu(-\upsilon))$ (as mentioned at the beginning of the proof), which matches the $\Fr_\ell$-eigenvalue condition of \eqref{eq: pseudo Fr eigen}. It remains to show that the $\Gamma_1(\ell)$ condition \eqref{eq: Gamma1 flag equation} is satisfied for $\Fr_\ell$-eigenvalue $u=-\upsilon$. 
    
    We will establish \eqref{eq: Gamma1 flag equation} for $\sigma, \tau \in G_\ell$ by using the $\mathrm{US}(\upsilon)$ relation \eqref{eq: US relation}. The issue we have to deal with is that the $\mathrm{US}(\upsilon)$ condition only controls pairs $(\sigma,\tau)$ for which at least one of the pair is an element of $I_\ell$. 
    
    Factor $\tau$ as $\tau = \alpha\beta$ where $\alpha \in I_\ell$ and $\beta \in \hat \Z \cdot \Fr_\ell$ under the usual semi-direct product decomposition $G_\ell^{\mathrm{tame}} = (\prod_{q \neq \ell} \Z_q) \rtimes \hat \Z \cdot \Fr_\ell$. Then we can apply \eqref{eq: US relation} for $(\sigma, \alpha) \in G_\ell \times I_\ell$ to eliminate $\alpha$ in the second equality of the following two equalities, 
    \begin{align*}
        & \big(\rho(\sigma) - (\delta \cdot \nu(u)^{-1})(\sigma)\big)\cdot \big(\rho(\tau) - \nu(u)(\tau)\big) \\
        =\, &  \big(\rho(\sigma) - (\delta \cdot \nu(u)^{-1})(\sigma)\big)\cdot \big(\rho(\alpha)\rho(\beta) - \nu(u)(\beta)\big) \\
        =\, &  \big(\rho(\sigma) - (\delta \cdot \nu(u)^{-1})(\sigma)\big)\cdot \big(\rho(\beta) - \nu(u)(\beta)\big).
    \end{align*}
    Next we factor $\sigma = \beta'\alpha'$ where $\alpha' \in I_\ell$, $\beta' \in \hat \Z \cdot \Fr_\ell$ and apply \eqref{eq: US relation} for $(\alpha', \beta) \in I_\ell \times G_\ell$ to eliminate $\alpha'$. 
    \begin{align*}
        &\big(\rho(\sigma) - (\delta \cdot \nu(u)^{-1})(\sigma)\big)\cdot \big(\rho(\beta) - \nu(u)(\beta)\big) \\
        =\, & \big(\rho(\beta')\rho(\alpha') - (\delta \cdot \nu(u)^{-1})(\beta')\big)\cdot \big(\rho(\beta) - \nu(u)(\beta)\big) \\
        =\, &  \big(\rho(\beta') - (\delta \cdot \nu(u)^{-1})(\beta')\big)\cdot \big(\rho(\beta) - \nu(u)(\beta)\big). 
    \end{align*}
    
    By continuity, it will suffice to prove that this expression vanishes when $\beta, \beta'$ are positive integral powers $(\beta,\beta') = (\Fr_\ell^b, \Fr_\ell^{b'})$ of $\Fr_\ell$. The $A$-subalgebra $E'$ of $E$ generated by $\rho(\lr{\Fr_\ell})$ has the form of a quotient of 
    \[
    \frac{A[X]}{X^2 - \Tr_D(\Fr_\ell)X + {\det}_D(\Fr_\ell)} \cong \frac{A[X]}{(X-u)(X-\delta(\Fr_\ell)u^{-1})}
    \]
    where $X$ is the image $\rho(\Fr_\ell)$ of $\Fr_\ell$. In this presentation for $E'$, the expression $\big(\rho(\beta') - (\delta \cdot \nu(u)^{-1})(\beta')\big)\cdot \big(\rho(\beta) - \nu(u)(\beta)\big)$ has the form
    \[
    (X^{b'}-(\delta(\Fr_\ell)u^{-1})^{b'}) \cdot (X^b - u^b), 
    \]
    which is divisible by the relation $(X-u)(X-\delta(\Fr_\ell)u^{-1})$. 
\end{proof}

\section{Universal global Galois (pseudo)representations of level $\Gamma_1(N)$}
\label{sec: global R side tame level}

As in \S\ref{sec: local pseudo theory}, we continue to allow $p \geq 3$ in this section. Elsewhere, $p \geq 5$. 

This section expresses a moduli theory of 2-dimensional (pseudo)representations of $\GGG$ over $p$-adic coefficient rings $A$ admitting local conditions matching those that arise from modular forms of weight $k$ and level $\Gamma_1(N)$. As in \S\ref{sec: local pseudo theory}, the test rings $A$ are topologically finitely generated over $\Z_p$. The main contribution is a \textit{non-localized} moduli space of such objects, in the sense that we do not impose any restrictions on the residual (pseudo)representation. We also show how the construction of moduli spaces of representations with such properties is straightforward, given our developments along with some recent improvements \cite{AHTW2026} of technology to impose conditions from $p$-adic Hodge theory on pseudorepresentations. We also produce a $p$-ordinary variant of the moduli theory.

As far as the authors know, this is a novel development in that we can now uniformly define a universal moduli ring for $p$-adic Galois (pseudo)representations of weight $k$ and level $\Gamma_1(N)$ relatively prime to $p$, $\tilde R_{\Gamma_1(N)}$, such that we can reasonably conjecture that $\tilde R_{\Gamma_1(N)}$ is naturally isomorphic to a non-localized Hecke algebra, up to an obstruction of geometric origin discussed in \S\ref{sec: intro}. 

More to the point, for each choice of level $\Gamma_\Delta$ as in \S \ref{subsec: modular curves} and a (non-localized) Hecke algebra $\nlTwt{\Delta}{\cS}{k}$ determined by a set of primes $\cS \subset \cN$ and a weight $k \in \Z_{\geq 1}$ as in \S\ref{subsec: HeckeOps}, our goal is to formulate $\nlRwt{\Delta}{\cS}{k}$, a non-localized Galois (pseudo)representation moduli ring that is meant to correspond to $\nlTwt{\Delta}{\cS}{k}$.

\subsection{The $(\Delta,\cS)$ condition on Galois representations, local at primes $\ell \mid N$}

Here we set up the tame part of the Galois deformation condition, which is nothing other than the collection of the $\ell$-local tame conditions for each prime $\ell \mid N$. 

\begin{defn}
    \label{defn: tame level CH}
    Fix a (determinant) character $\delta_A : \GGG \to A^\times$. 
    Let 
    \[
    (\rho_A : \GGG \to E^\times, \underline{\upsilon}, \underline{u})
    \]
    be a triple of the data
    \begin{itemize}
        \item $\rho_A : \GGG \to E^\times$, a Cayley--Hamilton representation such that $\det \circ \rho_A = \delta_A$
        \item $\underline{\upsilon} = (\upsilon_{\ell})_{\ell \in \cN\setminus\cS} \in (A^\times)^{\times (\cN\setminus \cS)}$, an $\cN\setminus \cS$-tuple of elements of $A^\times$
        \item $\underline{u} = (u_{\ell})_{\ell \in \cS} \in (A^\times)^{\times\cS}$, an $\cS$-tuple of elements of $A^\times$. 
    \end{itemize}
    Say that the triple is $\underline{\upsilon}$-US (at $\cN\setminus \cS$) and level $\Gamma_\Delta$ at $\cS$ (with respect to $\underline{u}$), which we call \emph{tame level $(\Delta,\cS)$} for short, if
    \begin{enumerate}[label = (\roman*)]
        \item $\delta_A \vert_\Delta = 1$;
        \item for all $\ell \mid N$ the restrictions $\rho_A\vert_{G_\ell}$, paired with the respective datum $\upsilon_\ell$ or $u_\ell$, satisfy their respective local condition.
    \end{enumerate}
     More specifically, the triple $(\rho_A , \underline{\upsilon}, \underline{u})$ is said to have tame level $(\Delta,\cS)$ provided that 
    \begin{enumerate}[label = (\roman*)]
        \item $\delta_A\vert_\Delta = 1$, in the sense that the restriction of $\delta_A$ along $\prod_{\ell \mid N} I_\ell \to G_{\Q,Np}^{\ab}$ factors through the tamely ramified quotient map (of class field theory) $\prod_{\ell \mid N} I_\ell \rsurj (\Z/N\Z)^\times/\Delta$;
        \item 
        \begin{enumerate}
            \item for all $\ell \in \cN \setminus \cS$, $\rho_A\vert_{G_\ell}$ is $\upsilon_\ell$-unramified or Steinberg, as in Definition \ref{defn: US(ep)}; 
            \item for all $\ell \in \cS$, the pair $(\rho_A\vert_{G_\ell}, u_\ell)$ has level $\Gamma_1(\ell)$, as in Definition \ref{defn: level Gamma1 ell}.
        \end{enumerate}
    \end{enumerate}
Let $D_A: \GGG \to A$ be a pseudorepresentation with determinant $\delta_A$. Say that a triple $(D_A, \underline{\upsilon}, \underline{u})$ has \emph{tame level $(\Delta,\cS)$} if there exists a Cayley--Hamilton representation $\rho_A$ such that $D_A$ is its induced pseudorepresentation (that is, $D_A = \psi(\rho_A)$) and $(\rho_A, \underline{\upsilon}, \underline{u})$ has tame level $(\Delta,\cS)$ in the sense defined above. 

When $\Delta = \prod_{\ell \mid (N/Q)} \F_\ell^\times$ for some positive divisor $Q \mid N$ such that $\{\ell \mid Q\} \subset \cS$, we also refer to tame level $(\Delta,\cS)$ as $(\Gamma_1(Q) \cap \Gamma_0(N),\cS)$. 
\end{defn}

\subsection{Weight conditions at $p$}
\label{subsec: pseudo conditions at p}

This paper focuses on $\ell$-local aspects of $p$-adic Hecke algebras and $p$-adic deformations of Galois representations, where $\ell \neq p$. In this section, we set up the $p$-local conditions on Galois representations, and do so as briefly as possible because it is not our emphasis. We also mention the usual oddness condition at $\infty$.

The conditions at $p$ that we will consider are a crystalline weight $k$ condition and an ordinary condition. 
\begin{itemize}
    \item The $p$-local condition on Galois representations corresponding to modular forms of weight $k$ and trivial level at $p$ is well known to be \emph{crystalline with Hodge type $(0,k-1)$}. We will follow \cite{WE1} and \cite{AHTW2026} to construct a candidate for a crystalline pseudodeformation ring. There is a well known issue that, for $k > p-1$, $T_p \in \nlTwt{\Delta}{\cS}{k}$ may not lie in the subalgebra generated by Hecke operators away from $p$. For example, this phenomenon is discussed in detail in \cite[\S2.2.5]{bao2026}; it follows from properties of the $\theta$-operator on mod $p$ modular forms due to Katz \cite{katz1977}. Therefore, we add a scalar datum $a_p$ to our $p$-local pseudodeformation ring which is known to correspond to the $T_p$-eigenvalue: the trace of crystalline Frobenius on the filtered isocrystal associated to a crystalline (pseudo)representation of $G_p$.
    \item The $p$-local condition satisfied by the pair $(\rho_f, u_p)$, where $f$ is a $p$-ordinary modular form and $u_p$ is its $U_p$-eigenvalue, is that \emph{$\rho_f\vert_{G_p}$ has an unramified $1$-dimensional quotient on which $\Fr_p$ acts as $u_p$}. We formulate this condition on Cayley--Hamilton representations and on pseudorepresentations following the exact analogue of the $\ell$-local level $\Gamma_1(\ell)$ theory. This ordinary condition is original to this paper, though it is related to \cite{CS2019}. It generalizes the $p$-ordinary condition that was formulated under an additional ``$p$-distinguished'' assumption in \cite{WWE1}. 
\end{itemize}    

Here are the conditions. We use the notion of \textit{Fontaine--Laffaille with Hodge type $(0,k-1)$} over an Artinian $\Z_p$-algebra coefficient ring following \cite[\S2.4.1]{CHT2008}. Likewise, we use the notion of \textit{crystalline with Hodge type $(0,k-1)$} over an Artinian $\Q_p$-algebra coefficient ring following \cite[\S3]{kisin-pssdr}. Each of these has a notion of trace of the crystalline Frobenius; the crystalline Frobenius is linear because the crystals are over $\Z_p$ or $\Q_p$. 
\begin{defn}
    \label{defn: conditions at p}
    Let $V$ be a projective $A$-module of rank $2$ with an $A$-linear $G_p$-action by $\rho_A: G_p \to \Aut_A(V)$ with determinant $\delta_A : G_p \to A^\times$, and let $a_p,u_p \in A$. 
    
    \begin{itemize}
    \item For $1 \leq k \leq p-1$, we say that $V$ is \emph{Fontaine--Laffaille with $p$-adic Hodge type $(0,k-1)$} if, for all Artinian $\Z_p$-algebras $B$ and all $\Z_p$-algebra homomorphisms $\phi : A \to B$, $V \otimes_{A,\phi} B$ is a $B$-linear Fontaine--Laffaille representation with Hodge type $(0,k-1)$. 
    \item For $k \geq 1$, we say that $V[1/p]$ is \emph{crystalline with $p$-adic Hodge type $(0,k-1)$} if, for all Artinian $\Q_p$-algebras $B$ and all $\Q_p$-algebra homomorphisms $\phi : A[1/p] \to B$, $V \otimes_{A,\phi} B$ is a $B$-linear crystalline representation with Hodge type $(0,k-1)$. If, in addition, for all such $(B,\phi)$ the crystalline Frobenius trace on $V \otimes_{A,\phi} B$ is $\phi(a_p)$, we say that $a_p$ is the crystalline Frobenius trace of $V[1/p]$.

    \item We say that $(V, u_p)$ is \emph{ordinary with Frobenius eigenvalue $u_p$} if there exists a faithfully flat $\Z_p$-algebra homomorphism $\phi : A \to A'$ such that $V_{A'} = V \otimes_{A,\phi} A'$ is $A'$-free and the $G_p$-action $\rho_A$ on $V_{A'}$ has the form 
    \[
    \rho_A \cong \ttmat{\delta_A \cdot \nu(u_p)^{-1}}{*}{0}{\nu(u_p)}. 
    \]
    \end{itemize}
\end{defn}

We want to show that the above conditions are Zariski-closed. 
\begin{lemma}
    \label{lem: crystalline locus}
    Let $V$ be as in Definition \ref{defn: conditions at p}. There is a maximal $\Z_p$-flat quotient $A^\mathrm{cr}_k$ of $A$ among all quotient rings $A \rsurj A'$ of $A$ such that $V \otimes_A A'$ is crystalline with $p$-adic Hodge type $(0,k-1)$. 
\end{lemma}

\begin{proof}
    Presume that $V$ has constant residual pseudorepresentation $\Db$; due to the decomposition $\PsR \cong \coprod_\Db \Spf R_\Db$ mentioned in Definition \ref{defn: background on PsR and CH}, the general case follows by localization to each $\Db$. 
    
    The existence of a maximal quotient $A^\mathrm{cr}_k$ of $A$ (such that $V \otimes_A A^\mathrm{cr}_k[1/p]$ is crystalline of Hodge type $(0,k-1)$) follows from the construction of $Y^{\mathbf{v},\tau}$ in \cite[Proof of Cor.\ 3.3.8]{AHTW2026} (less general cases include \cite[Thm.\ 6.4]{WE1} and \cite[Cors.\ 2.6.2, 2.7.7]{kisin-pssdr}; in the latter, $A$ must be local): using the notation of \cite{AHTW2026}, we may take $A^\mathrm{cr}_k$ to be the image of $A$ in 
    \[
    A[1/p] \otimes_{\cO(\Rep_\Db^{\mathrm{cr},[0,k-1]})[1/p]} \left(e' \cdot \cO(\Rep_\Db^{\mathrm{cr},[0,k-1]})[1/p]\right).
    \]
    (Here $e'$ is an idempotent cutting out the condition that the Hodge type is $(0,k-1)$, as in \cite{AHTW2026}.) 
\end{proof}

When the Hodge--Tate weights are in the Fontaine--Laffaille range, which occurs when $k$ satisfies $1 \leq k \leq p-1$, there is a better version of $A_k^\mathrm{cr}$ available. Fontaine--Laffaille theory may be used to make sense of the crystalline with Hodge type $(0,k-1)$ condition for an action of $G_p$ on any  rank-$2$ $A$-module for any $A$, allowing us to construct a version of $A_k^\mathrm{cr}$ that cuts out this condition. This is standard; see e.g.\ \cite[\S2.4.1]{CHT2008}. 

\begin{lemma}
    \label{lem: F-L locus}
    Let $V$ be as in Definition \ref{defn: conditions at p}. There is a maximal quotient $A^\mathrm{FL}_k$ of $A$ among all quotient rings $A \rsurj A'$ of $A$ such that $V \otimes_A A'$ is Fontaine--Laffaille with $p$-adic Hodge type $(0,k-1)$ in the sense of \cite[\S2.4.1]{CHT2008}. 
\end{lemma}

\begin{proof}
    The argument of \cite[\S2.4.1]{CHT2008} applies to the case where $A$ is local. To address the case of general $A$, first we may presume that the residual pseudorepresentation on $A$ is constant, and call it $\Db : G_p \to \F$. In the case where $k=1$, the crystalline of type $(0,0)$ condition is the same as the unramified condition, for which the existence of $A^\mathrm{FL}_1$ is standard. For $2 \leq k \leq p-1$, the Fontaine--Laffaille condition implies that $\Db = \psi(\bar\rho)$ is either irreducible ($\bar\rho$ is irreducible) or else arises from a sum of distinct characters, $\bar\rho \simeq \bar\chi_1 \oplus \bar\chi_2$; indeed, the Fontaine--Laffaille condition implies that one of the $\bar\chi_i$ is ramified and the other is not. Therefore, by \cite[Prop.\ 2.24]{WE1}, $\Rep_\Db$ is presented as a quotient stack of an affine scheme of adapted representations $\Rep_\Db^\mathrm{Ad}$ over $\Spec R_\Db$ by a torus $\bG_m^{\times 2}$. Because the representation on $V$ arises from base change along a map $\Spf A \to \Rep_\Db$, it will suffice to address the universal case $\Rep_\Db$. By \cite[Thm.\ 1.6]{AHR2025}, closed loci of $\Rep_\Db$ are the same as $\bG_m^{\times 2}$-equivariant closed loci of the local ring of $\Rep_\Db^\mathrm{Ad}$ at the point corresponding to the semi-simple representation $\bar\rho$. Thus we may apply the results of \cite[\S2.4.1]{CHT2008} to this ring, completing the proof. 
\end{proof}

Next we construct the universal Cayley--Hamilton algebra corresponding to each of the two options for a weight $k$ $p$-local condition: Fontaine--Laffaille with Hodge type $(0,k-1)$ for $1 \leq k \leq p-1$, or crystalline with Hodge type $(0,k-1)$ over $\Q_p$ for $k \geq 1$.

In the Fontaine--Laffaille case, localizing at a residual pseudorepresentation $\Db$, either $\Db$ is distinguished (i.e.\ $\Db = \psi(\bar\rho)$ for a semi-simple $\bar\rho : G_p \to \GL_2(\oF_p)$ that is not scalar) or the Hodge type is $(0,0)$ and the deformation condition is the unramified condition. In the distinguished case, the universal Cayley--Hamilton algebra $E_k^\mathrm{FL}$ is a GMA, and thus is determined by the Zariski-closed Fontaine--Laffaille type $(0,k-1)$ locus constructed in the proof of Lemma \ref{lem: F-L locus}. In the unramified case, the construction of $E_1^\mathrm{FL}$ is straightforward.

For the crystalline case, we bootstrap from Lemma \ref{lem: crystalline locus}, using the fact that $\Rep_\Db$ (the $R_\Db$-algebraization of the stack sending $W(\F)$-algebras $A$ to the groupoid of Azumaya-$A$-algebra-valued representations of $G_p$ with constant residual pseudorepresentation $\Db$) may be taken to be the moduli of Azumaya-$A$-algebra-valued Cayley--Hamilton representations of $E_\Db$ \cite[\S2.1]{WE1}. We can pass back from the closed locus of $\Rep_\Db[1/p]$ cut out by $e' \cdot \cO(\Rep_\Db^{\mathrm{cr},[0,k-1]})[1/p]$ to the maximal Cayley--Hamilton quotient of $E_\Db[1/p]$ through which those representations factor. We denote this quotient by $E_\Db[1/p] \rsurj E^\mathrm{cr}_k[1/p]$ (temporarily defining $E^\mathrm{cr}_k[1/p]$ before defining $E^\mathrm{cr}_k$); next, let $E^\mathrm{cr}_{\Db,k}$ be the image of $E_\Db$ in $E^\mathrm{cr}_{\Db,k}[1/p]$. Let $R_{\Db,k}^\mathrm{cr}$ denote the image of the composite $R_\Db \to E_\Db \to E^\mathrm{cr}_{\Db,k}$. Then $E_{\Db,k}^\mathrm{cr}$ is naturally a Cayley--Hamilton $R_{\Db,k}^\mathrm{cr}$-algebra. 

Next, we add the data of the crystalline Frobenius trace. Let $\bar\rho : G_p \to \GL_2(\F)$ be semi-simple such that $\psi(\bar\rho) = \Db$, and let $R_{\bar\rho,k}^{\square,\mathrm{cr}}$ be its framed crystalline deformation ring. From \cite[Lem.\ 2.3.15]{bao2026}, which relies on \cite[Cor.\ 2.11]{CEGGPS2018} but uses notation more like ours, the crystalline Frobenius trace of the universal isocrystal over $R_{\bar\rho,k}^{\square,\mathrm{cr}}[1/p]$, denoted $a_p \in R_{\bar\rho,k}^{\square,\mathrm{cr}}[1/p]$, lies in the normalization of $R_{\bar\rho,k}^{\square,\mathrm{cr}}$ within $R_{\bar\rho,k}^{\square,\mathrm{cr}}[1/p]$. Thus $R_{\bar\rho,k}^{\square,\mathrm{cr}}[a_p]$ is a finite $R_{\bar\rho,k}^{\square,\mathrm{cr}}$-algebra. 

Invariants of the natural adjoint action of $\GL_2$ on $R_{\bar\rho,k}^{\square,\mathrm{cr}}$ are the next consideration. It follows from \cite[Thm.\ 2.20]{WE1} that $R_{\Db,k}^\mathrm{cr} \to (R_{\bar\rho,k}^{\square,\mathrm{cr}})^{\GL_2}$ is injective and finite and $R_{\Db,k}^\mathrm{cr}[1/p] \to (R_{\bar\rho,k}^{\square,\mathrm{cr}}[1/p])^{\GL_2}$ is an isomorphism. (The injectivity follows from the fact that $R_{\Db,k}^\mathrm{cr}$ is $\Z_p$-flat by definition, while by \cite{WE1} the kernel of this map is $\Z_p$-torsion.) Clearly $a_p$ is adjoint-invariant, i.e.\ $a_p \in (R_{\bar\rho,k}^{\square,\mathrm{cr}}[1/p])^{\GL_2}$. Therefore, due to the fact (which may readily be deduced from the content of, for example, \cite{alper2014}) that integrality of a ring homomorphism is preserved by taking invariants under the action of a reductive group, $(R_{\bar\rho,k}^{\square,\mathrm{cr}})^{\GL_2}[a_p]$ is a finite $(R_{\bar\rho,k}^{\square,\mathrm{cr}})^{\GL_2}$-algebra. Putting the above together, the composite homomorphism
\[
R_{\Db,k}^\mathrm{cr} \rinj (R_{\bar\rho,k}^{\square,\mathrm{cr}})^{\GL_2} \rinj (R_{\bar\rho,k}^{\square,\mathrm{cr}})^{\GL_2}[a_p] 
\]
is finite because its factors are finite; in particular, $a_p$ is $R_{\Db,k}^\mathrm{cr}$-integral. We let $R_{\Db,k}^\mathrm{cr}[a_p]$ denote the $R_{\Db,k}^\mathrm{cr}$-subalgebra of $(R_{\bar\rho,k}^{\square,\mathrm{cr}})^{\GL_2}[1/p]$ generated by $a_p$. 

Let $E_{\Db,k}^\mathrm{cr}[a_p]$ denote the natural image of $E_{\Db,k}^\mathrm{cr} \otimes_{R_{\Db,k}^\mathrm{cr}} R_{\Db,k}^\mathrm{cr}[a_p]$ in $E_{\Db,k}^\mathrm{cr}[1/p]$, which is a Cayley--Hamilton $R_{\Db,k}^\mathrm{cr}[a_p]$-algebra. Thus, $(E_{\Db,k}^\mathrm{cr}[a_p], R_{\Db,k}^\mathrm{cr}[a_p])$ is a Cayley--Hamilton subalgebra of $(E_{\Db,k}^\mathrm{cr}[1/p], R_{\Db,k}^\mathrm{cr}[1/p])$. 

We use the same notation, adding a tilde and dropping the subscript $\Db$ (e.g.\ $E_{\Db,k}^\mathrm{cr} \rightsquigarrow \tilde E_k^\mathrm{cr}$) to denote the product over all $\Db$ of such objects (this is no restriction, due to the decomposition $\PsR \cong \coprod_\Db \Spf R_\Db$ mentioned in \S\ref{subsec: pseudo setup}). In addition, we write $\tilde a_p$ for the universal crystalline Frobenius trace. For example, the universal crystalline Cayley--Hamilton representation with crystalline Frobenius trace is denoted by $(\tilde \rho_k^\mathrm{cr}[\tilde a_p] : G_p \to (\tilde E_k^\mathrm{cr}[\tilde a_p])^\times, D_{\tilde E_k^\mathrm{cr}[\tilde a_p]} : \tilde E_k^\mathrm{cr}[\tilde a_p] \to \tilde R_k^\mathrm{cr}[\tilde a_p])$. 

In the Fontaine--Laffaille range $1 \leq k \leq p-1$, $\tilde a_p$ may be taken to be an element of $\tilde R_k^\mathrm{FL}$ because, in this range, the isocrystal admits a model with coefficients in $\tilde R_k^\mathrm{FL}$. 

Now we can define our $p$-local conditions on Cayley--Hamilton representations of $G_p$. The weight $k$ condition depends on the construction of $\tilde E_k^\mathrm{cr}[\tilde a_p]$ or $\tilde E_k^\mathrm{FL}$, while the $p$-ordinary condition is a mild adaptation of the $\ell$-local level $\Gamma_1(\ell)$ condition of Definition \ref{defn: level Gamma1 ell} to a $p$-local formulation. 

\begin{defn}
    \label{defn: CH conditions at p}
    Let $a_p, u_p \in A$. 
    \begin{itemize}
        \item We say that a Cayley--Hamilton representation $(\rho : G_p \to E^\times, A, D_E)$ is \emph{Fontaine--Laffaille with Hodge type $(0,k-1)$} if $1 \leq k \leq p-1$ and the induced map from the universal Cayley--Hamilton algebra, $(\tilde E,\tilde R)  \to (E,A)$, factors through $\beta : (\tilde E^\mathrm{FL}_k, \tilde R^\mathrm{FL}_k) \to (E,A)$. In this case, we say that \emph{$a_p$ is the crystalline Frobenius trace} of $\rho$ if $\beta(\tilde a_p) = a_p$. We also say that the pair $((\rho,A,D_E), a_p)$ is \textit{Fontaine--Laffaille with Hodge type $(0,k-1)$ and crystalline Frobenius trace $a_p$} if both of the above conditions are satisfied.
        
        \item We say that a Cayley--Hamilton representation $(\rho : G_p \to E^\times, A, D_E)$ is \emph{crystalline with Hodge type $(0,k-1)$} if the induced map from the universal Cayley--Hamilton algebra $(\tilde E,\tilde R) \to (E,A)$ factors through $(\tilde E^\mathrm{cr}_k,\tilde R^\mathrm{cr}_k) \to (E,A)$. In this case, we say that \emph{$a_p$ is the crystalline Frobenius trace} of $\rho$ if the map of Cayley--Hamilton algebras $(\tilde E^\mathrm{cr}_k[(\tilde a_p)^\mathrm{free}],\tilde R^\mathrm{cr}_k[(\tilde a_p)^\mathrm{free}]) \to (E,A)$ sending the free polynomial variable $(\tilde a_p)^\mathrm{free}$ to $a_p$ factors through the universal crystalline Cayley--Hamilton representation of Hodge type $(0,k-1)$ with crystalline Frobenius trace $(\tilde E_k^\mathrm{cr}[\tilde a_p], \tilde R_k^\mathrm{cr}[\tilde a_p]) \to (E,A)$. 

        We also say that the pair $((\rho,A, D_E), a_p)$ is \textit{crystalline with Hodge type $(0,k-1)$ and crystalline Frobenius trace $a_p$} if both of the above conditions are satisfied.

        \item We say that a Cayley--Hamilton representation $(\rho : G_p \to E^\times, A, D_E)$ of determinant $\delta$ is \emph{ordinary with Frobenius eigenvalue $u_p$} provided that $u_p$ is a $\Fr_p$-eigenvalue of $\rho$, meaning that 
        \[
        \psi(\rho) = \psi(\delta \cdot \nu(u_p)^{-1} \oplus \nu(u_p)),
        \]
        and provided that also 
        \[
        \big(\rho(\sigma) - (\delta \cdot \nu(u_p)^{-1})(\sigma)\big)\cdot \big(\rho(\tau) - \nu(u_p)(\tau)\big) = 0 \qquad \text{for all } (\sigma, \tau) \in G_p \times G_p.
        \]
    \end{itemize}
\end{defn}

\begin{defn}
    Let $D : G_p \to A$ be a pseudorepresentation. Let $a_p, u_p \in A$.  
    \begin{itemize}
        \item We say $D$ is \emph{crystalline (resp.\ Fontaine--Laffaille) of Hodge type $(0,k-1)$} if there exists a Cayley--Hamilton representation $(\rho : G_p \to E^\times, A, D_E)$ such that $D = D_E \circ \rho$ and $\rho$ is crystalline (resp.\ Fontaine--Laffaille) of Hodge type $(0,k-1)$ in the sense of Definition \ref{defn: CH conditions at p}. If, in addition, such a $\rho$ exists such that $a_p$ is a crystalline Frobenius trace in the sense of Definition \ref{defn: CH conditions at p}, then we say that \emph{$a_p$ is a crystalline Frobenius trace of $D$}. 
        \item We say the pair $(D,u_p)$ is \emph{ordinary} or 
        is \emph{ordinary with Frobenius eigenvalue $u_p$} if $u_p \in A^\times$ and there exists a Cayley--Hamilton representation $(\rho : G_p \to E^\times, A, D_E)$ such that $D = D_E \circ \rho$ and such that $(\rho,u_p)$ is ordinary according to Definition \ref{defn: CH conditions at p}. 
    \end{itemize}
\end{defn}

\begin{prop}
    Let $k \geq 1$. There exist the following universal objects. The Fontaine--Laffaille case applies to weights $k$ such that $k \leq p-1$. 
    \begin{enumerate}[label=(\roman*)]
        \item There exists a universal Cayley--Hamilton representation of $G_p$
    \[
    (\tilde \rho_{k}^\mathrm{cr} : G_p \to (\tilde E_{k}^\mathrm{cr})^\times, \tilde R_{k}^\mathrm{cr}, D_{\tilde E_{k}^\mathrm{cr}}) \quad \left(\text{resp.\ } 
    (\tilde \rho_{k}^\mathrm{FL} : G_p \to (\tilde E_{k}^\mathrm{FL})^\times, \tilde R_{k}^\mathrm{FL}, D_{\tilde E_{k}^\mathrm{FL}})\right)
    \]
    for the condition ``crystalline with Hodge type $(0,k-1)$'' (resp.\ ``Fontaine--Laffaille with Hodge type $(0,k-1)$''). 
    \item There exists a universal object among pairs $((\rho,D_E),a_p)$, consisting of a Cayley--Hamilton representation of $G_p$ and a scalar $a_p$, that are crystalline (resp.\ Fontaine--Laffaille) of Hodge type $(0,k-1)$ with crystalline Frobenius trace $a_p$, namely, the pair consisting of the extension of scalars of the universal data of (i) along $- \otimes_{\tilde R_k^\mathrm{cr}} \tilde R_k^\mathrm{cr}[\tilde a_p]$. That is, 
    \[
    \left((\tilde \rho_k^\mathrm{cr}[\tilde a_p] = \tilde \rho_{k}^\mathrm{cr} \otimes_{\tilde R_k^\mathrm{cr}} \tilde R_k^\mathrm{cr}[\tilde a_p]: G_p \to (\tilde E_k^\mathrm{cr}[\tilde a_p])^\times, \tilde R_{k}^\mathrm{cr}[\tilde a_p], D_{\tilde E_{k}^\mathrm{cr}[\tilde a_p]}),\ \tilde a_p \right),
    \]
    (resp.\ with $\mathrm{FL}$ replacing $\mathrm{cr}$ and $\tilde R_k^\mathrm{FL}[\tilde a_p] = \tilde R_k^\mathrm{FL}$). 
    \item Likewise, there exists a universal pair, a universal Cayley--Hamilton representation of $G_p$ and a scalar, 
    \[
    \left((\tilde \rho_\ord : G_p \to \tilde E_\ord^\times, \tilde R_\ord, D_{\tilde E_\ord}), \tilde u_\ord \right)
    \]
    for the ordinary condition. 
    \end{enumerate}
\end{prop}

\begin{proof}
    Cases (i) and (ii) follow from the construction of $\tilde E^\mathrm{cr}_k$ (resp.\ $\tilde E_k^\mathrm{FL}$) and $(\tilde E^\mathrm{cr}_k[\tilde a_p], \tilde a_p)$ done before Definition \ref{defn: CH conditions at p}. The ordinary construction is made by taking the Cayley--Hamilton quotient of $\tilde E \otimes_{\tilde R} \tilde R\lb \tilde u_\ord\rb$ by the relations expressed in the third bullet point of Definition \ref{defn: CH conditions at p}, in exactly the same way as in the $\ell$-local case of Proposition \ref{prop: univ obj Gamma1}. 
\end{proof}

\subsection{Formulation of global pseudodeformation conditions}
\label{subsec:global pseudodeformation}

A global deformation condition $\cC$ on $p$-adic representations of $G_\Q$ is a system of local conditions $\cC_\ell$ indexed by the places of $\Q$, where the tamely ramified conditions at primes dividing $N$ have been discussed in \S\ref{subsec: Gamma1 pseudodef} and \S\ref{subsec: comparison R side}, the conditions at $p$ have been discussed in \S\ref{subsec: pseudo conditions at p}, the condition at $\infty$ is oddness, and the condition is ``unramified'' at all other places. We quickly dispense with the unramified condition by working with representations of $\GGG$.

The condition that we will work with in our application is the tame level $(\Delta,\cS)$ condition at places supporting $N$ (Definition \ref{defn: tame level CH}) and the weight $k \in \Z_{\geq 1}$ or ordinary condition at $p$ (Definition \ref{defn: CH conditions at p}), and the odd condition at $\infty$, which as a system we denote by
\[
\cC_k = (\Delta,\cS, k) \quad \text{ or } \quad 
\cC_\ord = (\Delta,\cS, \ord). 
\]
But because it is no harder, we formulate this for a generic condition $\cC$ for which there is an extra datum $u_\ell$ for places $\ell \mid Np\infty$, as follows. Note that the datum $u_\ell$ may be trivial for certain primes $\ell$, such as $\ell = \infty$, and $u_\ell$ may stand in for the scalar $a_p$ when $\ell = p$. In a trivial case, we let $u_\ell =1$, and the condition on $u_\ell$ is $u_\ell=1$.

\begin{defn}
    \label{defn: generic global CH cond}
    A pair
    \[
    (\rho_A : \GGG \to E^\times, \underline{u}_A), 
    \]
    where $\rho_A$ is a Cayley--Hamilton representation with scalar ring $A$ and $\underline{u}_A = (u_{A,\ell})_{\ell \mid Np\infty}$ where $u_{A,\ell} \in A$, is said to satisfy condition $\cC$ if, for all $\ell \mid Np\infty$, the pair $(\rho_A\vert_{G_\ell}, u_{A,\ell})$ satisfies condition $\cC_\ell$. 
\end{defn}

We warn the reader that when we formulate $\cC$ for pseudorepresentations, one possible na\"{i}ve analogue of Definition \ref{defn: generic global CH cond} is \emph{not correct}. Instead, as discussed in \S\ref{subsec: intro pseudodef}, the correct formulation is to ask for a global Cayley--Hamilton representation inducing $D$ that satisfies $\cC$. Our addition to the past formulations such as in \cite{WWE5} is the data of extra $\Fr_\ell$-eigenvalues (or related data) at some subset of the places supporting $Np\infty$. 

\begin{defn}
    \label{defn: ps generic global cond}
    Say that a pair $(D_A : \GGG \to A, \underline{u}_A)$, where $\underline{u}_A = (u_{A,\ell})_{\ell \mid Np\infty}$ and $u_{A,\ell} \in A$, satisfies condition $\cC$ if there exists a Cayley--Hamilton representation $\rho_A : \GGG \to E^\times$ with scalar ring $A$ such that $D_A = \psi(\rho_A)$ and $(\rho_A, \underline{u}_A)$ satisfies condition $\cC$ in the sense of Definition \ref{defn: generic global CH cond}. 
\end{defn}

\begin{rem}
It is straightforward to produce examples of representations $\rho : \GGG \to \GL_2(\Q_p)$ and $u_\ell \in \Q_p$ for $\ell \mid Np\infty$ such that $(\rho, (u_\ell)_{\ell\mid Np\infty})$ fails $\cC$ but nonetheless $\cC_\ell$ is satisfied by the pseudorepresentations $(\psi(\rho)\vert_\ell: G_\ell \to \Q_p, u_\ell)$ for all $\ell \mid Np\infty$. For instance, let $\rho$ be absolutely irreducible and such that
\[
\rho\vert_{G_p} \simeq \ttmat{\kappa}{0}{*}{1}
\]
for some $\ast$ determining a non-trivial extension class. Then the $p$-local pseudorepresentation $\psi(\rho)\vert_{G_p} = \psi(\rho\vert_{G_p})$ satisfies the conditions ``crystalline of Hodge type $(0,1)$'' and ``ordinary with $u_p = 1$'', but $\rho\vert_{G_p}$ satisfies neither of these two conditions. For a concrete example, see e.g.\ \cite[Ex.\ 3.3.14]{AHTW2026}. 
\end{rem}

\subsection{Global universal Cayley--Hamilton representations and pseudorepresentations satisfying a condition}

The main result in this general setting is the construction of universal objects---a universal Cayley--Hamilton representation and accompanying pseudorepresentation satisfying $\cC$---expressed in terms of the $\ell$-local universal objects satisfying $\cC_\ell$ for each $\ell \mid Np\infty$.

\begin{prop}
    \label{prop: universal global CH}
    Let $\cC$ be a condition on Cayley--Hamilton representations of $\GGG$, as in Definition \ref{defn: generic global CH cond}. Assume that, for each $\ell \mid Np\infty$, there exists a universal Cayley--Hamilton representation satisfying condition $\cC_\ell$, denoted 
    \[
    \left((\tilde \rho_{\cC_\ell}^\ell : G_\ell \to \tilde E_{\cC_\ell}^\times, \tilde R_{\cC_\ell}^\ell, D_{\cC_\ell}^\ell : \tilde E_{\cC_\ell} \to \tilde R_{\cC_\ell}^\ell), u_{\cC_\ell}^\ell
    \right). 
    \]
    Then there exists a \emph{universal Cayley--Hamilton representation of $\GGG$ satisfying $\cC$}, denoted 
    \[
    \left((\tilde \rho_\cC : \GGG \to \tilde E_\cC^\times, \tilde R_\cC, D_\cC : \tilde E_\cC \to \tilde R_\cC), \underline{u}_\cC
    \right),
    \]
    where $\underline{u}_\cC=(u_{\cC,\ell})_{\ell \mid Np\infty}$ and $u_{\cC,\ell} \in \tilde R_\cC$ for all $\ell \mid Np\infty$. This data is universal in the sense that, for every pair $((\rho_A, E_A, D_A), (u_{A,\ell})_{\ell\mid Np\infty})$, there exists a unique morphism of Cayley--Hamilton algebras
    \[
    \phi : (\tilde E_\cC, \tilde R_\cC) \to (E_A,A), \quad \text{such that }\quad u_{\cC,\ell} \mapsto u_{A,\ell} \text{ for each } \ell \mid Np\infty
    \]
    and such that 
    \[
    \phi \circ \tilde \rho_\cC = \rho_A
    \]
    if and only if $(\rho_A, (u_{A,\ell})_{\ell \mid Np\infty})$ satisfies condition $\cC$. 
    
    Letting $\tilde D_\cC := D_{\tilde E_\cC} \circ \tilde \rho_\cC$, the pair $(\tilde D_\cC: \GGG \to \tilde R_\cC, (u_{\cC,\ell})_{\ell \mid Np\infty})$ is a \emph{universal pseudorepresentation satisfying $\cC$}, in the sense that, for every pair $(D_A : \GGG \to A, (u_{A,\ell})_{\ell \mid Np\infty})$, there exists a unique homomorphism
    \[
    \phi' : \tilde R_\cC \to A \quad \text{ such that } \quad u_{\cC,\ell} \mapsto u_{A,\ell} \text{ for each } \ell \mid Np\infty
    \]
    and such that 
    \[
    \phi' \circ \tilde D_\cC = D_A
    \]
    if and only if $(D_A, (u_{A,\ell})_{\ell \mid Np\infty})$ satisfies condition $\cC$. 
\end{prop}

As in previous similar local results such as Proposition \ref{prop: univ obj Gamma1}, there is also a universal object over a fixed residual pseudorepresentation $\Db : \GGG \to \F$. 

\begin{proof}
    The proof follows the analogous proof in the local case, e.g.\ Proposition \ref{prop: univ obj Gamma1}. We omit the proof of universality in this case, but to make this case clear, we construct $\tilde E_\cC$.

    We produce $\tilde E_\cC$ as the following pushout in the category of Cayley--Hamilton algebras. Let $(\tilde \rho: \GGG \to \tilde E^\times, \tilde R, D_{\tilde E}: \tilde E \to \tilde R)$ denote the universal Cayley--Hamilton representation of $\GGG$. Take the base change by the change of scalar ring, adjoining polynomial variables $\underline{u} = (u_\ell)_{\ell \mid Np\infty}$ to $\tilde R$, to get a Cayley--Hamilton algebra $(\tilde E[\underline{u}], \tilde R[\underline{u}])$. Then $(\tilde E_\cC, \tilde R_\cC)$ is the Cayley--Hamilton quotient (in the sense of \S\ref{subsec: pseudo setup}) of $(\tilde E[\underline{u}], \tilde R[\underline{u}])$ by the following relations. Here $(\tilde E^\ell, \tilde R^\ell)$ is the Cayley--Hamilton algebra of the universal Cayley--Hamilton representation of $G_\ell$, which admits a map of Cayley--Hamilton algebras $(\tilde E^\ell, \tilde R^\ell) \to (\tilde E, \tilde R)$ by restriction along $G_\ell \to \GGG$ of the universal Cayley--Hamilton representation of $\GGG$. 
    \begin{itemize}
        \item Let $J_{\cC_\ell}^\ell$ denote the kernel of $\tilde E^\ell[u^\ell] \rsurj \tilde E_{\cC_\ell}^\ell, u^\ell \mapsto u^\ell_{\cC_\ell}$. In cases with a trivial scalar datum, each scalar is $1$. 
        \item Then $\tilde E_\cC$ is the Cayley--Hamilton quotient (Definition \ref{defn: background on PsR and CH}) of $\tilde E[\underline{u}]$ by the union over $\ell \mid Np\infty$ of the images of the $J_{\cC_\ell}^\ell$ under the natural maps 
        \[
        \tilde E^\ell[u^\ell]  \to \tilde E[\underline{u}], \qquad u^\ell \mapsto u_\ell.
        \]
        Let $\tilde R_\cC$ be the scalar ring of $\tilde E_\cC$.  \qedhere 
    \end{itemize}
\end{proof}

\begin{rem}
    When localized at an absolutely irreducible pseudorepresentation $\Db$, the resulting pseudodeformation ring $R_{\cC,\Db}$ is a universal deformation ring for condition $\cC$. In this case, $E_{\cC,\Db} \cong M_2(R_{\cC,\Db})$. 
\end{rem}

\subsection{Universal Galois objects with weight and tame level conditions}

Now we will use Proposition \ref{prop: universal global CH} to produce, in a uniform fashion, deformation rings that can be reasonably expected to correspond to the weight $k$ Hecke algebras, even the non-localized Hecke algebras $\nlTwt{\Delta}{\cS}{k}$ of \S\ref{subsec: HeckeOps}. We also set up $p$-ordinary Galois objects even though we do not discuss $p$-ordinary Hecke algebras here. 

Recall from \S\ref{subsec: HeckeOps} that $\cS \subset \cN$ is the set of primes for which $U_\ell$ is the Hecke operator at $\ell$, $\cN \setminus \cS$ is the set of primes for which $\mathbf{w}_\ell$ is the Hecke operator at $\ell$. Following our convention in Definition \ref{defn: tame level CH}, we use $u_\ell$ to denote the local datum at $\ell \in \cS \cup\{p,\infty\}$ (letting $u_\ell=1$ denote a trivial datum), the collection of which is $\underline{u} = (u_\ell)_{\ell \in \cS \cup\{p,\infty\}}$; and we use $\upsilon_\ell$ to denote the local datum for $\ell \in \cN\setminus \cS$, the collection of which is $\underline{\upsilon} = (\upsilon_\ell)_{\ell \in \cN\setminus\cS}$. 

\begin{defn}
    \label{defn: global modular CH condition}
    Let $(\rho : \GGG \to E^\times, \underline{u}, \underline{\upsilon})$ be a triple consisting of a Cayley--Hamilton representation with scalar ring $A$ and the tuples of scalars $\underline{u} = (u_\ell)_{\ell \mid \cS p \infty}$ and $\underline{\upsilon} = (\upsilon_\ell)_{\ell \mid \cN\setminus\cS}$ where $u_\ell, \upsilon_\ell \in A$. 
    Here are the conditions $\cC = \cC(\Delta,\cS,\star)$, where $\star \in \Z_{\geq 1} \cup \{\ord\}$. They are determined by $\ell$-local conditions at each of the places $\ell  \mid Np\infty$, $\cC_\ell(\Delta,\cS,\star)$, as follows.
        \begin{itemize}
            \item The tame level $(\Delta,\cS)$ condition of Definition \ref{defn: tame level CH}, which applies to the following collection of pairs: for $\ell \in \cN$, the pairs $(\rho\vert_{G_\ell}, u_\ell)_{\ell \in \cS}$ and $(\rho\vert_{G_\ell},\upsilon_\ell)_{\ell \in \cN\setminus \cS}$. This includes the condition that $\det \rho\vert_\Delta = 1$. 
            \item $\ell = p$, in the weight $k$ case $\star = k \in \Z$, $1 \leq k \leq  p-1$: we apply the Fontaine--Laffaille of Hodge type $(0,k-1)$ with crystalline Frobenius trace condition, as in Definition \ref{defn: CH conditions at p}, to the pair $(\rho\vert_{G_p}, u_p)$. (We also denote this $u_p$ by $a_p$.)
            \item $\ell = p$, in the weight $k$ case $\star = k \in \Z$, $k > p-1$: we apply the crystalline of Hodge type $(0,k-1)$ and crystalline Frobenius trace condition, as in Definition \ref{defn: CH conditions at p}, to the pair $(\rho\vert_{_p}, u_p)$. (We also denote this $u_p$ by $a_p$.) 
            \item $\ell = p$, in the ordinary case $\star = \ord$: we apply the ordinary condition on $(\rho\vert_{G_p}, u_p)$ as in Definition \ref{defn: CH conditions at p}. There is a non-trivial extra datum $u_p \in A^\times$. 
            \item $\ell = \infty$: the condition is oddness, $\det\rho(c) = -1$ for a complex conjugation element $c \in \GGG$. The extra datum $u_\infty$ is trivial.  
        \end{itemize}
\end{defn}

As a result of Proposition \ref{prop: universal global CH}, along with the content of \S\S\ref{subsec: universal objects local}--\ref{subsec: local def compare U and W} and \S\ref{subsec: pseudo conditions at p} that all of these local conditions have a universal Cayley--Hamilton algebra, we deduce the existence of universal deformation rings that are candidates for comparison with Hecke algebras. 

\begin{cor}
    \label{cor: concrete univ Galois objects}
    Let $\star \in \Z_{\geq 1} \cup \{\ord\}$ and let condition $\cC = \cC(\Delta,\cS,\star)$ be as in Definition \ref{defn: global modular CH condition}. There exists a universal Cayley--Hamilton representation of $\GGG$ with property $\cC$, 
    \[
    \left((\tilde \rho_\cC : \GGG \to \tilde E_\cC^\times, \tilde R_\cC, D_{\tilde E_\cC}), \underline{u}_\cC \right). 
    \]
    Likewise, there exists a universal pseudorepresentation of $\GGG$ with property $\cC$, 
    \[
    (\tilde D_\cC : \GGG \to \tilde R_\cC, \underline{u}_\cC)
    \] 
    which arises as $\tilde D_\cC = D_{\tilde E_\cC} \circ \tilde \rho_\cC$. The universal properties of these objects are prescribed in Proposition \ref{prop: universal global CH}. 
\end{cor}

\begin{rem}
    \label{rem: moduli stack}
    In this paper, we focus on the pseudodeformation ring $\tilde R_\cC$ and its comparison with Hecke algebras. However, our constructions are sufficient to construct a moduli space of representations with condition $\cC$: this is simply the moduli space of Cayley--Hamilton representations of $\tilde E_\cC$, as per \cite[Thm.\ 3.8]{WE1}. 
\end{rem}

These objects have straightforward functoriality with respect to change of $\Delta$. Recalling that $\Delta$ is a subgroup of $(\Z/N\Z)^\times$, let 
\[
\tilde \Lambda_\Delta := \Z_p\lb (\Z/N\Z)^\times/\Delta\rb \cong \Z_p [(\Z/N\Z)^\times/\Delta].
\]
\begin{lemma}
    \label{lem: change of Delta}
    Adopt the setting of Definition \ref{defn: global modular CH condition}. There is a natural homomorphism $\tilde \Lambda_\Delta \to \nlRwt{\Delta}{\cS}{\star}$ corresponding to the restriction of ${\det}_{\tilde D_{\Delta,\cS,\star}} : G_{\Q,Np}^{\ab} \to \nlRwt{\Delta}{\cS}{\star}^\times$ along $\prod_{\ell \mid N} I_\ell \to G_{\Q,Np}^{\ab}$ and the tame abelian inertia quotient maps $I_\ell \rsurj \F_\ell^\times$. Given a subgroup $\Delta' \subset \Delta$ and the resulting surjection $\tilde \Lambda_{\Delta'} \rsurj \tilde \Lambda_\Delta$, there is a natural isomorphism of universal Cayley--Hamilton algebras and their scalar rings, 
    \[
    \tilde E_{\Delta',\cS,\star} \otimes_{\tilde \Lambda_{\Delta'}} \tilde \Lambda_\Delta \cong \tilde E_{\Delta,\cS,\star}, \qquad \nlRwt{\Delta'}{\cS}{\star} \otimes_{\tilde \Lambda_{\Delta'}} \tilde \Lambda_\Delta \cong \nlRwt{\Delta}{\cS}{\star}. 
    \]
\end{lemma}

\begin{proof}
    This is straightforward and follows from the fact that formation of Cayley--Hamilton quotients is compatible with base change of the scalar ring. 
\end{proof}

\section{The map $R \rsurj \bT$ and its obstruction}
\label{sec: R to T surjection}

This section reaches one of the main points of this paper, which is to formulate a system of $R = \bT$ conjectures that applies uniformly in all residue classes of Hecke eigensystems of tame squarefree level $\Gamma_1(N)$ for $p \nmid N$. A summary appeared in \S\ref{sec: intro}.

The main construction is a surjective homomorphism $\nlRwt{\Delta}{\cS}{k} \rsurj \nlTwt{\Delta}{\cS}{k}$ for $k \in \Z_{\geq 2}$. Then, we conjecture that it is an isomorphism in unobstructed cases. Our conjecture regarding obstructions is that they occur in weight $k=2$ with $\Z_p$-rank 1; and that they occur in weights $k$ divisible by $p-1$, coming from the $p$-typical part of $\Delta$. For more introduction to the obstructions, see \S\ref{subsec: intro case k=2} and \S\ref{subsec: intro torsion defect}. Much of the following applies in weight $k=1$, but we omit that case for simplicity.

\subsection{Hecke eigensystems} Let $k \in \Z_{\geq 2}$. We start with the following definition. 

\begin{defn} 
\label{defn: eigensystem}
Given the datum $(N, \Delta)$, a subset $\cS\subset \cN$ as in Definition \ref{defn: Hecke algebras}, and a weight $k \in \Z_{\geq 2}$,  we define a \textit{Hecke eigensystem} (resp.\ \textit{residual Hecke eigensystem}) for $\nlTwt{\Delta}{\cS}{k}$
to be a ring homomorphism
\begin{align*}
&\lambda \colon \nlTwt{\Delta}{\cS}{k} \to \oQ_p, 
& \text{(resp. }\overline \lambda \colon \nlTwt{\Delta}{\cS}{k} \to \oF_p).
\end{align*}
Given a (residual) Hecke eigensystem $\lambda$ (resp.\ $\olambda$), we call its restriction to the unramified Hecke algebra $\nlTwt{\Delta}{\cS}{k}^{{\ur}}$ 
the \emph{unramified Hecke eigensystem} associated to $\lambda$ (resp.\ to $\olambda$).
\end{defn}

Note that for all Hecke eigensystems $\lambda \colon \nlTwt{\Delta}{\cS}{k} \to \oQ_p$, the image of $\lambda$ is contained in $\ol \Z_{p}$, since $\nlTwt{\Delta}{\cS}{k}$ is a semi-local product of complete Noetherian local $\Z_p$-algebras.  Throughout this section, let $\m_{\ol \Z_p}$ denote the unique maximal ideal in $\overline{\Z}_p$, and we fix an isomorphism $\overline{\Z}_p/\m_{\ol \Z_p}\cong\overline{\F}_p$.  The $G_{\Q_p}$-orbits (resp.\ $G_{\F_p}$-orbits) of Hecke eigensystems for $\nlTwt{\Delta}{\cS}{k}$ (resp.\ residual Hecke eigensystems) are in bijection with minimal prime ideals (resp. maximal ideals) of $\nlTwt{\Delta}{\cS}{k}$.

\subsubsection{Geometric points of $\nlTwt{\Delta}{\cS}{k}[1/p]$} 
We shall now give a description of all the eigensystems for $\nlTwt{\Delta}{\cS}{k}$ in terms of their associated unramified eigensystems.  We first recall a result of Atkin--Li that specifies the relationship between the eigenvalues of $U_\ell$ and $\mathbf{w}_\ell$ for cusp forms that are new at a prime $\ell$.

\begin{prop}[{\cite[Thm.\ 2.1]{AtkinLi}}]
\label{prop:U-AL relation}
Suppose that $f\in S_{k,\oQ_p}(N, \Delta)$ is a newform of level $N_f$ where $N_f \mid N$, and let $\ell$ be a prime such that $\ell \mid N_f$ but $\ell \nmid \mathrm{cond}(\chi_f)$. Then, $f$ is an eigenvector for both the $U_\ell$ and $\mathbf{w}_\ell$ operators and satisfies the relation
\begin{equation}
U_{\ell} \cdot f = -\ell^{-1}\mathbf{w}_\ell \cdot f
\end{equation}
in the normalization of Remark \ref{rem: A-L scaling comparison}.
\end{prop}

The following definition establishes notation for equivalence classes of newforms of level containing $\Gamma_\Delta$. 

\begin{defn} 
\label{def:sets of newforms}
For our fixed choice of $N$, $\Delta$, and $k$, we define the following sets of normalized $\oQ_p$-valued eigenforms that are new at some level subgroup $\Gamma \supset \Gamma_\Delta$. 
\begin{itemize}
\item $\tSigma^\circ_k(N, \Delta)$, the set of normalized cuspidal newforms of weight $k$ and level $N_f \mid N$ whose character $\chi_f$ satisfies $\chi_f \vert_\Delta = 1$.
\item $\tSigma^{\Eis}_k(N, \Delta)$, the set consisting of 
\begin{itemize}
\item 
the normalized Eisenstein series of the form $E_{k}(\psi, \varphi)$ for primitive characters $\psi$ and $\varphi$, such that $\psi(-1)\varphi(-1)=(-1)^k$, such that its level satisfies $N_{E_{k}(\psi, \varphi)}=\mathrm{cond}(\psi) \mathrm{cond}(\varphi) \mid N$, and such that $(\psi\varphi)\vert_\Delta = 1$, provided that $(k,\psi, \varphi)\neq (2,\mathbbm 1, \mathbbm 1)$; 

\item in addition, when $k=2$, the normalized non-modular Eisenstein series $E_2$ of level $1$, for which we set $\chi_{E_2}:=\1$ and $N_{E_2}:=1$.
\end{itemize}
\item $\tSigma_k(N, \Delta)=\tSigma_k^{\circ}(N, \Delta)\cup \tSigma_k^{\Eis}(N, \Delta)$. 
\end{itemize}
We simply write $\tSigma^\circ$, $\tSigma^{\Eis}$ and $\tSigma$ for the above sets when the data $(N, \Delta, k)$ is fixed. For $f\in \tSigma$, we say that $f$ is \emph{$\ell$-old} if $\ell \nmid N_f$ and that $f$ is \emph{$\ell$-new} otherwise, where the above conventions are applied in the case of Eisenstein series. 
\end{defn}

For a form $f\in\tSigma$, we define a set
\begin{equation}
\label{eq: L_f}
\cN_f=\left\{\ell\in\cN:\ell\nmid N_f\right\},
\end{equation}
which contains the primes $\ell\in\cN$ at which $f$ is $\ell$-old. For each such prime $\ell$, away from $E_2$, there are two ways to stabilize $f$ to obtain a $\mathbf{w}_\ell$-eigenvector. Likewise, away from $E_2$ and non-trivial multiplicity of $U_\ell$-eigenvalues (this multiplicity conjecturally never happens, which is known for $k=2$, as mentioned in Remark \ref{rem: ramified Hecke op facts}), there are two distinct ways to stabilize $f$ to obtain a $U_\ell$-eigenvector. The following labeling convention plays an important role in the remainder of this section in keeping track of these different stabilizations. 

\begin{conv}
\label{conv:choice of eigenvalues}
With $\tSigma=\tSigma_k(N, \Delta)$ as in Definition \ref{def:sets of newforms}, let  
\[
f(q)=\sum_{n \geq 0} a_n(f) q^n
\]
be the $q$-expansion of $f\in \tSigma$. Let $\cS\subset\cN$ be as in Definition \ref{defn: Hecke algebras}. Then, for each prime $\ell \in \cN_f$, we fix an ordering
\[
\begin{cases}
(\alpha_{\ell}(f), \beta_{\ell}(f)) \text{ of the roots of }x^2-a_{\ell}(f)x+\chi_f(\ell)\ell^{k-1}&\text{ if }\ell\in \cS,\\
(\bep_{\ell}(f), -\bep_{\ell}(f))\text{ of the roots of } x^2-\chi_f(\ell) \ell^k &\text{ if }\ell\notin \cS,
\end{cases}
\]
allowing for the (conjecturally vacuous) case that $\alpha_\ell(f) = \beta_\ell(f)$. 
\end{conv}

We are now ready to describe all Hecke eigensystems of level $\Gamma_\Delta$ for the system of Hecke operators specified by $\cS$ in \S\ref{subsec: HeckeOps}, including those that are old, in terms of newforms $f\in\tSigma(N, \Delta)$. These are indexed by elements $\cT$ of the power set of $\cN_f$, with one exceptional $\cT$ excluded for $f = E_2$. 

\begin{prop} 
\label{prop: stabilizations}
Let $\tSigma=\tSigma_k(N, \Delta)$ be as in Definition \ref{def:sets of newforms}, and let $\cS\subset\cN$ be as in Definition \ref{defn: Hecke algebras}. 
\begin{enumerate}[label=(\arabic*)]
\item We associate an unramified Hecke eigensystem to $f\in\tSigma$. 
\begin{enumerate}
\item If either $N>1$ or $k> 2$, then for every $f\in \tSigma$, there exists a unique ring homomorphism 
\[
\lambda_f \colon \nlTwt{\Delta}{\cS}{k}^{{\ur}}
\to  \overline \Q_p
\] 
such that 
\begin{align*}
\lambda_f (T_{q})&=a_q(f) &&\hspace{-3cm}\text{for all } q\nmid N,\\
\lambda_f (\dia {d})&=\chi_f (d)&&\hspace{-3cm}\text{for all }(d, N)=1.
\end{align*}
\item If $N=1$ and $k=2$, we have $\nlTwt{\{1\}}{\emptyset}{2}^{{\ur}}=0$.
\end{enumerate} 
\item We associate Hecke eigensystems, indexed by the following sets $\cT$, to $f\in\tSigma$. 
\begin{enumerate}
\item\label{stabilization non deg}
Let $f\neq E_2$ and fix a set of ordered pairs indexed by $\ell \in \cN_f$ as in Convention \ref{conv:choice of eigenvalues}. For every 
  $\cT \subset \cN_f$, there exists a unique ring homomorphism 
  \[
  \lambda_{f,\mathcal{T}}  \colon \nlTwt{\Delta}{\cS}{k} \to \ol \Q_p
  \]
  such that the unramified eigensystem associated to $\lambda_{f, \cT}$ is $\lambda_f$ and such that for $\ell\in \cS$, we have
\[
\lambda_{f, \cT} (U_{\ell})=
\begin{cases}
a_\ell(f)&\text{ if }\ell\notin \cN_f,\\
\alpha_{\ell}(f)&\text{ if }\ell\in\cT,\\
\beta_\ell(f)&\text{ if }\ell \in \cN_f \smallsetminus \cT,
\end{cases}
\]
and for $\ell\notin\cS$, we have
\[
\lambda_{f, \cT} (\mathbf{w}_{\ell})=
\begin{cases}
-\ell \cdot a_{\ell}(f)&\text{ if }\ell\notin \cN_f,\\
\bep_\ell(f)&\text{ if }\ell\in\cT,\\
-\bep_\ell(f)&\text{ if }\ell \in \cN_f \smallsetminus \cT.
\end{cases}
\]
\item Let $f=E_2$. For each $\ell \in\cN$, choose 
\[
\begin{cases}
(\alpha_{\ell}(f), \beta_{\ell}(f))=(1, \ell)&\text{ if } \ell\in\cS,\\
(\bep_{\ell}(f),-\bep_{\ell}(f))=(-\ell,\ell)&\text{ if } \ell\notin\cS.
\end{cases}
\]
to be the ordered pairs in Convention \ref{conv:choice of eigenvalues}. Then, the ring homomorphisms $\nlTwt{\Delta}{\cS}{k} \to \ol \Q_p$ with unramified eigensystem $\lambda_f$ are of the form $\lambda_{f, \cT}$ as in \ref{stabilization non deg} for every $\emptyset \neq \cT \subset \cN_f$. 
\end{enumerate}
    \item Every Hecke eigensystem (resp.\ unramified Hecke eigensystem) for $\nlTwt{\Delta}{\cS}{k}$ is of the form $\lambda_{f, \cT}$ for some unique $f\in \tSigma$ and $\cT \subset \cN_f$ as delineated in (2) (resp.\ (1)), except for (conjecturally vacuous) failures of uniqueness of Hecke eigensystems in the following case: given $f \in \tilde \Sigma$ and $\cT, \cT' \subset \cN_f$ such that $\cT$ and $\cT'$ differ only at primes $\ell \in \cS$ such that $\alpha_\ell(f) = \beta_\ell(f)$, we have $\lambda_{f,\cT} = \lambda_{f,\cT'}$. 
\end{enumerate}
\end{prop}

\begin{proof}
Since each $f\in\tSigma$ is a $\nlTwt{\Delta}{\cS}{k}^{\ur}$-eigenform, (1a) is clear. The Hecke eigensystems described in (2a) come from enumerating the possible ways to stabilize each $f\in\tSigma$ to obtain a $\nlTwt{\Delta}{\cS}{k}$-eigenform. Indeed, we briefly recall how to stabilize certain forms that come from a level that is not divisible by a prime $\ell\in\cN$. Fix a prime $\ell\in\cN$ with local level $\Gamma_0(\ell)$, and let 
\[
f \in M_{k,\oQ_p}(N/\ell, \Delta)
\]
be a $\nlTwt{\Delta}{\cS}{k}^{(\ell)}$-eigenform. Then, the subspace of $M_{k,\oQ_p}(N, \Delta)$ of $\nlTwt{\Delta}{\cS}{k}^{(\ell)}$-eigenforms with the same eigensystem as $f$ has dimension two, with basis $\{f(z), f(\ell z)\}$. In particular, both the $U_\ell$ and $\mathbf{w}_\ell$ operators preserve this subspace, and so we can stabilize $f$ so that it is an eigenform for either $U_\ell$ or $\mathbf{w}_\ell$ as follows. The matrix for the action of $U_\ell$ with respect to the ordered basis $\{f(z),f(\ell z)\}$ is
\begin{equation}
\label{eq: Uell oldspace}
    \begin{pmatrix}
    a_\ell(f)&1\\
    -\chi_f(\ell)\ell^{k-1}&0
    \end{pmatrix}.
\end{equation}

So, if we fix an ordering $(\alpha_\ell(f),\beta_\ell(f))$ as in Convention \ref{conv:choice of eigenvalues}, we see that the stabilizations of $f$ given by
\[
f_{\alpha_\ell}(z) = f(z) - \beta_{\ell}(f) f(\ell z)\;\text{ and }\;f_{\beta_\ell}(z) = f(z) - \alpha_{\ell}(f) f(\ell z)
\]
are $U_\ell$-eigenvectors with respective eigenvalues $\alpha_\ell(f)$ and $\beta_\ell(f)$.

Similarly, the matrix for the action of $\mathbf{w}_\ell$ with respect to $\{f(z),f(\ell z)\}$ is
\begin{equation}
\label{eq: w_ell oldspace}
\begin{pmatrix}
0 & 1\\
\ell^k\chi_f(\ell) & 0
\end{pmatrix},
\end{equation}
and so if we fix an ordering $(\bep_\ell(f),-\bep_\ell(f))$ as in Convention \ref{conv:choice of eigenvalues}, we see that the stabilizations of $f$ given by
\[
f_{\pm \bep_\ell}(z) = f(z) \pm \bep_\ell(f) f(\ell z)
\] 
are $\mathbf{w}_\ell$-eigenvectors with $\mathbf{w}_{\ell} f_{\pm\bep_\ell} = \pm\bep_\ell f_{\pm\bep_\ell}$.

For (1b) and (2b), we note that as discussed in \S\ref{subsec: intro case k=2}, the case $k=2$ and $(\psi,\varphi)=(\mathbbm 1, \mathbbm 1)$ is obstructed due to the fact that the Eisenstein series $E_2$ is not modular. In this case, all eigensystems of the above form arise from $\nlTwt{\Delta}{\cS}{k}$ except for the eigensystem corresponding to the choice
\begin{equation}
\label{eq: deg eigensystem on U and w}
\mathbf{w}_{\ell} \mapsto \ell \text{ for every $\ell \in \cN \setminus \cS$,} \qquad
U_{\ell} \mapsto \ell \text{ for every $\ell \in \cS$}.    
\end{equation}
This can be deduced from the fact that, for every prime $\ell \mid N$, the unique normalized Eisenstein series $E_2(\mathbbm 1, \mathbbm 1, \ell)$ of level $\Gamma_0(\ell)$ is an eigenform with $U_{\ell}$-eigenvalue 1 (resp.\ $w_{\ell}$-eigenvalue $-1$, hence $\textbf{w}_\ell$-eigenvalue $-\ell$). Therefore, as long as we choose either $U_\ell=1$ or $\textbf{w}_\ell=-\ell$ at some prime $\ell$, i.e., we have $\cT\neq\emptyset$ in (2b), every Hecke eigensystem as above can be obtained as a suitable stabilization of $E_2(\mathbbm 1, \mathbbm 1 , \ell)$ for some $\ell \mid N$.

Claim (3) follows immediately from the formulas for stabilizations above. 
\end{proof}

Recall $\nlTwt{\Delta}{\cS}{k}^\all$ from Definition \ref{defn: M and T all}, where $\nlTwt{\Delta}{\cS}{k}^\all \cong \nlTwt{\Delta}{\cS}{k}$ for $k > 2$ and $\nlTwt{\Delta}{\cS}{k}^\all \rsurj \nlTwt{\Delta}{\cS}{k}$ is a proper surjection due to the degree eigensystem described in Lemma \ref{lem: Tall deg}. 

\begin{cor}
\label{cor: stabilizations all}
Let $k \in \Z_{\geq 2}$. The Hecke eigensystems of $\nlTwt{\Delta}{\cS}{k}^\all$ receive an injection from the Hecke eigensystems of $\nlTwt{\Delta}{\cS}{k}$ along the surjection $\nlTwt{\Delta}{\cS}{k}^\all \rsurj \nlTwt{\Delta}{\cS}{k}$. This injection is a bijection if and only if $k > 2$. If $k=2$, the Hecke eigensystems of $\nlTwt{\Delta}{\cS}{2}^\all$ consist of the Hecke eigensystems of $\nlTwt{\Delta}{\cS}{2}$ along with the degree eigensystem $\lambda^{\deg}_\cS = \lambda_{E_2,\emptyset}$ of Lemma \ref{lem: Tall deg}. 
\end{cor}

Equivalently, if $k=2$, the Hecke eigensystems of $\nlTwt{\Delta}{\cS}{2}^\all$ are the $\lambda_{f,\cT}$ as in Proposition \ref{prop: stabilizations}(2-3), except that there is no longer the restriction $\cT \neq \emptyset$ for $f = E_2$. One has $\lambda_{E_2, \emptyset} = \lambda_\cS^{\deg}$. 

\begin{proof}
The corollary follows from combining Proposition \ref{prop: stabilizations}(2b), which implies that $\lambda_\cS^{\deg}$ is excluded from $\nlTwt{\Delta}{\cS}{2}$, with Lemma \ref{lem: Tall deg}, which states that the Hecke action on $H^1(\cX_\Delta, \omega^2(-C))$ is by $\lambda_\cS^{\deg}$. 
\end{proof}

Because we know that $\nlTwt{\Delta}{\cS}{k}$ is $\Z_p$-flat and finite when $k \geq 2$, Proposition \ref{prop: stabilizations}'s description of the $\oQ_p$-points of $\Spec \nlTwt{\Delta}{\cS}{k}$ is adequate to describe $\nlTwt{\Delta}{\cS}{k}[1/p]$. Upon the assumption that $U_\ell$ acts semi-simply on the spaces of modular forms $M_{k,\oQ_p}(N,\Delta)$ (equivalently, $\alpha_\ell(f) \neq \beta_\ell(f)$ in the setting of Proposition \ref{prop: stabilizations}(2)), $\nlTwt{\Delta}{\cS}{k}$ is reduced, $\nlTwt{\Delta}{\cS}{k}[1/p]$ is a product of finite extensions of $\Q_p$ indexed by $G_{\Q_p}$ orbits of the homomorphisms $\lambda_{f,\cT}$ indexed as in Proposition \ref{prop: stabilizations}(2), and the normalization of $\nlTwt{\Delta}{\cS}{k}$ is the product of the rings of integers in $\nlTwt{\Delta}{\cS}{k}[1/p]$. 

Let $\Q_p(\lambda_{f,\cT})$ denote the finite extension field of $\Q_p$ generated by the image of $\lambda_{f,\cT}$. In the following statement, some representative $(f,\cT)$ is chosen from each equivalence class in $\{(f,\cT)\}/\sim$ to determine $\lambda_{f,\cT}$. Let $\cN_f^\mathrm{mult} \subset \cN_f \cap \cS$ denote the subset for which $\alpha_\ell(f) = \beta_\ell(f)$. 

\begin{cor}
    \label{cor: new normalization}
    Assume $k \geq 2$. There is an isomorphism described by the values of the Hecke operators generating $\nlTwt{\Delta}{\cS}{k}$ (from Definition \ref{defn: Hecke algebras}) as
    \begin{align*}
    \lambda : \nlTwt{\Delta}{\cS}{k}[1/p] &\lrisom 
    &\prod_{\{(f,\cT)\}/\sim} \frac{\Q_p(\lambda_{f,\cT})\left[\varep_{f,\ell} : \ell \in \cN_f^\mathrm{mult}\right]}{(\varep_{f,\ell}^2 : \ell \in \cN_f^\mathrm{mult})} \\
    U_\ell & \mapsto & 
    (\lambda_{f,\cT}(U_\ell) + \varep_{f,\ell})
    _{[(f,\cT)]} \quad \text{ for } \ell \in \cN_f^\mathrm{mult} \\ 
    U_\ell &  \mapsto  &
     (\lambda_{f,\cT}(U_\ell))_{[(f,\cT)]} \qquad \text{ for } \ell \in \cS \setminus \cN_f^\mathrm{mult}\\
    T &\mapsto & (\lambda_{f,\cT}(T))_{[(f,\cT)]} \qquad \text{ for } T = T_q, \mathbf{w}_{\ell'}, \lr{d}
    \end{align*}
    for $q \nmid N$, $\ell' \in \cN \setminus \cS$, $d \in (\Z/N\Z)^\times$. 
    The indexing of factors of the target ring is by pairs $(f,\cT)$ delineated in Proposition \ref{prop: stabilizations}(2) modulo the equivalence relation $\sim$ given by 
    \[
    (f,\cT) \sim (f',\cT') \iff \sigma(\lambda_{f,\cT}(T))=\lambda_{f',\cT'}(T) \text{ for all } T \in \nlTwt{\Delta}{\cS}{k} 
    \]
    for some $\sigma \in \Gal(\oQ_p/\Q_p)$. 
    
    The ring $\nlTwt{\Delta}{\cS}{k}^\all[1/p]$ has the same form except that, for $f = E_2$, the case $\emptyset = \cT \subset \cN_{E_2}$ is no longer excluded from the indexing, contrary to Proposition \ref{prop: stabilizations}(2b). 
\end{cor}

The equivalences $(f,\cT) \sim (f',\cT')$ decompose into equivalences arising from $\Gal(\oQ_p/\Q_p)$-conjugacy and those coming from the degeneracy of $U_\ell$-eigenvalues $\lambda_{f,\cT}(U_\ell) = \lambda_{f,\cT'}(U_\ell)$ for $\ell \in \cT \smallsetminus\cT'$. 

\begin{proof}
After passing to maximal reduced quotient rings, the isomorphism follows directly from Proposition \ref{prop: stabilizations}. To complete the proof, accounting for reduced structure, we localize over $\nlTwt{\Delta}{\cS}{k}^\ur[1/p]$ at the unramified eigensystem of $f \in \tilde \Sigma$. In this proof, we denote such localization of a $\nlTwt{\Delta}{\cS}{k}^\ur[1/p]$-module $A$ as $A_f$ and write $\Q_p(f)$ to denote the image field of 
\[
\lambda_f : \nlTwt{\Delta}{\cS}{k}^\ur[1/p] \to \oQ_p.
\] 

The duality statement of Proposition \ref{prop:duality} provides a non-degenerate $\Q_p(f)$-linear pairing between $\nlTwt{\Delta}{\cS}{k}[1/p]_f$ and $M_{k,\Q_p}(N,\Delta)_f$. Thus, excluding for the moment the case $k=2,f=E_2$, due to the fact that the $\ell$-stabilizations $f(q)$ and $f(q^\ell)$ are modular and distinct, $\dim_{\Q_p(f)} \nlTwt{\Delta}{\cS}{k}[1/p]_f = 2^{\# \cN_f}$. It follows immediately that for all $\ell \in \cN_f \cap \cS$ (resp. $\ell' \in \cN_f \setminus \cS$) that $U_\ell$ (resp.\ $\mathbf{w}_{\ell'}$) does not act as a scalar matrix on the span of $\{f(q),f(q^\ell)\}$ (resp.\ of $\{f(q), f(q^{\ell'})\}$). Therefore, applying \eqref{eq: Uell oldspace}, the Jordan form of $U_\ell$ on the span of $\{f(q), f(q^\ell)\}$ has one of two shapes, 
\[
U_\ell \sim \ttmat{\alpha_\ell(f)}{}{}{\beta_\ell(f)} \text{ if } \ell \in \cS \smallsetminus \cN_f^\mathrm{mult}; \quad 
\ttmat{\alpha_\ell(f)}{1}{}{\alpha_\ell(f)} \text{ if } \ell \in \cN_f^\mathrm{mult}. 
\]
These statements remain true when $f$ is replaced with one of its stabilizations at some other subset of $\cN_f \smallsetminus \{\ell\}$.  On the other hand, for $\ell' \in \cN_f \setminus \cS$, by \eqref{eq: w_ell oldspace}, $\mathbf{w}_{\ell'}$ acts semi-simply on the span of $\{f(q), f(q^{\ell'})\}$. 

Putting these facts together with the fact that all Hecke operators commute, we arrive at the conclusion for $f \neq E_2$, where the image of $\varep_\ell$ in $\nlTwt{\Delta}{\cS}{k}$ is $U_\ell-\alpha_\ell(f)$ for $\ell \in \cN_f^\mathrm{mult}$. 

The case $k=2,f=E_2$ has $\cN_{E_2}^\mathrm{mult} = \emptyset$ and all $U_\ell$- and $\mathbf{w}_\ell$-eigenvalues in $\Q_p = \Q_p(E_2)$, by calculation. Thus the $\Q_p$-linear space of its stabilizations, which has dimension $\dim_{\Q_p} \nlTwt{\Delta}{\cS}{2}[1/p]_{E_2} = 2^{\# \cN}-1$ due to the exclusion of the non-modular stabilization with ramified Hecke eigenvalues \eqref{eq: deg eigensystem on U and w}, is free of rank $1$ over $\nlTwt{\Delta}{\cS}{2}[1/p]_{E_2}$. 
\end{proof}

\subsection{Homomorphism from $R$ onto $\mathbb{T}$}
\label{subsec: R to T theorem}
To construct a $\Z_p$-algebra homomorphism 
\[
\nlRwt{\Delta}{\cS}{k} \rsurj \nlTwt{\Delta}{\cS}{k},
\]
we rely on the Galois representation $\rho_f$ associated to modular eigenforms, and the knowledge, from Proposition \ref{prop: galois rep mod form} and Corollary \ref{cor: galois rep mod form A-L}, that the $U_\ell$- or $\mathbf{w}_\ell$-eigenvalues correspond to legitimate $u_\ell$- or $\upsilon_\ell$-values of $\rho_f\vert_{G_\ell}$.

\begin{theorem} 
    \label{thm: main surjection}
    Let $\cC = \cC(\Delta,\cS,k)$ for $k \in \Z_{\geq 2}$. Let $((\tilde E_\cC, \tilde R_\cC), \underline{\upsilon}_\cC, \underline{u}_\cC)$ be the associated universal Cayley--Hamilton algebra with condition $\cC$ as in Corollary \ref{cor: concrete univ Galois objects}, where $\tilde R_\cC = \nlRwt{\Delta}{\cS}{k}$ is the universal pseudodeformation ring with condition $\cC$. Let $\nlTwt{\Delta}{\cS}{k}$ be the associated Hecke algebra as in \S\ref{subsec: HeckeOps}. 
    
    There exists a surjection $\phi : \nlRwt{\Delta}{\cS}{k} \to \nlTwt{\Delta}{\cS}{k}$ of $\Z_p$-algebras characterized by the following images of generators of $\nlRwt{\Delta}{\cS}{k}$ (we use notation $\cC = \cC(\Delta,\cS,k)$)
    \begin{itemize}
        \item for all primes $q \nmid Np$, the characteristic polynomial of $\Fr_q$
        \[
            X^2 - \Tr_{D_\cC}(\Fr_q) X + {\det}_{D_\cC}(\Fr_q) \quad \in \nlRwt{\Delta}{\cS}{k}[X]
        \]
        determined by the universal pseudodeformation $D_\cC : \GGG \to \nlRwt{\Delta}{\cS}{k}$ is sent to the $q$th Hecke polynomial 
        \[
            X^2 - T_q X + \lr{q}q^{k-1} \quad \in \nlTwt{\Delta}{\cS}{k}[X]
        \]
        \item the element $a_p \in \nlRwt{\Delta}{\cS}{k}$ is sent to $T_p \in \nlTwt{\Delta}{\cS}{k}$
        \item for all primes $\ell \in \cN \setminus \cS$, the coordinates $\upsilon_{\cC,\ell} \in \nlRwt{\Delta}{\cS}{k}$ of $\underline{\upsilon}_\cC$ are sent to 
        \[
            \upsilon_{\cC,\ell} \mapsto \ell^{-1} \mathbf{w}_\ell \in \nlTwt{\Delta}{\cS}{k}
        \]
        \item for all primes $\ell \in \cS$, the coordinates $u_{\cC,\ell} \in \nlRwt{\Delta}{\cS}{k}$ of $\underline{u}_\cC$ are sent to 
        \[
            \nlRwt{\Delta}{\cS}{k} \ni u_{\cC,\ell} \mapsto U_\ell \in \nlTwt{\Delta}{\cS}{k}.
        \]
    \end{itemize}
\end{theorem}

Theorem \ref{thm: main surjection} allows us to interpret $\phi$ as an algebra morphism over the ring of abstract Hecke operators $\Z_p[T_q, \dia{d},T_p,U_\ell,\mathbf{w}_{\ell'}]$, where the indexing is as in Definition \ref{defn: Hecke algebras}. 

\begin{proof}
    This proof is standard and follows the pattern of proof of \cite[Prop.\ 4.1.1]{WWE5}, although there is some novelty in the use of the possibly non-reduced form of $\nlTwt{\Delta}{\cS}{k}[1/p]$ as in Corollary \ref{cor: new normalization}, in place of the normalization of $\nlTwt{\Delta}{\cS}{k}$. The normalization suffices when $\nlTwt{\Delta}{\cS}{k}$ is reduced. 
    
    To each $(f,\cT)$ indexing the factor rings of $\nlTwt{\Delta}{\cS}{k}[1/p]$, there is associated a Galois representation $\rho_f$, a $T_p$-eigenvalue, and a choice of supplementary data of ramified Hecke eigenvalues as described in Proposition \ref{prop: stabilizations}. Altogether this data is denoted
    \begin{equation}
    \label{eq: Hecke data over T sub}
    \left(\rho_f, \lambda_f(T_p), (\lambda_{f,\cT}(U_\ell))_{\ell \in \cS}, (\lambda_{f,\cT}(\mathbf{w}_\ell))_{\ell \in \cN \smallsetminus \cS}\right) 
    \end{equation}
    and is defined in the ring of integers $\cO_{\lambda_{f,\cT}} \subset \Q_p(\lambda_{f,\cT})$, taking $\Q_p(\lambda_{f,\cT})$ to be a factor ring of $\nlTwt{\Delta}{\cS}{k}[1/p]$, as in Corollary \ref{cor: new normalization}. (In general one may be required to take a quadratic extension over the field of traces to realize a $2$-dimensional pseudorepresentation as a representation, but this is not necessary for $\rho_f$ because it is odd.) Taking the product of all such data over the index set $\{(f,\cT)\}/\sim$ as in Corollary \ref{cor: new normalization}, we may base extend it to the subring 
    \begin{equation}
    \label{eq: integral inclusion}
    \tilde \bT^\mathrm{c} := \prod_{\{(f,\cT)\}/\sim} \frac{\cO_{\lambda_{f,\cT}}\left[\varep_{f,\ell} : \ell \in \cN_f^\mathrm{mult}\right]}{(\varep_{f,\ell}^2 : \ell \in \cN_f^\mathrm{mult})} \ \subset \ \nlTwt{\Delta}{\cS}{k}[1/p], 
    \end{equation}
    except that, for $\ell \in \cN_f^\mathrm{mult}$, we change the image of $U_\ell$ from $\lambda_{f,\cT}(U_\ell)$ to $\lambda_{f,\cT}(U_\ell) + \varep_\ell(f)$. By Corollary \ref{cor: new normalization}, this makes the inclusion \eqref{eq: integral inclusion} compatible with Hecke operators (that is, a homomorphism of $\Z_p[T_q, \lr{d},U_\ell, \mathbf{w}_{\ell'}]$-algebras, as the operators vary over those listed in Definition \ref{defn: Hecke algebras}). Moreover, by definition of $\nlTwt{\Delta}{\cS}{k}$, the image of $\Z_p[T_q, \lr{d},U_\ell, \mathbf{w}_{\ell'}]$ in $\tilde \bT^\mathrm{c}$ is equal to $\nlTwt{\Delta}{\cS}{k}$. 
    
     The corresponding Galois-theoretic data is rendered on each factor of $\tilde \bT^\mathrm{c}$, according to the statement of the theorem, by scaling the $\mathbf{w}_\ell$ data of \eqref{eq: Hecke data over T sub}, namely,  
    \begin{equation}
    \label{eq: Gal data over T sub}
    \left(\rho_f, \lambda_f(T_p), (\lambda_{f,\cT}(U_\ell))_{\ell \in \cS}, (\ell^{-1} \lambda_{f,\cT}(\mathbf{w}_\ell))_{\ell \in \cN \smallsetminus \cS}\right). 
    \end{equation}
   Therefore, the universal property of $\nlRwt{\Delta}{\cS}{k}$, applied to the modification of \eqref{eq: Gal data over T sub} where the pseudorepresentation $\psi(\rho_f)$ replaces $\rho_f$, results in a homomorphism $\nlRwt{\Delta}{\cS}{k} \to \tilde \bT^\mathrm{c}$, provided that \eqref{eq: Gal data over T sub} satisfies the deformation condition $\cC = \cC(\Delta, \cS, k)$ on Cayley--Hamilton representations with attached scalar data. 
   
   For the moment, we will assume that \eqref{eq: Gal data over T sub} satisfies condition $\cC$ and complete the proof. Because $\nlRwt{\Delta}{\cS}{k}$ is topologically generated by Galois-theoretic analogues of the four types of generators of $\Z_p[T_q, \lr{d},U_\ell, \mathbf{w}_{\ell'}]$, the image of $\nlRwt{\Delta}{\cS}{k} \to \tilde \bT^\mathrm{c}$ is contained in the image of $\nlTwt{\Delta}{\cS}{k} \rinj \tilde \bT^\mathrm{c}$, giving the desired surjection $\phi: \nlRwt{\Delta}{\cS}{k} \rsurj \nlTwt{\Delta}{\cS}{k}$. These four Galois-theoretic analogues are listed in the statement of the theorem. 

   It remains to prove that each datum \eqref{eq: Gal data over T sub} satisfies $\cC$. This may be addressed in each factor ring of $\tilde \bT^\mathrm{c}$ labeled by $[(f,\cT)] \in \{(f,\cT)\}/\sim$, independently. Having selected one $[(f,\cT)]$, the data \eqref{eq: Gal data over T sub} satisfy property $\cC$ due to its local properties, as follows. This is straightforward except perhaps for the primes $\ell \in \cN_f^\mathrm{mult}$. 
    
    \begin{itemize}
    \item determinant: $\det \rho_f\vert_\Delta = 1$ because the nebentypus $\chi_f$ satisfies $\chi_f \vert_\Delta = 1$
    \item place $\infty$: it is well known that $\rho_f$ is odd
    \item prime $p$: it is well known that $\rho_f\vert_{G_p}$ is crystalline with Hodge type $(0,k-1)$ and crystalline Frobenius trace $\lambda_f(T_p)$; moreover, if $k \leq p-1$, any $G_p$-stable $\cO_{\lambda_{f,\cT}}$-lattice in $\rho_f\vert_{G_p}$ is Fontaine--Laffaille \cite[\S2.4.1]{CHT2008}
    \item primes $q \nmid Np$: $\rho_f$ is unramified
    \item primes $\ell \in \cS$ (i.e.\ the Hecke operator at $\ell$ is $U_\ell$): the $\ell$-local form of $\rho_f$ is compared to the $U_\ell$-eigenvalue in Proposition \ref{prop: galois rep mod form}. If $f$ is new at $\ell$ (i.e.\ $\ell \not\in\cN_f$), it is straightforward that $(\rho_f\vert_{G_\ell}, \lambda_{f,\cT}(U_\ell))$ has level $\Gamma_1(\ell)$ in the sense of Definition \ref{defn: level Gamma1 ell} (see Lemma \ref{lem: Gamma1ell check}). As is well known---see, for example, \cite{Carayol}---$f$ is old at $\ell$ (i.e.\ $\ell \in \cN_f$) if and only if $\rho_f\vert_{G_\ell}$ is unramified; in this case $\rho_f\vert_{G_\ell}$ is determined by $\rho_f(\Fr_\ell)$. If $f$ is old at $\ell$ and $\rho_f(\Fr_\ell) \in \GL_2(\oQ_p)$ has distinct $\Fr_\ell$-eigenvalues (i.e.\ $\ell \not\in \cN_f^\mathrm{mult}$), then it is clear that $(\rho_f\vert_{G_\ell}, \lambda_{f,\cT}(U_\ell))$ has level $\Gamma_1(\ell)$. 
    
    On the other hand, if $\ell \in \cN_f^\mathrm{mult}$ and the (single) $\Fr_\ell$-eigenvalue of $\rho_f$ is $\alpha = \lambda_{f,\cT}(U_\ell)$, then 
    \[
    \nlRwt{\Delta}{\cS}{k} \ni u_\ell \mapsto \alpha + \varep_{f,\ell} \in \cO_{\lambda_{f,\cT}}[\varep_{f,\ell}]/(\varep_{f,\ell}^2). 
    \]
    and $\rho_f\vert_{G_\ell}$ belongs to one of two isomorphism classes, corresponding to the two possible Jordan normal forms of $\rho_f(\Fr_\ell)$ with double eigenvalue $\alpha$. A calculation now shows that $(\rho_f\vert_{G_\ell}, \alpha + \varep_{f,\ell})$ has level $\Gamma_1(\ell)$. 
    
    For completeness, we give details of the calculation. Letting $\sigma, \tau$ be any two positive integer powers $\Fr_\ell^a$, $\Fr_\ell^b$ of $\Fr_\ell$, respectively, we check the $\Gamma_1(\ell)$ condition \eqref{eq: Gamma1 flag equation}: evaluating \eqref{eq: Gamma1 flag equation} on these data, we obtain (leaving $x \in \Q_p(\lambda_{f,\cT})$ undetermined, since the calculation applies to both Jordan forms $\sm{\alpha}{x}{0}{\alpha}$ for $x = 0,1$) 
    \begin{gather*}
    \scalebox{0.7}{$\displaystyle
    \left(\ttmat{\alpha^a}{a \alpha^{a-1}x}{0}{\alpha^a} - \ttmat{(\alpha - \varep_{f,\ell})^a}{0}{0}{(\alpha - \varep_{f,\ell})^a}\right) \cdot 
    \left(\ttmat{\alpha^b}{b \alpha^{b-1}x}{0}{\alpha^b} - \ttmat{(\alpha + \varep_{f,\ell})^b}{0}{0}{(\alpha + \varep_{f,\ell})^b}\right) 
    $} \\
    \scalebox{0.7}{$\displaystyle = 
    (a \alpha^{a-1})(b \alpha^{b-1}) \cdot \ttmat{\varep_{f,\ell}}{x}{0}{\varep_{f,\ell}} \cdot 
    \ttmat{-\varep_{f,\ell}}{x}{0}{-\varep_{f,\ell}} 
    $}= 0.
    \end{gather*}
    \item primes $\ell' \in \cN \setminus \cS$ (i.e.\ the Hecke operator at $\ell'$ is $\mathbf{w}_{\ell'}$): $(\rho_f \vert_{\ell'}, \ell^{\prime -1} \lambda_{f,\cT}(\mathbf{w}_{\ell'}))$ satisfies the unramified-or-Steinberg condition of Definition \ref{defn: US(ep)} by Corollary \ref{cor: galois rep mod form A-L}. \qedhere
    \end{itemize}
\end{proof}

We also can extend the surjection $\nlRwt{\Delta}{\cS}{k} \rsurj \nlTwt{\Delta}{\cS}{k}$ to the degree eigensystem, which appears when $k = 2$. The same proof applies. 
\begin{cor}
    \label{cor: main surjection all}
    In the context of Theorem \ref{thm: main surjection}, let $k=2$. The surjection $\phi : \nlRwt{\Delta}{\cS}{2} \rsurj \nlTwt{\Delta}{\cS}{2}$ factors through a surjection $\phi^\all : \nlRwt{\Delta}{\cS}{2} \rsurj \nlTwt{\Delta}{\cS}{2}^\all$ characterized by the same properties as in Theorem \ref{thm: main surjection}. 
\end{cor}

\subsection{Conjecture that $R \cong \bT$ up to an obstruction}
\label{subsec: R=T up to obstruction}

We want to conjecture that $\phi : \nlRwt{\Delta}{\cS}{k} \rsurj \nlTwt{\Delta}{\cS}{k}$ of Theorem \ref{thm: main surjection} is an isomorphism, up to the global defects arising from the fundamental class and its Hecke action by the degree eigensystem (\S\S\ref{subsec: intro case k=2}--\ref{subsec: intro torsion defect}). The conjecture states that there is a $\Z_p$-rank 1 obstruction when $k=2$ and a specific $\Z_p$-torsion obstruction when $(p-1) \mid k$.

We let $J^\mathrm{hol} := \ker(\phi)$, the \textit{holomorphic ideal} of $\nlRwt{\Delta}{\cS}{k}$, cutting out the condition that a Galois pseudorepresentation is realized by a holomorphic modular form.  

According to the setup in \S\ref{sec: modular background}, $\Delta \subset (\Z/N\Z)^\times$ compatibly with a choice of $\cS \subset \cN$; in particular, see Definition \ref{defn: Hecke algebras}.

Recall the semi-local ring $\tilde \Lambda_{\Delta} = \Z_p [(\Z/N\Z)^\times/\Delta]$ from Lemma \ref{lem: change of Delta}. Let $\Lambda_\Delta$ be the local factor ring of $\tilde \Lambda_\Delta$ at the maximal ideal containing the augmentation ideal of $\tilde \Lambda_\Delta$. This ring $\Lambda_\Delta$ admits a natural isomorphism from the Iwasawa algebra of the $p$-typical summand $((\Z/N\Z)^\times/\Delta)^{(p)}$ of $(\Z/N\Z)^\times/\Delta$. 

The surjection $\phi : \nlRwt{\Delta}{\cS}{k} \rsurj \nlTwt{\Delta}{\cS}{k}$ is a homomorphism of $\tilde \Lambda_\Delta$-algebras (thus also of $\Lambda_\Delta$-algebras), where the $\tilde \Lambda_\Delta$-algebra structure of $\nlRwt{\Delta}{\cS}{k}$ (resp.\ $\nlTwt{\Delta}{\cS}{k}$) comes from the determinant as in Lemma \ref{lem: change of Delta} (resp.\ from diamond operators).

\begin{conj}
    \label{conj: main R=T}
    Let $k \in \Z_{\geq 2}$ and consider the surjection $\phi : \nlRwt{\Delta}{\cS}{k} \rsurj \nlTwt{\Delta}{\cS}{k}$ as in Theorem \ref{thm: main surjection}. This surjection is an isomorphism except in the following cases, in which we conjecture a specification of the defect. 
    \begin{enumerate}
        \item Case $k=2$. There is an isomorphism $J^\mathrm{hol} \cong \Z_p$. This kernel is accounted for by the degree eigensystem, in the sense that the map $\phi^\all$ of Corollary \ref{cor: main surjection all} is an isomorphism. 
        \item Case $(p-1) \mid k$, in which case we let $t = 1 + v_p(k)$ as in Proposition \ref{prop:duality}. Then $J^\mathrm{hol} \cong \Delta^{(p)} \otimes_{\Z_p} \Z_p/p^t\Z_p \cong \Delta \otimes_{\Z} \Z/p^t\Z$, on which $\nlRwt{\Delta}{\cS}{k}$ acts by $\Z_p/p^t\Z_p$-scaling via the composite map
            \[
            \nlRwt{\Delta}{\cS}{k}\rsurj \nlTwt{\Delta}{\cS}{k} \rsurj \Z_p/p^t\Z_p
            \]
            given by the eigenvalues of the Hecke action on $G_k \pmod{p^t}$ (Proposition \ref{prop: constant is eigen}). 
        \item[(2')] If $(p-1) \mid k$ and $p \nmid \#\Delta$, then $\phi$ is an isomorphism. 
    \end{enumerate}
\end{conj}

\begin{rem}
Notice that (2') is a sub-case of case (2). To interpret (2) when $(p-1) \mid k$, recall that $\Delta = 1$ corresponds to level $\Gamma_\Delta = \Gamma_1(N)$ while $\Delta = (\Z/N\Z)^\times$ corresponds to level $\Gamma_\Delta = \Gamma_0(N)$. Thus, (2) means that $R = \bT$ at level $\Gamma_1(N)$ while ``defects'' in the structure of Hecke algebras then imply that, if $p \mid\#(\Z/N\Z)^\times$, $R \neq \bT$ at level $\Gamma_0(N)$. Because these defects are understood, (2') for $\Delta = \{1\}$ directly implies (2) under the assumption that $\cS = \cN$ (see Proposition \ref{prop: conjecture implication 2}). 
\end{rem}

\begin{rem}
The two cases of exceptions to the conjecture that $\phi$ is an isomorphism, (1) and (2), are disjoint because we impose that $p \geq 5$. 
\end{rem}

There is a formulation of Conjecture \ref{conj: main R=T} that makes defects (1) and (2) more structurally uniform. While this formulation could be expressed in a single notational framework, that approach results in somewhat tortured notation. Therefore we present the two cases of defects using distinct notation that still makes the parallels obvious. We need a few definitions to set up these expressions. 

\begin{defn}
    Let $J^\mathrm{d}$ denote the ideal of the pseudodeformation ring $\nlRwt{\Delta}{\cS}{2}$ cut out by the relations
    \begin{itemize}
        \item for primes $q \nmid Np$, $D(X-\Fr_q) = X^2 - (q+1)X + q$---that is, the pseudorepresentation cut out by $J^\mathrm{d}$ is equal to $\psi(\kappa \oplus 1)$. (The relation $a_p = 1+p$ follows.) 
        \item $u_\ell = \ell$ for $\ell \in \cS$
        \item $\upsilon_{\ell'} = 1$ for $\ell' \in \cN \smallsetminus \cS$,
    \end{itemize}
    which we call the \emph{degree} ideal. 
\end{defn}

It is a brief exercise that $J^\mathrm{d}$ is the kernel of the composite of the surjections $\phi^\all : \nlRwt{\Delta}{\cS}{2} \rsurj \nlTwt{\Delta}{\cS}{2}^\all$ and $\lambda^{\deg}_\cS : \nlTwt{\Delta}{\cS}{2}^\all \rsurj \Z_p$, where $\lambda^{\deg}_\cS$ is the degree eigensystem of \eqref{eq: deg eigensystem}. 

An ideal associated to a weight $0$ Eisenstein series plays the same role in weights $k$ where $(p-1) \mid k$. 
\begin{defn}
    \label{defn: td}
    Assuming $(p-1) \mid k$, let $J^\mathrm{td}$ denote the ideal of the pseudodeformation ring $\nlRwt{\Delta}{\cS}{k}$ cut out by the relations
    \begin{itemize}
        \item for primes $q \nmid Np$, $D(X-\Fr_q) = X^2 - (1+q^{-1})X + q^{-1}$---that is, the pseudorepresentation cut out by $J^\mathrm{td}$ is equal to $\psi(1 \oplus \kappa^{-1})$. 
        \item $a_p = 1 + p^{k-1}$
        \item $u_\ell = 1$ for $\ell \in \cS$
        \item $\upsilon_{\ell'}= \ell^{\prime -1}$ for $\ell' \in \cN \smallsetminus \cS$, 
    \end{itemize}
    which we call the \emph{twisted degree} ideal.
\end{defn}

The quotient $\nlRwt{\Delta}{\cS}{k}/J^\mathrm{td}$ is a quotient of $\Z_p$, and it is a proper non-zero quotient because $k > 0$ and $(p-1) \mid k$: the Eisenstein series $E_k$ of weight $k$ and level $1$ has Galois representation $1 \oplus \kappa^{k-1}$, which is congruent to $1 \oplus \kappa^{-1}$ modulo $p^t$ (where $t = 1 + v_p(k)$ as in Proposition \ref{prop:duality}) and has $a_p = 1 + p^{k-1}$. There is a stabilization of $E_k$ to level $\Gamma_0(N)$ with $U_\ell$-eigenvalue $1$ for $\ell \in \cS$ and $\mathbf{w}_{\ell'}$-eigenvalue $\pm \ell'^{k/2}$ and thus $\upsilon_{\ell'} = \ell'^{-1}(\pm \ell'^{k/2})$; we choose the sign so that $\pm\ell'^{k/2} \equiv 1 \pmod{p^t}$. This stabilization results in a map $\nlRwt{\Delta}{\cS}{k} \to \Z_p$ that is congruent (mod $p^t$) to the data cut out by $J^\mathrm{td}$; in addition, this congruence does not extend to (mod $p^{t+1}$). Therefore $J^\mathrm{hol} \subset J^\mathrm{td}$ and $\nlRwt{\Delta}{\cS}{k}/J^\mathrm{td} \cong \Z_p/p^t\Z_p$ when $(p-1) \mid k$. 

Now we are ready to present a conjecture expressed in terms of ideals of $\nlRwt{\Delta}{\cS}{k}$. We go on to prove that it is equivalent to the main Conjecture \ref{conj: main R=T} when $k=2$, and follows from Conjecture \ref{conj: main R=T} in the case $(p-1) \mid k$. 

\begin{conj}
    \label{conj: R=T annihilators}
    Let $\cC = \cC(\Delta,\cS,k)$ be a system of conditions as in Definition \ref{defn: global modular CH condition}. 
    \begin{enumerate}
        \item Case $k=2$. The ideals $J^\mathrm{hol}, J^\mathrm{d} \subset \nlRwt{\Delta}{\cS}{2}$ are an exact annihilating pair, i.e.\ 
        \[
        \Ann(J^\mathrm{d}) = J^\mathrm{hol}\quad\text{ and } \quad\Ann(J^\mathrm{hol}) = J^\mathrm{d}, 
        \]
        and $J^\mathrm{hol}$ is free and cyclic as a $\nlRwt{\Delta}{\cS}{2}/J^\mathrm{d} \cong \Z_p$-module. 
        \item Case $(p-1) \mid k$. The ideals 
        $J^\mathrm{hol}, J^\mathrm{td} \subset \nlRwt{\Delta}{\cS}{k}$ satisfy 
        \[
        J^\mathrm{td} \subset \Ann(J^\mathrm{hol}), \qquad J^\mathrm{hol} = \Ann(J^\mathrm{td}). 
        \]
    \end{enumerate}
\end{conj}

It will be evident from the proof of Lemma \ref{lem: conjecture implications 2} that it is straightforward to calculate the index of $J^\mathrm{td} \subset \Ann(J^\mathrm{hol})$, as each is a finite index and co-cyclic ideal of $\nlRwt{\Delta}{\cS}{k}$.

\begin{lemma}
\label{lem: conjecture implications 1}
Conjecture \ref{conj: main R=T}(1) is equivalent to Conjecture \ref{conj: R=T annihilators}(1). 
\end{lemma}

\begin{proof}
Assuming Conjecture \ref{conj: main R=T}(1), it follows that $\nlRwt{\Delta}{\cS}{2}$ is a finite flat $\Z_p$-algebra of $\Z_p$-rank equal to $\nlTwt{\Delta}{\cS}{2}^\all$. From Corollary \ref{cor: new normalization}, we see that the surjection 
\[
\nlTwt{\Delta}{\cS}{2}^\all[1/p] \rsurj \nlTwt{\Delta}{\cS}{2}[1/p]
\]
of products of finite extensions of $\Q_p$ has kernel equal to $\Q_p$, on which Hecke operators act by the degree eigensystem. Then Conjecture \ref{conj: R=T annihilators}(1) follows from the natural isomorphism 
\[
\pr \times \lambda_\cS^{\deg} : \nlTwt{\Delta}{\cS}{2}^\all \isoto \nlTwt{\Delta}{\cS}{2} \times_{(\nlTwt{\Delta}{\cS}{2}/J^\mathrm{d}\nlTwt{\Delta}{\cS}{2})} \Z_p.
\]

Assuming Conjecture \ref{conj: R=T annihilators}(1), we obtain that $J^\mathrm{hol} \simeq \Z_p$. Therefore $\phi^\all$ is a surjection of finite flat $\Z_p$-modules of equal rank, hence an isomorphism, establishing Conjecture \ref{conj: main R=T}(1). 
\end{proof}

\begin{rem}
The truth of Conjecture \ref{conj: R=T annihilators}(1) has several more equivalent formulations in addition to Conjecture \ref{conj: main R=T}(1). The equivalences are straightforward to prove. They include
\begin{itemize}
\item $\nlRwt{\Delta}{\cS}{2} \to \nlTwt{\Delta}{\cS}{2} \times \nlRwt{\Delta}{\cS}{2}/J^\mathrm{d}$ is injective
\item $J^\mathrm{d} \cap J^\mathrm{hol} = 0$
\item $J^\mathrm{hol}$ is isomorphic to $\Z_p$. 
\end{itemize}
\end{rem}

\begin{prop}
\label{prop: conjecture implication 2}
Assume that $(p-1) \mid k$. Fix a compatible choice of $\Delta'$ and $\cS$ such that $p \nmid \#\Delta'$, so that Conjecture \ref{conj: main R=T}(2') is not vacuous. Conjecture \ref{conj: main R=T}(2') for $(\Delta',\cS)$ implies Conjecture \ref{conj: main R=T}(2) for all $\Delta$ such that $\Delta' \subset \Delta \subset (\Z/N\Z)^\times$. 
\end{prop}

In particular, for the choice $(\Delta',\cS) = (\{1\},\cN)$, Conjecture \ref{conj: main R=T}(2') for $(\{1\},\cN)$ (that is, for level $\Gamma_1(N)$) implies  Conjecture \ref{conj: main R=T}(2) for $(\Delta,\cN)$ for all $\Delta \subset (\Z/N\Z)^\times$.

\begin{proof}
Conjecture \ref{conj: main R=T}(2') for $(\Delta',\cS)$ states that $\phi_{\Delta'} : \nlRwt{\Delta'}{\cS}{k} \rsurj \nlTwt{\Delta'}{\cS}{k}$ is an isomorphism. Given $\Delta' \subset \Delta$, let $\Delta''$ be the unique intermediate subgroup $\Delta' \subset \Delta'' \subset \Delta$ such that $p \nmid [\Delta'' : \Delta']$ and $[\Delta : \Delta'']$ is a power of $p$. We claim that $\phi_{\Delta''} : \nlRwt{\Delta''}{\cS}{k} \rsurj \nlTwt{\Delta''}{\cS}{k}$ is an isomorphism because it is a  localization of $\phi_{\Delta'}$ over $\tilde \Lambda_{\Delta'}$. This change $\Delta' \rightsquigarrow \Delta''$, under the assumption $p \nmid \# \Delta''/\Delta'$, makes $\phi_{\Delta''}$ a localization of $\phi_{\Delta'}$ because it is achieved by an idempotent $e \in \tilde \Lambda_{\Delta'}$, in the sense that $\tilde \Lambda_{\Delta'} \rsurj e \cdot \tilde \Lambda_{\Delta'}\cong \tilde \Lambda_{\Delta''}$. On the pseudodeformation ring side we have Lemma \ref{lem: change of Delta}, while for Hecke algebras we may deduce $e \cdot \nlTwt{\Delta'}{\cS}{k} \cong \nlTwt{\Delta''}{\cS}{k}$ from the fact that $e \cdot M_{k,\Z_p}(N,\Delta') = M_{k,\Z_p}(N,\Delta'')$. 

Next we consider the cover of modular curves over $\Z_p$, $\pi : X_{N,\Delta''} \rsurj X_{N,\Delta}$ with abelian $p$-group Galois group $\Delta/\Delta''$ as in \eqref{eq: p cover}, to which we may apply Theorem \ref{thm: HA structure}(3). From this we get the consequence described in Corollary \ref{cor: HA Gamma1 to Gamma0}, which is that the natural surjection 
\[
\nlTwt{\Delta''}{\cS}{k} \otimes_{\tilde \Lambda_{\Delta''}} \tilde \Lambda_\Delta \rsurj \nlTwt{\Delta}{\cS}{k}
\]
has the kernel claimed in Conjecture \ref{conj: main R=T}(2) and with the claimed Hecke action. This completes the proof, since $\nlRwt{\Delta''}{\cS}{k} \otimes_{\tilde \Lambda_{\Delta''}} \tilde \Lambda_\Delta \cong \nlRwt{\Delta}{\cS}{k}$ by Lemma \ref{lem: change of Delta}. 
\end{proof}

From the proof above, it is straightforward to deduce the following statement. 
\begin{lemma}
\label{lem: conjecture implications 2}
Conjecture \ref{conj: main R=T}(2) implies Conjecture \ref{conj: R=T annihilators}(2). 
\end{lemma}

\begin{proof}
    According to Conjecture \ref{conj: main R=T}(2), $J^\mathrm{hol} = \ker \phi$ is $p^t$-torsion and receives a scalar Hecke action arising from the Hecke action on $G_k \pmod{p^t}$ (see Proposition \ref{prop: constant is eigen}). This is equivalent to the containment $J^\mathrm{td} \subset \Ann(J^\mathrm{hol})$ because $J^\mathrm{td}$ is the kernel of the action on $G_k \pmod{p^t}$. From this we also deduce that $J^\mathrm{hol} \subset \Ann(J^\mathrm{td})$. 

    Note that $J^\mathrm{td} \subset \nlRwt{\Delta}{\cS}{k}$ is of finite index. It follows that the natural map $J^\mathrm{td}[1/p] \to \nlRwt{\Delta}{\cS}{k}[1/p]$ is an isomorphism. This isomorphism implies that $\Ann(J^\mathrm{td})$ is contained in the maximal $\Z_p$-torsion ideal of $\nlRwt{\Delta}{\cS}{k}$, which is $J^\mathrm{hol}$. Combining this with the opposite inclusion established above, we have $J^\mathrm{hol} = \Ann(J^\mathrm{td})$, as desired. 
\end{proof}


\bibliographystyle{amsalpha}
\bibliography{Congruences-refs}

\end{document}